\documentclass[11pt]{amsart}
\usepackage[T1]{fontenc}
\usepackage{lmodern}
\usepackage[expansion=false]{microtype}
\usepackage{amsmath,amssymb,mathtools}
\usepackage{enumitem,booktabs,array,needspace}
\usepackage{xurl,xcolor}
\usepackage[letterpaper,hmargin=0.94in,vmargin=0.95in]{geometry}
\usepackage{tikz}
\usetikzlibrary{arrows.meta}
\usepackage{hyperref}
\newif\ifreadingcopy
\readingcopytrue 
\hypersetup{bookmarksnumbered=true}
\hypersetup{colorlinks=true,linkcolor=blue!40!black,
 citecolor=blue!40!black,urlcolor=blue!40!black,
 pdftitle={Homology Nilpotency and the Retraction Index in Rational Fibrations},
 pdfauthor={Paul-Eugène Parent}}

\ifreadingcopy
  \hypersetup{pdfpagelayout=TwoPageRight}
\fi
\allowdisplaybreaks[1]
\ifreadingcopy
  \makeatletter
  \g@addto@macro\@adjustvertspacing{%
    \abovedisplayskip 5.35pt plus 2.7pt minus 1.6pt
    \belowdisplayskip \abovedisplayskip
    \abovedisplayshortskip 1.4pt plus 2pt minus 1pt
    \belowdisplayshortskip 3.5pt plus 2pt minus 1.5pt}
  \makeatother
\fi
\newcommand{\Q}{\mathbb Q}
\newcommand{\nil}{\operatorname{nil}}
\newcommand{\catz}{\operatorname{cat}_0}
\newcommand{\m}{\mathfrak m}
\newcommand{\gr}{\operatorname{gr}}
\newcommand{\Ann}{\operatorname{Ann}}
\newcommand{\im}{\operatorname{im}}
\newcommand{\sq}{\mathrel{\overset{\simeq}{\twoheadrightarrow}}}
\newcommand{\CP}{\mathbb{CP}}
\newcommand{\HP}{\mathbb{HP}}
\DeclareRobustCommand{\fundingmark}{\textsuperscript{*}}
\newtheoremstyle{overview}{12pt plus 3pt minus 2pt}{11pt plus 3pt minus 2pt}
  {\itshape}{}{\bfseries}{.}{\newline}{}
\theoremstyle{overview}
\newtheorem{maintheorem}{Theorem}
\theoremstyle{plain}

\newtheorem{theorem}{Theorem}[section]
\newtheorem{proposition}[theorem]{Proposition}
\newtheorem{lemma}[theorem]{Lemma}
\newtheorem{corollary}[theorem]{Corollary}
\newtheorem*{conjecture}{Conjecture}
\newtheorem*{orientationlemma}{Lemma}
\theoremstyle{definition}
\newtheorem{definition}[theorem]{Definition}
\newtheorem{example}[theorem]{Example}
\theoremstyle{remark}
\newtheorem{remark}[theorem]{Remark}

\newcommand{\n}{\mathfrak n}
\newcommand{\Span}{\operatorname{span}}
\newcommand{\ord}{\operatorname{ord}}
\newcommand{\Tor}{\operatorname{Tor}}
\newcommand{\Res}{\operatorname{Res}}
\newcommand{\cat}{\operatorname{cat}}
\newcommand{\HH}{\operatorname{Hnil}_0}
\makeatletter
\def\toclevel@part{0}
\def\toclevel@section{0}
\def\l@section{\@tocline{1}{0pt}{1pc}{}{\baselineskip=11.5pt\relax}}
\def\l@part{\@tocline{-1}{3pt}{0pt}{0pt}{\bfseries\baselineskip=11.5pt\relax}}
\newcommand{\articlepart}[2]{%
  \par\addvspace{1.1\baselineskip}%
  \phantomsection
  \addcontentsline{toc}{part}{Part #1. #2}%
  \def\toclevel@section{1}%
  {\centering\bfseries Part #1.\quad #2\par}\nobreak}
\newcommand{\finisharticleparts}{\def\toclevel@section{0}}
\let\originaltitle\@settitle
\def\@settitle{\global\topskip\normaltopskip\relax\originaltitle}
\makeatother
\title[Homology nilpotency and the retraction index]{Homology Nilpotency and the Retraction Index\\in Rational Fibrations}
\author[Paul-Eugène Parent]{Paul-Eugène Parent\fundingmark}
\thanks{\makebox[0pt][r]{\fundingmark\enspace}The author was supported by the Natural Sciences and Engineering Research Council of Canada (NSERC), grant no.~149521.}
\address{Department of Mathematics and Statistics, University of Ottawa, 150 Louis-Pasteur Private, Ottawa, Ontario K1N 6N5, Canada}
\email{pparent@uottawa.ca}

\date{January 1, 2027}
\dedicatory{In memory of my student Philippe Paradis, who first saw the role of\\
indecomposables in the retraction index of formal elliptic spaces.}
\subjclass[2020]{Primary 55P62, 55M30. Secondary 55R20, 13D02}
\keywords{Homology nilpotency, retraction index, Sullivan model, rational fibration, rational category}
\newenvironment{intexttable}
  {\par\nobreak\addvspace{\baselineskip}\centering\noindent\ignorespaces}
  {\unskip\par\nobreak\addvspace{\baselineskip}}
\ifreadingcopy
  \let\originalabstract\abstract
  \renewcommand{\abstract}{\originalabstract\leftskip=-2pc\rightskip=-2pc\relax}
\fi
\begin{document}

\lefthyphenmin=3 \righthyphenmin=3
\begin{abstract}
How many fibre factors can one base factor replace in a rational
fibration? We propose two upper bounds for the homology nilpotency
of the total space. For positively elliptic fibres, we establish
the first bound and prove the second when the fibre inclusion is
injective on rational homotopy. For products of complex projective
spaces, we determine the exact maxima over all fibrations with the
prescribed fibre and, separately, over the injective ones. In both
cases we fix the homology nilpotency of the base. Both conjectural
bounds are sharp, yet fibres with the same homology nilpotency and
retraction index can have different maxima. The distinction is
between controlling primitives of whole words and controlling the
change of a single relation. For an elliptic space we compute the
optimal order of a module retraction at every truncation. In
particular the retraction index counts odd rational homotopy
generators, giving a total-cohomology form of Paradis's conjecture
in the formal case. For odd-sphere fibrations we identify the
obstruction to retaining a given short quotient after Euler
cancellation. In one family homology nilpotency rises from eleven
to twelve while rational category stays eleven.
\end{abstract}
\maketitle
\ifreadingcopy
  \vspace{-29pt}
  \begingroup
  \small\setlength{\parskip}{0pt}
  \tableofcontents
  \vspace{-32pt}
  \endgroup
\else
  \tableofcontents
\fi

\section{Two conjectures for rational fibrations}\label{intro}
Taking the product with $\CP^2$ adds two to the cup-length of a
base of finite cup-length. How much can a twist add? Consider two rational fibrations with fibre $\CP^2$, whose minimal
model has $dx=0$, $dy=x^3$, $|x|=2$ and $|y|=5$. Fix $b\ge1$.
For $\epsilon=0,1$ take a formal base with cohomology
$R_\epsilon=\Q[z]/(z^{b+1})$, where $|z|=2(3-\epsilon)$, and put
\[
                Dx=0,\qquad Dy=x^3-zx^\epsilon .
\]
The bases have the same cup-length and different gradings. Since
the relation is monic, multiplication by it is injective over
$R_\epsilon[x]$. Killing $y$ and its differential gives a model
with zero differential, free over $R_\epsilon$ on $1,x,x^2$.
Thus every fibre class lifts in both examples.

Give $x$ weight one and $z$ weight $3-\epsilon$. Reduction preserves
weight, and the unique basis monomial of highest weight is $z^b x^2$.
Since every positive factor has weight at least one, the identity
\[
             x^{2+(3-\epsilon)b}=z^b x^2\ne0
\]
computes the cup-length exactly. The product has cup-length $2+b$.
The two twists give $2+3b$ and $2+2b$. In the second, one fibre
letter survives each replacement. This difference of one will
reappear in the two conjectures below.

\subsection*{From category to homology nilpotency}
For Lusternik--Schnirelmann category, normalised by $\cat S^n=1$ for $n>0$ \cite{CLOT}, Varadarajan proved $\cat E+1\le(\cat F+1)(\cat B+1)$ \cite[Corollary to Theorem~2.1, p.~273]{Varadarajan}. In rational homotopy theory Cuvilliez, Félix, Jessup and Parent sharpened this count using the retraction index of the fibre \cite{CFJP}. We ask what their argument predicts for an invariant that directly measures products in a quotient algebra.

Let $M_X$ denote the minimal Sullivan model of $X$. Its generators are the letters of our words. Length counts the letters in a monomial, irrespective of their degrees. Homology nilpotency asks how short we can make all products in a quotient that preserves cohomology \cite{ParentHnil}. More precisely,

\begin{equation}\label{eq:hnil-intro}
 \HH(X)=\inf_{M_X\sq C}\nil C,\qquad
 \nil C=\inf\{n\ge0:(C^+)^{n+1}=0\},
\end{equation}
where $\sq$ denotes a surjective quasi-isomorphism and $C^+$ is the augmentation ideal. We use the same notation for a minimal algebra.

Discarding long words alone can create cohomology. On the fibre above, setting all words of length three equal to zero makes $y$ a new cycle. We must also remove $y$. The ideal $(y,x^3)$ works because $d(yx^j)=x^{j+3}$ for $j\ge0$. In general we must choose an \emph{acyclic differential ideal}. Once a primitive enters the ideal, every multiple of it enters too. Any new cycle among those multiples needs its own primitive in the ideal. This demand on products makes a numerical difference. We have

\begin{equation}\label{eq:invariant-chain}
  \nil H^*(X;\Q)\le e_0(X)\le\catz(X)\le\HH(X),
\end{equation}
where $e_0$ is the Toomer invariant. Even among simply connected rationally elliptic closed manifolds the last gap is unbounded \cite{Gaps}. It may change under a product with a sphere since the subadditivity of $\HH$ can be strict \cite{Product}.

\subsection*{What the retraction index counts}
For a simply connected space $X$ of finite rational type and finite rational category $n$, resolve $M_X\to M_X/(M_X^+)^{s+1}$ by a semifree module extension, $s\ge n$. Write $R_s(X)$ for the largest $j\le s$ for which a retraction takes the new generators, chosen over zero in the truncation, into $(M_X^+)^j$. At $s=n$ this is the retraction index $r_0(X)$ of \cite[Definition, p.~118]{CFJP}. The first theorem determines this entire sequence.

\begin{maintheorem}[The elliptic index]\label{mainIndex}
Let $X$ be simply connected and rationally elliptic with minimal model $(\Lambda V,d)$ and $n=\catz X$. At every level $s\ge n$ one has $R_s(X)=s-n+\dim V^{\mathrm{odd}}$. In particular,
\[
 \boxed{\displaystyle r_0(X)=\dim V^{\mathrm{odd}}
               =\sum_{j\ge1}\dim_{\Q}(\pi_{2j+1}(X)\otimes\Q).}
\]
Thus $r_0(X\times Y)=r_0(X)+r_0(Y)$ for two elliptic spaces. If $X$ is also formal, then
\[
 \boxed{\displaystyle r_0(X)=\dim_{\Q} QH^*(X;\Q),\qquad
            QH^*(X;\Q)=H^+(X;\Q)/(H^+(X;\Q))^2.}
\]
\end{maintheorem}

This answers Questions~3 and~5 of \cite[p.~132]{CFJP} in the elliptic case. Philippe Paradis first proposed to count independent indecomposables in a factorisation of the orientation \cite[\S4.5, Conjecture, p.~82]{Paradis}. Independence is tested in $QH$, whereas multiplication takes place in $H$. Theorem~\ref{thm:paradis} realises a whole basis using representatives of definite parity. They may have to combine several degrees.

The formal space $(S^2\vee S^2)\times S^2$ has three indecomposables but index two \cite[Proposition~2]{CFJP}. The companion study \emph{Derived Tensor Powers and the Rational Retraction Index} gives a formula for all formal spaces and exhibits unbounded excess over additivity. The proofs here are independent.

\subsection*{Two estimates for a fibration}
Let $F\xrightarrow{i}E\to B$ be a fibration of simply connected spaces of finite rational type with $1\le f=\HH(F)<\infty$ and $b=\HH(B)<\infty$. Set $a=\catz F$ and $r=r_0(F)$, so $1\le r\le a\le f$. We call the fibration \emph{injective} if $\pi_*(i)\otimes\Q$ is injective and \emph{TNCZ} (totally non-cohomologous to zero) if $H^*(i;\Q)$ is onto \cite[p.~115]{Lupton1998}. Theorems~1 and~2 of \cite[p.~119]{CFJP} suggest two conjectures.

\begin{conjecture}[I]
For every such fibration,
\[
  \HH(E)\le f+b(f+2-r).
\]
\end{conjecture}
\begin{conjecture}[II]
If the fibration is injective, then
\[
  \HH(E)\le f+b(f+1-r).
\]
\end{conjecture}

Both remain open in general. At $r=1$, (I) reads $\HH(E)+1\le(f+1)(b+1)$ \cite[\S16.9, p.~294]{Geo}. At $r=a$, Theorem~\ref{absolute} gives $f=a$ without coformality, making (II) additive. Both opening examples are TNCZ. Only $\epsilon=1$ gives injectivity, since the linear base term in $Dy$ disappears exactly then. Conversely, \S\ref{sharp} gives injective examples with a section in which some fibre classes do not lift.

\subsection*{What the fibre remembers}
At $a=f=4$ and $r=2$ the maxima still depend on the fibre. TNCZ fibrations over formal bases attain all four values.
\begin{intexttable}
\begin{tabular}{@{}lcc@{}}
\toprule
Fibre & All fibrations & With injectivity\\
\midrule
$\CP^3\times S^2$ & $4+4b$ & $4+3b$\\
$\CP^2\times\CP^2$ & $4+3b$ & $4+2b$\\
\bottomrule
\end{tabular}
\end{intexttable}
\noindent The two rows differ in how the total cup-length is distributed
between the factors. The largest exponent determines the two slopes.
For $b\ge1$ twist the relation of a largest factor $\CP^d$ as in the
opening examples, using $x^{d+1}=z$ or $x^{d+1}=zx$. The issue is
to show that no combination of twists can do better.

\begin{maintheorem}[Regular fibres and fixed-fibre maxima]\label{mainA}
For positively elliptic fibres (I) holds, and (II) holds under injectivity. For formal elliptic fibres (I) holds whenever some regular presentation has all linear transgressions represented by relation generators, in particular under TNCZ. Injectivity alone suffices for (II).

Fix $F=\prod_{i=1}^c\CP^{n_i}$, $c,n_i\ge1$, and any integer $b\ge0$. As the base with $\HH(B)=b$ and the fibration vary, the maxima of $\HH(E)$ over all such fibrations and over the injective ones are, respectively,
\[
                 f+b(d+1),\qquad f+bd,\qquad d=\max_i n_i=l_0(F) .
\]
\end{maintheorem}

The Ginsburg invariant $l_0$ records the last page with a nonzero differential in the word-length spectral sequence. For $F=\CP^5$ and $B=\HP^2$, $l_0(F)=5$ throughout, while varying the twisting gives $\HH(E)=7$, $8$ or $9$ (Example~\ref{789}).

\begin{maintheorem}[Transport of ideals]\label{mainB}
Let $\m=M_F^+$. In an injective fibration, (II) holds if there exist acyclic differential ideals
\[
 \m^{s+1}\subseteq J_s\subseteq\m^{s-f+r},
 \qquad s=f+j(f+1-r),\quad 0\le j\le b .
\]
Such ideals exist for every $s\ge f$ if $r=a$, if the fibre is elliptic with one even generator, or if it is pure elliptic with two even generators.
\end{maintheorem}

The two exponents in Theorem~\ref{mainB} differ by $f+1-r$.
This is exactly the step from one value of $s$ to the next.
The ideals therefore nest automatically. When $F$ is elliptic
and $f=a$, Theorem~\ref{mainIndex} rules out a smaller separation.
For $\CP^2\times\CP^2$ it is three, although the injective slope
in the table is two. The reason is that a derivation changes just
one letter at a time. Section~\ref{sec:letter} shows how to use
the loss of filtration under derivations in place of the separation
of the two powers. The next theorem applies this idea to relations
that can share variables.

\begin{maintheorem}[Graph models]\label{mainC}
Let the entire minimal model of $F$ be given by a nonempty finite simple graph with even $x_i$ and odd $u_i$ at each vertex, and odd $c_{ij}$ at each edge. Set $dx_i=0$, $du_i=x_i^{p_i}$, $dc_{ij}=x_ix_j$, with $p_i\ge2$ and $P=\max_i p_i$. Then TNCZ gives $\HH(E)\le f+bP$ and injectivity gives $\HH(E)\le f+b(P-1)$, implying (I) and (II) respectively. Under TNCZ the bound $\HH(E)\le f+b(P-1)$ still holds if each $u_i$ with $p_i=P$ has zero linear transgression, in particular for graphs without isolated vertices.

\end{maintheorem}

The fibres in the table show what can be gained by knowing the
individual relations. If only $b,f,r$ are prescribed, neither
conjectural bound can be lowered, even under TNCZ.

\begin{maintheorem}[Sharpness]\label{mainD}
For every triple of integers $b\ge1$, $1\le r\le f$, each of the bounds in \textup{(I)} and \textup{(II)} is attained by a TNCZ fibration, with injectivity for (II). The two fibrations may have different bases. Equality in (II) is also attained by a non-TNCZ fibration admitting a section. For $f>r\ge3$ one can choose an elliptic, nonformal, noncoformal fibre with a triple Massey product whose values all fail to lift, although every difference between them lifts.
\end{maintheorem}

\subsection*{When a short quotient fails to survive cancellation}
The second part asks how the gap between homology nilpotency and rational category behaves in a fibration. We write $g(X)=\HH(X)-\catz(X)$ when the two invariants are finite. For an odd sphere the relative model adds one letter $u$ with $Du$ in the base. If $Du$ has a linear term, passing to the minimal algebra removes a pair of generators. Even when a short quotient exists before this operation, the new minimal algebra need no longer map onto it.

\begin{maintheorem}[Odd spheres and the gap from category]\label{mainF}
Two distinct families of rational odd-sphere fibrations exhibit the following phenomena.
\begin{enumerate}[label=\textup{(\roman*)},leftmargin=2.2em,nosep]
\item In the first family the inclusion is injective, the Euler class is nonzero, $\HH(E)=\HH(B)+1$ and $g(E)=g(B)$ is arbitrarily large.
\item In the second, for every even $q\ge4$ there is a rationally elliptic $Y_q$ with a fibration
\[
 S^{q-1}\longrightarrow Y_q\times S^{2q-1}\longrightarrow Y_q\times S^q .
\]
Both products have rational category eleven, whereas
$\HH(Y_q)=\HH(Y_q\times S^q)=11$ and $\HH(Y_q\times S^{2q-1})=12$.
\end{enumerate}
\end{maintheorem}

\ifreadingcopy\par\vskip-\lastskip\pagebreak[4]\fi
\noindent The first part of the paper treats maxima for regular fibres (Sections~\ref{regular}--\ref{maxima}) and the transport of ideals when primitives have nontrivial products (Sections~\ref{filtration}--\ref{sharp}). For the second part (Sections~\ref{sec:gapfamily}--\ref{increase}) the prerequisites are Sections~\ref{sec:strict}--\ref{regular} and~\ref{filtration}. It can be read independently of the projective maxima, graphs, curves and sharpness examples.

\begin{intexttable}
\begin{tikzpicture}[font=\small,>=Stealth,
 box/.style={draw=blue!55!black,rounded corners=2pt,fill=blue!3,inner sep=4pt,text width=.271\linewidth,align=center},
 bar/.style={box,text width=.925\linewidth,fill=blue!7},
 arr/.style={->,draw=blue!55!black,line width=.75pt}]
\node[bar] (s) at (0,0) {\textbf{Strict quotients and retractions (\S\ref{sec:strict})}\\
Which primitives can be chosen in a common ideal?};
\node[box] (b) at (-.329\linewidth,-2.13) {\textbf{Regular fibres}\\Linear terms\\\S\ref{regular}};
\node[box] (a) at (0,-2.13) {\textbf{Elliptic index (\ref{mainIndex})}\\Paradis's conjecture\\\S\ref{sec:index}};
\node[box] (c) at (.329\linewidth,-2.13) {\textbf{Transport (\ref{mainB})}\\Filtered ideals\\\S\ref{filtration}};
\node[box] (m) at (-.329\linewidth,-4.52) {\textbf{Maxima (\ref{mainA})}\\Prescribed fibre\\\S\ref{maxima}};
\node[box] (g) at (0,-4.52) {\textbf{Graphs (\ref{mainC})}\\Overlapping relations\\\S\ref{graphs}};
\node[box] (h) at (.329\linewidth,-4.52) {\textbf{Curves}\\Simultaneous lifts\\\S\ref{curves}};
\node[bar] (d) at (0,-6.57) {\textbf{Sharpness (\ref{mainD}), \S\ref{sharp}}\\Which bounds can be attained when only $f$, $r$ and $b$ are fixed?};
\node[box] (e) at (-.329\linewidth,-8.80) {\textbf{Elliptic family}\\Gap from category\\\S\ref{sec:gapfamily}};
\node[box] (x) at (0,-8.80) {\textbf{Sphere fibres (\ref{mainF})}\\Euler class\\\S\ref{sec:odd}};
\node[box] (y) at (.329\linewidth,-8.80) {\textbf{Cancellation (\ref{mainF})}\\Eleven to twelve\\\S\ref{increase}};
\foreach \i in {b,a,c}{\draw[arr](s.south -| \i.north)--(\i.north);}
\draw[arr](m)--(g);
\draw[arr](b)--(m);\draw[arr](a.south west)--(m.north east);
\draw[arr](a)--(g);\draw[arr](c.south west)--(g.north east);
\draw[arr](c)--(h);
\foreach \i in {m,h}{\draw[arr](\i.south)--(\i.south |- d.north);}
\draw[arr](e)--(x);\draw[arr](x)--(y);
\end{tikzpicture}
\end{intexttable}
\noindent Arrows indicate the main inputs. The elliptic index also enters the proof for curves. The bottom row follows the effect of Euler cancellation on a short quotient.

\Needspace*{7\baselineskip}

\articlepart{I}{Retractions, fibre relations and optimal bounds}
\section{Strict quotients and the retraction index}\label{sec:strict}

In the opening example we removed the relation $x^3$ together with its primitive. For a fibration such an elimination may be easiest in an algebra with a linear differential. We explain how to pass from this algebra to the minimal model required by \eqref{eq:hnil-intro}.

All algebras are augmented graded-commutative differential graded
algebras (cdgas) over $\Q$, with differential of degree $+1$.
The notation $\Lambda V$ means the free graded-commutative algebra. It is polynomial on even generators and exterior on odd generators.
For simply connected spaces we use Sullivan models of finite type whose generators have degrees at least two. This is a choice of model. A contractible pair in degrees one and two could otherwise be adjoined even to a model of a point. Finite type means that every graded piece is finite dimensional. The space of generators and the cohomology may each have infinite total dimension.

We use existence and uniqueness of minimal models and Sullivan
realisation in the form of
\cite[Theorems~5.1 and~8.1, pp.~290 and~301]{Sullivan}.
For the realisation of relative Sullivan extensions see \cite[Proposition~17.9, p.~248, and Theorem~17.10(ii), p.~250]{FHT}. Relative models of fibrations are used as in
\cite[Theorem~15.3, p.~196, and Proposition~15.5, pp.~198--199]{FHT}.

For a connected augmented algebra $A$, write
\[
 \nil(A)=\inf\{n\ge0:(A^+)^{n+1}=0\}.
\]
We use \emph{nilpotence} for this algebraic length and \emph{homology nilpotency} for the invariant obtained by minimising it. All ideals are homogeneous in cohomological degree. Homogeneity in word
length will be specified when needed. The infimum of an empty set is
infinity. We call a surjective quasi-isomorphism \emph{strict} and denote
it by $\sq$.

\begin{definition}\label{def:hnil}
For a minimal Sullivan algebra $M=(\Lambda V,d)$, homology nilpotency
is the invariant in \eqref{eq:hnil-intro}.
A surjective quasi-isomorphism $M\sq C$ with
$(C^+)^{n+1}=0$ is a \emph{strict quotient of length at most $n$}.
Equivalently, it is the quotient by an acyclic differential ideal
$J\unlhd M$ containing $(M^+)^{n+1}$.
\end{definition}

Indeed, a differential ideal $J$ is acyclic if and only if
$M\to M/J$ is a quasi-isomorphism, by the long exact cohomology
sequence of $0\to J\to M\to M/J\to0$.
An isomorphism between minimal models preserves every augmentation
power, so the definition depends only on the rational homotopy type.

We will also use the Toomer invariant \cite{Toomer} $e_0(M)$. It is the least
integer $n$ for which
\[
 M\longrightarrow M/(M^+)^{n+1}
\]
is injective on cohomology
\cite[\S29, Definition, p.~381, and Proposition~29.4,
p.~386]{FHT}. Equivalently,
\[
 e_0(M)=\sup\bigl\{p:\im\bigl(H((M^+)^p)\longrightarrow H(M)\bigr)
                    \ne0\bigr\}.
\]
Thus $e_0(M)$ records the largest word filtration attained by a
representative of a nonzero cohomology class, with value infinity if
these filtrations are unbounded.

A minimal Sullivan algebra is \emph{elliptic} if both its generator
space and its cohomology are finite dimensional. An elliptic minimal
Sullivan algebra is \emph{positively elliptic} if its cohomological
Euler characteristic is positive
\cite[Section~32, unnumbered definition, p.~434, and Proposition~32.10,
p.~444]{FHT}.

\begin{lemma}[Elementary lower and product bounds]\label{lem:elementary}
If a nonzero cohomology class of $M$ has a representative in
$(M^+)^n$, then $\HH(M)\ge n$.
For minimal Sullivan algebras $M_1,M_2$,
\[
 \HH(M_1\otimes M_2)\le\HH(M_1)+\HH(M_2).
\]
If $M$ is formal, then $\HH(M)=\nil H(M)$.
\end{lemma}
\begin{proof}
An acyclic ideal containing $(M^+)^n$ would make the given representative a boundary. This proves the first assertion.

The product inequality is immediate if either invariant is infinite.
Otherwise, tensor strict quotients of lengths $n_1,n_2$. In the target
tensor product the augmentation ideal is generated by the two factor
augmentation ideals. On expanding a product of $n_1+n_2+1$ positive
elements, each summand has at least $n_1+1$ factors from the first
ideal or $n_2+1$ from the second, and therefore vanishes. The tensor
map is a surjective quasi-isomorphism over $\Q$.

Finally, choose a formality morphism $q:M\to(H(M),0)$ inducing
the identity on cohomology, by composing with the inverse of its
cohomology automorphism if necessary. For any $\alpha\in H(M)$,
choose a cocycle $z$ with $[z]=\alpha$. Then $q(z)=\alpha$,
because the target differential is zero. Thus $q$ is surjective,
which proves the upper bound. If $\nil H(M)$ is finite, a longest nonzero product gives
the reverse bound. If it is infinite, nonzero products of arbitrarily
large length imply $\HH(M)=\infty$.
\end{proof}

\begin{lemma}[Regular elimination]\label{lem:regular-elimination}
Suppose a cdga has underlying graded algebra $R\otimes\Lambda(w)$,
with $w$ odd and $dw=g\in R$. If multiplication by $g$ is
injective on $R$, the differential ideal $(w,g)$ is acyclic.
The algebra $R$ need not be a differential subalgebra.
\end{lemma}
\begin{proof}
Write a cycle in the ideal as $z=ga+wb$, with $a,b\in R$.
Since $w$ is odd,
\[
 z-d(wa)=w(b+da).
\]
Write $da=c+we$, where $c,e\in R$. The expression becomes
$w(b+c)$ and is still a cycle. The component without $w$ of its
differential is $g(b+c)$. Injectivity gives $b+c=0$, so
$z=d(wa)$ with its primitive $wa$ in the ideal.
\end{proof}

Applying the lemma successively to odd generators whose differentials
form a regular sequence gives an acyclic kernel for the composite
quotient. For example,
\[
 \bigl(\Lambda(x_{2\ell},y_{2\ell(n+1)-1}),dy=x^{n+1}\bigr)
 \sq\Q[x]/(x^{n+1}),\qquad \ell\ge1,
\]
has a quotient of length $n$. Since $[x]^n\ne0$, the homology
nilpotency of its minimal source is $n$.

\begin{lemma}[Sullivan base change]\label{lem:basechange}
If $P\sq A$ is a surjective quasi-isomorphism and
$P\to P\otimes\Lambda W$ is a relative Sullivan extension, then
\[
 P\otimes\Lambda W\sq A\otimes\Lambda W
\]
is a surjective quasi-isomorphism.
\end{lemma}
\begin{proof}
Use a Sullivan order. An odd generator gives a comparison of mapping cones. For an even generator, filter by polynomial degree at most $k$. The differential preserves this filtration, and the successive quotients compare by shifts of the original quasi-isomorphism. Induction and exactness of increasing unions prove the claim \cite[Lemma~14.2, p.~183]{FHT}.
\end{proof}

A relative minimal Sullivan model may contain linear base terms in the differentials of fibre generators. We call the total Sullivan algebra \emph{absolutely minimal} when its differential has no linear part. To obtain a quotient of the minimal model we shall need surjectivity on indecomposables after removal of the contractible pairs.

Related minimal-source and strict-quotient arguments appear in
\cite[Proposition~2.4, p.~13, and Lemma~2.13, p.~17]{ParentHnil}.

\begin{lemma}[Passing to the minimal factor]\label{lem:capture}
Let $S$ be a simply connected Sullivan algebra and
$q:S\sq C$ a surjective quasi-isomorphism. Suppose the images of
cycles in the indecomposable complex $Q(S)=S^+/(S^+)^2$ span
$Q(C)$. Then a minimal model of $S$ maps surjectively and
quasi-isomorphically to $C$.
\end{lemma}
\begin{proof}
The spanning hypothesis gives $d_{Q(C)}=0$. Write
$S\cong M\otimes\Lambda(V_c,dV_c)$ with $M$ minimal and the second factor generated by contractible pairs \cite[Theorem~14.9, p.~187, proof pp.~188--189]{FHT}.
The cycles in $Q(S)$ are represented by $Q(M)$ and the linear
boundaries $dV_c$. The latter map to zero in $Q(C)$, so
$Q(M)\to Q(C)$ is onto.

Surjectivity on indecomposables implies surjectivity of an algebra map
between connected positively graded algebras. Indeed, lift a homogeneous
element modulo products, and lift the factors in those products by
induction on their smaller positive degrees. Hence $q|_M$ is
surjective. The inclusion $M\to S$ and $q$ are both
quasi-isomorphisms, so their composite $q|_M$ is one as well.
\end{proof}

\subsection*{Retractions and orders of primitives}
We recall the normalised resolution of Cuvilliez, Félix, Jessup and Parent \cite[pp.~118, 120--121]{CFJP}. Let $M=(\Lambda V,d)$ be minimal, $\m=M^+$, and put $F^jM=\m^j$ for $j>0$ and $F^jM=M$ for $j\le0$. We use this convention for all augmentation filtrations. A semifree resolution of the truncation, relative to $M$, has the form
\begin{equation}\label{resolution}
 M\ \lhook\joinrel\longrightarrow\
 L_s=M\otimes(\Q\oplus W_s)
 \xrightarrow[\simeq]{p_s} M/F^{s+1}M,\qquad p_s(W_s)=0 .
\end{equation}
Here the tensor notation describes a free graded module. A well-ordered homogeneous basis of $W_s$ has differential in the submodule generated by $1$ and earlier basis elements. In the filtered minimal choice one has
\[
 D w=b_w+\sum_v c_{wv}v,\qquad b_w\in F^{s+1}M,\quad c_{wv}\in\m.
\]

\begin{lemma}[An acyclic extension]\label{lem:acyext}
For $M=(\Lambda V,d)$ as above there is an acyclic closure
$K=M\otimes\Lambda\bar V\to\Q$, $|\bar v|=|v|-1$, with
\[
 D\bar v=C_v=v-h_v,\quad
 h_v\in M^+\otimes\Lambda^+\bar V ,
\]
using earlier letters in $h_v$. The ideals of the $v$ and of the $C_v$ coincide. If $d$ is quadratic and $\bar V$ has weight zero, $D$ raises weight by one.
\end{lemma}
\begin{proof}
Proceed in Sullivan order. For previous pairs use the triangular coordinates $\bar w,C_w$ with $D\bar w=C_w$, $DC_w=0$. The ideal of the preceding $w$ is that of the $C_w$. Hence $dv$ has at least two $C$-factors in each term. On monomials with $l>0$ factors in all, divide the derivation $C_w\mapsto\bar w$, $\bar w\mapsto0$ by $l$. Its commutator with $D$ is the identity on that component. Applying this homotopy to $dv$ gives $h_v$ with $Dh_v=dv$, retaining a $C$-factor and introducing a barred factor. This proves the induction, including the equality of ideals. In the quadratic case exactly one $C$-factor remains. The same contraction gives $H(K)=\Q$. The module is semifree, since the differential of a barred basis monomial has positive coefficients and thus uses basis monomials of strictly smaller degree.
\end{proof}

\begin{lemma}[Normalised resolution of a truncation]\label{quadres}
For $s\ge1$ one can choose \eqref{resolution} with all new generators of weight $s$, giving weight one to $V$. Write $d_1$ for the quadratic part of $d$, so the subscript denotes the increase of word length. The differential on $L_s$ has the form $D=\delta+D'$ where $\delta$ increases weight by one and $D'$ increases it by at least two. The projection
\[
 (L_s,\delta)\longrightarrow (\Lambda V/F^{s+1},d_1)
\]
is a quasi-isomorphism with acyclic kernel $F^{s+1}M\oplus(M\otimes W_s)$.
\end{lemma}
\begin{proof}
We give the construction because the assertion about the kernel, including its grading, will be used twice. Compare \cite[p.~120]{CFJP}. Denote the quadratic algebra by $A=(\Lambda V,d_1)$ and its truncation by $T$. The length-two part of the increase in $d^2$ gives $d_1^2=0$.

\emph{A bigraded resolution.}
Start with $A\to T$. In increasing cohomological degrees $n$, choose a basis of the cohomology in degree $n$ of the current kernel, represented by cycles homogeneous in weight. Adjoin one free module generator of degree $n-1$ per cycle, mapping it to zero and taking that cycle as its differential. Give the new generator weight one less than its differential.
There are no degree-one coefficients, so these operations add no new elements in degree $n$ and the independence of the chosen classes prevents new cycles in degree $n-1$ modulo the old kernel. Earlier generators have degree at most $n-2$. Thus the coefficients of the differential on them lie in $A^+$, while the coefficient of $1$ lies in $F^{s+1}A$. This is a minimal semifree module resolution $L\to T$ with differential of bidegree $(1,1)$ in degree and weight. Every weight of an added generator is at least $s$, by induction. We show that all are exactly $s$.

\emph{The weights of the generators.}
Resolve $\Q$ over $A$ using the weight convention in Lemma~\ref{lem:acyext}. Denote the resulting acyclic closure by $K$.

In the comparison
\[
  \Q\otimes_A L \ \longleftarrow\ K\otimes_A L\
                       \longrightarrow\ K\otimes_A T
\]
both maps are quasi-isomorphisms by the semifree filtrations. In detail, filter the tensor factor which is semifree by successive basis elements. The cone has acyclic successive quotients, and increasing unions are exact. Splitting the complexes by weight minus cohomological degree gives the isomorphism in each weight separately. The left differential is zero by minimality. On the right the only weights are $0,\ldots,s$. Equivalently this is $K$ truncated in $V$-length. At weights below $s$ its cohomology is unchanged from that of $K$, since the differential raises weight by one. Only the scalar remains there. This proves the assertion about $W_s$ and hence acyclicity of the displayed quadratic kernel, weight by weight.

\emph{Restoring the full differential.}
Replace $d_1$ by $d$ on the base of the resolution. Induct on the cohomological degree of $w\in W_s$. Start with $z=\delta w$ as the proposed value of $Dw$. It lies in the kernel of $p_s$. Its defect $Dz$ has weight at least $s+3$, since the leading term is zero. If the first nonzero part has weight $j$, it is a $\delta$-cycle in the kernel by the already established identity $D^2=0$ on earlier generators. Choose a primitive there of weight $j-1$ and subtract it from $z$. The primitive has degree $|w|+1$. A term containing a module generator has coefficient of length at least two, hence of degree at least four, so only earlier module generators enter. The subtraction strictly raises the first weight of the defect. In fixed degree the weights are bounded because all generators of $V$ have degree at least two and the module generators have nonnegative degrees. Consequently $Dz=0$ after finitely many steps. This defines $Dw$ and preserves the specified leading term. The same elimination of leading terms, now on cycles in the kernel, proves acyclicity for $D$. It follows that $p_s$ is a quasi-isomorphism for the full differential as well.
\end{proof}

The Sullivan truncation criterion of Félix and Halperin \cite[Theorem~4.7]{FH} uses an algebra retraction up to homotopy. The passage to modules uses Hess's theorem $\operatorname{Mcat}=\catz$ \cite{Hess}. Thus $\catz M$ is the least $s$ for which the inclusion in \eqref{resolution} admits a differential $M$\nobreakdash-module retraction. For $a=\catz M<\infty$ and $s\ge a$ we use the convention of Definition~2.1 in \emph{Derived Tensor Powers and the Rational Retraction Index}. In the notation of \eqref{resolution} this reads
\[
 R_s(M)=\max\{0\le j\le s:\exists\,\rho:L_s\to M,\
   \rho|_M=1_M,\ \rho(W_s)\subseteq F^j M\},\qquad r_0(M)=R_a(M),
\]
where $\rho$ is a differential $M$\nobreakdash-module map \cite[Definition, p.~118]{CFJP}. For a rational point the index is zero. Otherwise $a\ge1$, and the new generators have positive degree, so $r_0\ge1$.

Since $\ker p_s=F^{s+1}M\oplus(M\otimes W_s)$, the order condition says $\rho(\ker p_s)\subseteq F^jM$. To compare normalised resolutions, extend the identity on $M$ inductively. The differential of each new generator maps to a cycle in the target kernel. Choose its primitive there. Such comparisons in both directions preserve the kernels, hence transport the order condition.

\begin{lemma}\label{depth}
Write $a=\catz M<\infty$ and $r=r_0(M)$. For $s\ge a$,
\begin{equation}\label{deep}
 Z(F^{s+1}M)\subseteq d(F^{s-a+r}M).
\end{equation}
Conversely, if $F^{s+1}M\subset J\subset F^jM$ for an acyclic differential ideal and $0\le j\le s$, then $\catz M\le s$ and \eqref{resolution} admits a retraction taking $W_s$ to $F^jM$.
\end{lemma}
\begin{proof}
Lemma~1 of \cite[p.~121]{CFJP} supplies $\rho_s$ taking $W_s$ to $F^{s-a+r}M$. A cycle in $F^{s+1}M$ belongs to the acyclic kernel $F^{s+1}M\oplus(M\otimes W_s)$. Apply $\rho_s$ to a primitive in this kernel. For the converse, start with the identity on $M$. If earlier basis elements have been sent to $J$, the prescribed image of $Dw$ is a cycle in $J$, since $b_w\in J$ and $J$ is an ideal. A primitive in $J$ defines the new image. Continuing in the semifree order gives the required retraction.
\end{proof}

The converse gives the last inequality in \eqref{eq:invariant-chain}.
A retraction implies injectivity of $H(M)\to H(M/F^{s+1}M)$, giving
the middle inequality. Products of positive cocycles give the first.

\subsection*{When do the primitives give a quotient?}
There are three requirements. In \eqref{deep} one fills each cycle
separately. In a module retraction the primitives must respect the
relations between cycles. In a strict quotient their multiples
must also form an acyclic ideal. There is an exact way to express
this last requirement using the same resolution.

Let $K_s=\ker p_s$ and take a retraction $\rho$ of order at least
$j$, where $1\le j\le s$. The image $I_\rho=\rho(K_s)$ is a
differential ideal by $M$-linearity. Since $\rho$ fixes $M$,
\[
 F^{s+1}M\subseteq I_\rho\subseteq F^jM,\qquad
 H^i(I_\rho)\cong H^{i+1}(K_s\cap\ker\rho).
\]
The isomorphism is the connecting map for the restriction of
$\rho$ to the acyclic complex $K_s$. Thus the image gives a strict
quotient precisely when the two kernels have acyclic intersection.

Conversely every acyclic ideal $J$ between the displayed powers
arises this way if we allow a semifree resolution as in
\eqref{resolution} with extra contractible pairs. First use
Lemma~\ref{depth} to arrange $I_\rho\subseteq J$. For homogeneous
representatives $z$ of a vector space basis of $J/F^{s+1}M$, adjoin
free module pairs $Du_z=v_z$, $Dv_z=0$ over zero in the truncation.
Take $|u_z|=|z|$ and place $v_z$ before $u_z$ in the semifree order.
Send $u_z$ to $z$ and $v_z$ to $dz$. This preserves the order and
makes $I_\rho=J$. The pairs serve only to describe the ideal.
For estimates on $R_s$ we can return to the normalised resolution
by comparison over the truncation.

\subsection*{Changing the strict quotient}
One can change both the relations and the primitives used to fill them. The following observation explains the role of a distinguished class such as an Euler class.

\begin{proposition}\label{changeideal}
Let $I,J$ be acyclic differential ideals of a simply connected minimal algebra $M$. Every quasi-isomorphism $\phi:M/I\to M/J$ lifts to a differential algebra automorphism $\gamma$ of $M$ with $\gamma(I)\subset J$. The quotients are isomorphic precisely when an automorphism takes $I$ onto $J$.
\end{proposition}
\begin{proof}
Lift $\phi q_I$ through $q_J$ on successive generators. For a new generator, the error in the differential of any preliminary lift is a cycle in $J$. Subtract a primitive in $J$. The resulting endomorphism is a quasi-isomorphism by the identity $q_J\gamma=\phi q_I$, hence an isomorphism by minimality \cite[Theorem~8.1]{Sullivan}. If $\phi$ is injective the same identity gives $\gamma^{-1}J=I$. The reverse implication follows by passing to quotients.
\end{proof}
For a specified Euler cocycle $e$, this comparison carries $q_I(e)$ to $q_J(\gamma e)$. Thus comparing the same fibration requires keeping the class of $e$ as part of the data. For example, if $\gamma e=e+dv$, the substitution $u\mapsto u+v$ extends $\gamma$ to the odd extension $du=e$.

\subsection*{The linear part of a fibration}
We use a minimal relative Sullivan model
\begin{equation}\label{relative}
 A=M_B\longrightarrow \mathcal S=(A\otimes\Lambda W,D)
          \longrightarrow M_F=(\Lambda W,d).
\end{equation}
The linear part $\tau:W\to Q(A)$ of $D$ has degree one and is dual, up to the connecting sign, to the rational homotopy connecting homomorphism \cite[Proposition~15.13, p.~214]{FHT}. Thus injectivity is equivalent to $\tau=0$. In that case the total algebra is minimal. For any strict $A\sq R$, put $\mathfrak b=R^+$. Minimality implies
$d_R\mathfrak b^j\subseteq\mathfrak b^{j+1}$. In $R\otimes\Lambda W$ the relative correction on a letter then satisfies
\begin{equation}\label{pert}
 (D-d)W\subseteq\mathfrak b\otimes(\Lambda W)^+
                   +\mathfrak b^2\otimes\Lambda W
 \qquad(\tau=0).
\end{equation}
This is the source of the difference of one between the coefficients in (I) and (II). At order one in the base, a fibre letter must still be present.

\section{The retraction index of an elliptic space}\label{sec:index}

The definition of $r_0$ involves a choice of retraction and the word
lengths of its values on a semifree resolution. In the elliptic case
the answer can be read from the graded vector space of generators,
even when the differential is neither pure nor quadratic.

\begin{theorem}[The elliptic index formula]\label{ellindex}
Let $X$ be simply connected and rationally elliptic, with minimal
model $M=(\Lambda V,d)$. Put $a_X=\catz X$ and $m=\dim V^{\mathrm{odd}}$.
Then
\begin{equation}\label{indexformula}
 r_0(X)=m=\sum_{i\ge1}\dim_{\Q}(\pi_{2i+1}(X)\otimes\Q).
\end{equation}
More generally, the maximal order of a retraction in \eqref{resolution} is $R_s(X)=s-a_X+m$ at every level $s\ge a_X$.
\end{theorem}

In particular, $s-R_s(X)=a_X-m$ is independent of the truncation.
This has a consequence for strict quotients. If
$F^{s+1}M\subseteq J\subseteq F^jM$ with $J$ acyclic and $0\le j\le s$,
Lemma~\ref{depth} gives
\[
                 (s+1)-j\ \ge\ 1+a_X-m .
\]
Theorem~\ref{ellindex} computes how far a module retraction can go.
Whether an ideal attains the same order is a separate question.

\ifreadingcopy\Needspace*{5\baselineskip}\fi
We first give the consequences for products and cohomology
\cite[Open Problems~3 and~5, p.~132]{CFJP}.

\begin{corollary}\label{cfjpanswers}
For simply connected rationally elliptic spaces $X$ and $Y$,
\[
                   r_0(X\times Y)=r_0(X)+r_0(Y).
\]
If $X$ is also formal and $H=H^*(X;\Q)$, then
\[
                   r_0(X)=\dim_{\Q} QH,\qquad QH=H^+/(H^+)^2 .
\]
Thus $r_0(X)$ counts the elements in a minimal homogeneous generating
set of $H$ as a unital algebra, including generators of both parities.
\end{corollary}
\begin{proof}
The tensor product of the two minimal models is minimal and elliptic.
Its odd generator space is the direct sum of those of the two factors,
so \eqref{indexformula} gives additivity.

For the second assertion use the structure theorem of Félix and
Halperin \cite[Theorem~4.2 and Corollary~4.3, p.~583]{FHFormal1982}.
There is a presentation
\[
 M=(\Lambda U\otimes\Lambda(w_1,\ldots,w_c),d),\qquad
 dU=0,\qquad dw_i=q_i,\qquad H\cong\Lambda U/(q_1,\ldots,q_c),
\]
where the $w_i$ are odd and the $q_i$ form a regular sequence of even
decomposable elements. In particular $QH\cong U$. Let $\mathcal U_0$
and $\mathcal U_1$ be homogeneous bases of the even and odd parts of $U$.
Injectivity of multiplication by each successive $q_i$ gives the
Hilbert series
\[
 \sum_{n\ge0}\dim H^n\,z^n
 =
 \frac{\prod_{u\in\mathcal U_1}(1+z^{|u|})
       \prod_{i=1}^{c}(1-z^{|q_i|})}
      {\prod_{u\in\mathcal U_0}(1-z^{|u|})}.
\]
The left side takes the positive finite value $\dim H$ at $z=1$.
The order of the right side there is $c-\dim U^{\mathrm{even}}$.
Consequently $c=\dim U^{\mathrm{even}}$ and
\[
         \dim V^{\mathrm{odd}}=c+\dim U^{\mathrm{odd}}=\dim QH.
\]
Lifts of a homogeneous basis of $QH$ generate $H$ by induction on
degree, and any generating set maps onto a spanning set of $QH$.
This proves the interpretation in terms of generators.
\end{proof}

The powers of the degree-two class on $\CP^n$ give cup-length $n$ but
only one indecomposable. Both fibres in the opening table have index
two. For $\CP^2\times\CP^2$ this recovers
\cite[Example~6, pp.~131--132]{CFJP}.

\subsection*{Paradis's conjecture}
In his 2012 master's thesis, Philippe Paradis first proposed to read
the index of a formal elliptic space from the indecomposables occurring
in a factorisation of the fundamental class
\cite[\S4.5, Conjecture, p.~82]{Paradis}. His examples start with
spheres, complex projective spaces and products of two copies of
$\CP^n$ \cite[\S\S4.4.1--4.4.3, p.~80]{Paradis}.
The point of taking a \emph{maximum} is particularly clear in his
example of $\mathrm{Sp}(3)/\mathrm U(3)$
\cite[\S4.4.5, p.~81]{Paradis}. With $a^4=2ab$ and $b^2=0$, the
top line is spanned both by $a^6$ and by $a^3b$. The second expression
exhibits both indecomposables.

The quotient in the conjecture is exactly $QH$. Multiplication
requires a choice of representatives in $H$. Paradis discusses the
direct sum interpretation of a graded vector space in
\cite[\S2.1, Remark, p.~15]{Paradis}. We make the role of this
choice explicit.

Let $H$ be a finite-dimensional connected graded-commutative
Poincaré duality algebra over $\Q$. Set $I=H^+$, $QH=I/I^2$,
$m=\nil H$ and $d=\dim_{\Q} QH$. An orientation is any generator
of the top line. Consider expressions
\[
              a_1^{e_1}\cdots a_k^{e_k},\qquad
              a_i\in I,\quad e_i\ge1,
\]
which are orientations and for which $\bar a_1,\dots,\bar a_k$
are independent in $QH$. Denote the largest possible $k$ by
$k_{\rm tot}(H)$ when any representatives are allowed,
$k_{\rm par}(H)$ when each has definite parity, and
$k_{\rm hom}(H)$ when each is homogeneous in cohomological degree.
Take zero when there is no such expression. With mixed parities
we multiply in the order displayed. Clearly
\[
         k_{\rm hom}(H)\le k_{\rm par}(H)\le k_{\rm tot}(H)
                         \le\min\{m,d\}.
\]

\par\vskip-\lastskip\Needspace*{5\baselineskip}
\begin{orientationlemma}[Factorisation in total cohomology]
Every such algebra satisfies $k_{\rm tot}(H)=\min\{m,d\}$.
\end{orientationlemma}
\begin{proof}
The empty product handles $H=\Q$. Otherwise $I^m$ is the top line,
since $I^{m+1}=0$ and the socle is one-dimensional by duality.
Choose a nonzero product of $m$ homogeneous elements of $I$. Write
its odd factors as $z_1,\ldots,z_p$ and its even factors as
$x_1,\ldots,x_q$, with $p+q=m$.

The $\bar z_i$ are independent in $QH$. Indeed a dependence would
express one $z_i$ as a linear combination of the others modulo
$I^2$. On substitution, every term would contain an odd square
or belong to $I^{m+1}$. This proves the assertion if $q=0$.

For $q>0$ choose an even linear combination $L$ of the $x_i$ such
that $z_1\cdots z_p L^q\ne0$. Such a choice exists over $\Q$ since
the coefficient of $t_1\cdots t_q$ in
$z_1\cdots z_p(\sum t_i x_i)^q$ is $q!$ times the original product
up to sign. Thus $\bar L\ne0$, and parity makes it independent
of the $\bar z_i$.

Put $s=\min\{m,d\}$. Complete $\bar z_1,\ldots,\bar z_p,\bar L$
to an independent family of size $s$ by adjoining images of
$b_1,\ldots,b_{s-p-1}\in I$. The polynomial
\[
       z_1\cdots z_p L^{m-s+1}
          \prod_{i=1}^{s-p-1}(L+\lambda b_i)
\]
takes values in $I^m$ and has nonzero constant term. Choose
$\lambda\in\Q^\times$ where its value is nonzero. The $s$ factors
remain independent modulo $I^2$, since subtracting $\bar L$ from
the last ones recovers the $\lambda\bar b_i$.
\end{proof}

Mixed parities can be essential in this lemma, as the one-edge
examples in Section~\ref{graphs} will show. For a formal elliptic
space we can preserve parity throughout.

\begin{theorem}[A total-cohomology version of Paradis's conjecture]\label{thm:paradis}
Let $X$ be simply connected, formal and rationally elliptic, and
$H=H^*(X;\Q)$. Then
\[
              k_{\rm par}(H)=k_{\rm tot}(H)=\dim_{\Q}QH=r_0(X).
\]
\end{theorem}
\begin{proof}
By Corollary~\ref{cfjpanswers}, $d=r_0(X)\le\catz X=m$.
The lemma gives $k_{\rm tot}(H)=d$. We show how to realise a basis
with every factor of definite parity.

Use the presentation in Corollary~\ref{cfjpanswers}. Write $x_1,\ldots,x_c$ for
the even generators of $U$ and $z_1,\ldots,z_t$ for the odd ones.
Set $J=(z_1,\ldots,z_t)H$ and
\[
 T=H/J=\Q[x_1,\ldots,x_c]/(\bar q_1,\ldots,\bar q_c).
\]
The $\bar q_i$ form a homogeneous system of parameters since $T$ is
finite dimensional. They form a regular sequence since the polynomial
ring is Cohen--Macaulay \cite[\S2.1]{BH}. One may localise at the
homogeneous maximal ideal since a nonzero homogeneous kernel
would survive there. Thus $T$ has the pure formal elliptic Koszul
model with differentials $\bar q_i$.

Now restore the odd letters. This is the first use of the
deformation argument proved independently in Lemma~\ref{lem:deformation}.
Take the exterior algebra on the $z_i$ as coefficient algebra,
the $\bar q_i$ as initial relations and the $q_i$ as their
deformations. Lifts of a basis of $T$ form a free basis of $H$
over that exterior algebra. Consequently multiplication by
$z_1\cdots z_t$ identifies $T$ with $J^t$ up to degree shift
and carries its top line to that of $H$.

If $c=0$ the odd product suffices, including the empty product for
the rational point. Otherwise the formal elliptic model of $T$ has
index $c$ by Corollary~\ref{cfjpanswers}. Its category is the
cup-length of $T$, which is therefore at least $c$. Apply the lemma
to $T$. An orientation of $T$ is a product of powers of $c$
representatives of a basis of $QT$. They are all even. Lift them by
polynomials in the $x_i$ and multiply their product, with the same
exponents, by $z_1\cdots z_t$. The module calculation carries this
product to an orientation of $H$. Since all relations are decomposable, the lifted factors together with $z_1,\ldots,z_t$ form a basis of $QH$.
\end{proof}

\subsection*{Why the grading matters}
The following example distinguishes the direct sum convention in
Theorem~\ref{thm:paradis} from a requirement that each factor be
homogeneous in cohomological degree. Take
\[
 H=\Q[x,y]/(xy,x^3-y^2),\qquad |x|=4,\quad |y|=6.
\]
The second relation is regular modulo the first since it is divisible
by neither $x$ nor $y$. The Koszul model is minimal, formal and
elliptic. The basis $1,x,x^2,x^3,y$ gives the orientation $x^3=y^2$
and the index is two. Homogeneous representatives of two independent
indecomposables would be multiples of $x$ and $y$, whose product is zero.
Yet
\[
                        x(y+x^2)=x^3 .
\]
Thus $k_{\rm hom}(H)=1$ and $k_{\rm par}(H)=k_{\rm tot}(H)=2$.
Even the two images in $QH$ are homogeneous. The freedom to choose
representatives of several degrees in $H$ makes the difference.

\subsection*{The lower bound and the obstruction to a larger index}

For the rational point $M=\Q$ one may take $W_s=0$ at every
level, so both assertions hold with $a_X=m=0$. Otherwise $a_X\ge1$.
Write $L_X$ for the homotopy Lie algebra of $X$, whose degree-$i$
part is $\pi_{i+1}(X)\otimes\Q$. By Milnor--Moore, the Hurewicz map induces an isomorphism of graded Hopf algebras $U(L_X)\cong H_*(\Omega X;\Q)$ \cite[Theorem~21.5(iii), p.~293]{FHT}. Here is the precise depth result we use. For a finite-dimensional positively graded Lie algebra $L$ over $\Q$, the graded group $\operatorname{Ext}_{U(L)}^*(\Q,U(L))$ is one-dimensional, concentrated in homological degree $\dim L^{\mathrm{even}}$ \cite[Theorem~36.4, p.~495]{FHT}. In particular the first nonvanishing Ext degree, the depth, is the dimension of the even part of $L$. Since $X$ is elliptic, $L_X$ is finite dimensional, and desuspension changes odd homotopy into this even part.

The depth estimate of \cite[Theorem~3, p.~126]{CFJP} now gives
\[
            m=\dim L_X^{\mathrm{even}}
             =\operatorname{depth} H_*(\Omega X;\Q)\le r_0(X).
\]
This proves one direction of \eqref{indexformula}.

For the reverse bound we use the orientation of $M$. Choose even
generators $x_1,\ldots,x_p$ and odd generators $y_1,\ldots,y_m$.
The elliptic dimension formula and Poincaré duality give
\begin{equation}\label{dimformula}
 \mathcal D=\sum_{i=1}^m |y_i|-\sum_{i=1}^p(|x_i|-1),
 \qquad H^{\mathcal D}(M)\cong\Q .
\end{equation}
Here $\mathcal D$ is the formal dimension. We have $m\le r_0(X)\le a_X$ by the preceding argument. The dimension formula is due to Friedlander and Halperin \cite{FriedlanderHalperin}. For the formula and duality see \cite[Theorem~32.6 and Proposition~38.3]{FHT}.
By \cite[Theorem~3, p.~750]{FHL}, $e_0(M)=a_X$. A class attaining
$e_0$ can be multiplied by a complementary class to give the orientation.
We may therefore fix a cocycle $\Omega\in F^{a_X}M^{\mathcal D}$
representing that orientation. No representative of this class lies
in $F^{a_X+1}M$.

The upper bound compares two integers attached to the orientation.
In the minimal algebra its largest possible order is $a_X$. In the augmented
\v Cech complex on the even generators, horizontal cohomology
in total degree $\mathcal D$ has a single possible monomial,
of total weight $m$. A retraction of
order $j$ can lower weight by at most $s-j$. We shall prove
\[
                         a_X-(s-j)\le m
\]
by lifting the orientation to the \v Cech complex of the resolution
and applying the retraction there. The following lemma justifies
the lift even when the even generators are not closed.

\subsection*{Localisation of the quadratic resolution}

Write $A=(\Lambda V,d_1)$ and $T=A/F^{s+1}A$.
Let $U$ be the localisation of $A$ at a nonempty subset of the
even generators, with $d_1(x^{-1})=-x^{-2}d_1x$. This defines a
differential, since it respects $xx^{-1}=1$ and its square vanishes
on the generators and their inverses. These localisations are
unaugmented $\mathbb Z$-graded cdgas. We localise modules by
extension of scalars with the tensor differential, for both $d_1$
and $d$.

\Needspace*{5\baselineskip}
\begin{lemma}\label{indexloc}
If $P\to T$ is a surjective semifree resolution over $A$, then
$U\otimes_A P$ is acyclic.
\end{lemma}
\begin{proof}
The word filtration of $T$ has finitely many layers, each a sum
of shifts of $\Q$. The point is thus to compute the derived tensor
product of $U$ with $\Q$.

Use the acyclic closure $K=A\otimes\Lambda\bar V$ of
Lemma~\ref{lem:acyext}. In $U\otimes_A K$ the elements
$C_v=D\bar v$ generate the unit ideal, since they generate the ideal
of the $v$ and at least one $v$ is invertible. Write
$1=\sum b_v C_v$ with $|b_v|=-|v|$, and put
$u=\sum_{v\ {\rm even}} b_v\bar v$.
Then $Du-1$ belongs to the ideal generated by $C_v$ for odd $v$
and $\bar v$ for even $v$. These are finitely many odd elements.
Their ideal is nilpotent, so $Du$ is an invertible cycle and
$D(u(Du)^{-1})=1$. This contracts $U\otimes_A K$.

For clarity, resolve $U$ itself by a semifree $A$-module $B$.
Such a resolution works also in negative degrees. Start with free
generators mapping to cycles representing a basis of $H(U)$.
At each stage adjoin generators whose differentials represent a
basis of the kernel on cohomology, mapping them to primitives in
$U$. In the union every kernel class has been killed and the
original classes still map onto $H(U)$.

Tensoring with a semifree module preserves quasi-isomorphisms, by
its basis filtration and exactness of increasing unions. Thus
\[
 B\otimes_A\Q\ \xleftarrow{\simeq}\ B\otimes_A K\
          \xrightarrow{\simeq}\ U\otimes_A K
\]
is a comparison of acyclic complexes. As $B$ is graded free, the
filtration of $T$ now gives acyclicity of $B\otimes_A T$. The
same comparison with $P\to T$ in place of $K\to\Q$ proves the
claim. This argument never requires localisation at a nonclosed
element to preserve arbitrary quasi-isomorphisms.
\end{proof}

\subsection*{An upper bound at every level}

\begin{proposition}\label{resbound}
Suppose $s\ge a_X$ and $0\le j\le s$. If \eqref{resolution} for $M$
has a differential module retraction taking $W_s$ into $F^jM$, then
\[
                              j\le s-a_X+m .
\]
\end{proposition}
\begin{proof}
For $a_X=0$ the bound is immediate. Otherwise use the resolution
of Lemma~\ref{quadres}. Comparison over the
truncation preserves the kernel condition on the retraction $\rho$.
Put $k=s-j$. Give weight one to $V$, weight $s$ to the basis
of $W_s$ and weight $-1$ to each inverse $x_i^{-1}$.

\smallskip\noindent
\emph{A finite filtration quotient.}
For $P=M,L_s$ or any of their localisations, let
\[
 \mathcal F^u P^n
   =\Span\{z\in P^n : z\text{ a monomial of weight }\ge n+u\},
 \qquad P[u,v]=\mathcal F^uP/\mathcal F^{v+1}P
 \quad(u\le v).
\]

Here $n$ is the internal cohomological degree. The differential
raises degree by one and weight by at least one, including on
inverses. Hence it preserves $\mathcal F$ and its associated
graded differential is precisely the quadratic one of
Lemma~\ref{quadres}. The map $\rho$ preserves degree and lowers
weight by at most $k$, since a basis element of weight $s$ maps
to words of length at least $j$. The same holds after localisation
by module linearity.

Set $h=a_X-\mathcal D$. We obtain a map
\[
              \rho:L_s[h,h+k]\longrightarrow M[h-k,h]
\]
which commutes with all localisation maps. In the source the
orientation cocycle $\Omega$ has a well-defined image since it
lies in $\mathcal F^h$. Its image in the target is nonzero in
cohomology. Indeed, a primitive there would lift to a cochain $w$
in $M^{\mathcal D-1}$ with
\[
              \Omega-dw\in\mathcal F^{h+1}M^{\mathcal D}
                         = F^{a_X+1}M^{\mathcal D},
\]
contrary to the choice of $\Omega$.

\smallskip\noindent
\emph{Lifting the orientation.}
Use the augmented \v Cech complex with global column zero,
\[
 \mathcal C^i(P;u,v)=
   \bigoplus_{\substack{I\subseteq\{1,\ldots,p\}\\ |I|=i}}
      \big(P[x_\nu^{-1}:\nu\in I]\big)[u,v],
                  \qquad 0\le i\le p .
\]
The restriction differential is the alternating sum in increasing
order. In column $i$ add $i$ to internal degree and to weight,
and multiply the internal differential by $(-1)^i$. Projection
of the total complex onto column zero is a chain map.

For $P=L_s$, every positive column is acyclic. In fact each of
its finitely many filtration layers is the corresponding piece
of the localised quadratic resolution, split according to weight
minus internal degree. Each piece is acyclic by
Lemma~\ref{indexloc}, since the quadratic differential preserves
that difference. The kernel of the projection is therefore acyclic
by filtration by columns. In the commutative square
\[
\begin{array}{ccc}
 H^{\mathcal D}\mathcal C(L_s;h,h+k)&
   \xrightarrow{\ \rho_*\ }& H^{\mathcal D}\mathcal C(M;h-k,h)\\
 \big\downarrow\scriptstyle{\cong} &&\big\downarrow\\
 H^{\mathcal D}(L_s[h,h+k])&\xrightarrow{\ \rho_*\ }&
 H^{\mathcal D}(M[h-k,h])
\end{array}
\]
the class of $\Omega$ in the lower left has nonzero image on
the right. Thus the upper right group must be nonzero.

\smallskip\noindent
\emph{The top weight.}
Compute horizontal cohomology in the upper right complex first.
Before imposing the filtration interval, its rows come from the
tensor product of $\Lambda(y_1,\ldots,y_m)$ with the complexes
\[
       \Q[x_\nu]\ \lhook\joinrel\longrightarrow\
                 \Q[x_\nu,x_\nu^{-1}]\qquad(1\le\nu\le p)
\]
in columns zero and one. Restriction preserves each Laurent
monomial, so the calculation applies separately to the specified
interval. Only column $p$ survives, with all even exponents
strictly negative. By \eqref{dimformula} the highest possible
internal degree is $\mathcal D-p$. In total degree $\mathcal D$
there is just one candidate,
\[
                       \frac{y_1\cdots y_m}{x_1\cdots x_p}.
\]
Its total weight is $m-p+p=m$. When $p=0$ this calculation
simply gives the top exterior monomial in column zero.

The filtration by internal degree converges since in total degree
$n$ the internal degrees lie between $n-p$ and $n$. The nonzero
group above therefore forces the candidate to lie in the interval.
In particular $h-k\le m-\mathcal D$, which is precisely
$a_X-k\le m$.
\end{proof}

\begin{proof}[Proof of Theorem~\ref{ellindex}]
At $s=a_X$, Proposition~\ref{resbound} gives $r_0(X)\le m$.
The depth estimate above gives the reverse inequality. At each level
$s\ge a_X$, \cite[Lemma~1, p.~121]{CFJP} supplies a retraction of
order at least $s-a_X+r_0(X)$. Proposition~\ref{resbound} shows that
no higher order is possible within the specified range.
\end{proof}

\subsection*{An elliptic retract}

The upper bound at all levels also applies when only a retract of the
fibre is elliptic. This form will be useful in constructing the sharp
examples.

\begin{corollary}\label{retract}
If a simply connected elliptic space $X$ is a rational retract of $F$
and $a=\catz F<\infty$, then
\[
              a-r_0(F)\ge \catz X-\dim_{\Q}\pi_{\mathrm{odd}}(X)_{\Q},
\]
where $\pi_{\mathrm{odd}}(X)_{\Q}$ denotes the direct sum of the
odd rational homotopy groups of $X$.
\end{corollary}
\begin{proof}
Take model maps $M_X\xrightarrow{\iota} M_F\xrightarrow{\pi} M_X$
for the retract. Their composite is a quasi-isomorphism of a minimal
algebra and thus an automorphism. Replacing $\pi$ by $(\pi\iota)^{-1}\pi$ gives $\pi\iota=1$. Both maps preserve all augmentation powers.

At level $s=a$ extend $\iota$ to an $M_X$-module map of the
resolutions over the induced map of truncations. Indeed, for each
additional generator its differential has already been mapped to a
cycle in the kernel of the target projection. Choose a primitive
in that acyclic kernel as its image. Compose the resulting map with
a retraction for $F$ of order $r_0(F)$ and then with $\pi$.
This gives a retraction for $M_X$ at level $a$ since $\pi\iota=1$.
The extra generators have images in $F^{r_0(F)}M_X$ by the kernel
condition. In particular $\catz X\le a$, so Proposition~\ref{resbound}
at level $a$ gives the asserted inequality.
\end{proof}

\begin{proof}[Proof of Theorem~\ref{mainIndex}]
Theorem~\ref{ellindex} computes $R_s$ for every $s\ge a_X$ and gives \eqref{indexformula} at $s=a_X$. Corollary~\ref{cfjpanswers} gives the product and cohomology formulas.
\end{proof}

\section{Regular fibres and linear transgressions}\label{regular}
A relation $dy_i=q_i$ in the fibre becomes a relation with base coefficients in the total space. We shall separate three questions. Does elimination preserve cohomology? Does the resulting quotient come from the minimal model of the total space? How many factors can survive in it? Regularity answers the first question, the linear transgression answers the second, and the order of a primitive controls the third. Theorem~\ref{thm:regular} combines the three answers.

\subsection*{Regular two-stage models of formal elliptic fibres}
\label{sec:formal-elliptic}
We allow both parities among the closed generators. A regular sequence consists here of homogeneous central elements of positive even degree, each regular modulo its predecessors.

\begin{proposition}\label{prop:formal-structure}
A simply connected formal elliptic space has a minimal model
\begin{equation}\label{eq:formal-structure}
 M_F=(S\otimes\Lambda(y_1,\ldots,y_c),d),\qquad
 S=\Lambda U,\quad dU=0,\quad dy_i=q_i\in S,
\end{equation}
where $U$ is finite dimensional and positively graded, its generators
may have either parity, the $y_i$ are odd, and the $q_i$ are homogeneous
decomposable even elements forming a regular sequence. The quotient
$S/(q_1,\ldots,q_c)$ is finite dimensional, and the Koszul projection
onto it is a surjective quasi-isomorphism.
\end{proposition}

This is the two-stage structure theorem of Félix--Halperin
\cite[Theorem~4.2 and Corollary~4.3, p.~583]{FHFormal1982}.
The closed generators represent a minimal set of cohomology algebra
generators, so the relations are decomposable. For a positively elliptic
fibre, $U$ is even and $\dim U=c$, giving the familiar pure model
\cite[Theorem~1, p.~174; Theorem~5 and Corollary~1, pp.~196--198]{Halperin}.
In the general case we call~\eqref{eq:formal-structure} a
\emph{regular two-stage model}. Closed odd generators may occur in the
relations.

We will use regularity after reordering the relations. We recall the
graded argument. The Koszul complex has zero homology in positive
Koszul degree. If $L=K(q_1,\ldots,q_{c-1};S)$, the mapping-cone sequence
for the last relation makes multiplication by $q_c$ surjective on
$H_k(L)$ for $k>0$. These graded modules are bounded below and $q_c$
has positive degree. Surjectivity would express a nonzero element of
least degree as a multiple of an element of smaller degree, which is
impossible. Thus $H_k(L)=0$ for $k>0$, and the same sequence makes
$q_c$ injective on $H_0(L)$. Induction recovers regularity. Permuting
the Koszul generators preserves exactness, so every ordering has the
same property. Evenness of the relations makes the usual Koszul
argument valid in the graded-commutative algebra $S$.

The fibre projection and Lemma~\ref{lem:elementary} give
\begin{equation}\label{eq:fibre-invariant}
 M_F\sq S/(q_1,\ldots,q_c),\qquad
 f=\HH(F)=\nil\bigl(S/(q_1,\ldots,q_c)\bigr).
\end{equation}
Homogeneous here always refers to cohomological degree. The relations
need not be homogeneous in ordinary word length.

\subsection*{Deforming the relations}
The key point is that one can use the same representatives before and after deformation. Only the multiplication table changes.

\begin{lemma}\label{lem:deformation}
Let $R$ be a connected nonnegatively graded algebra and let $S=\Lambda U$, where $U$ is a finite-dimensional positively graded vector space whose generators may have either parity. Let $q_1,\ldots,q_j$ be a homogeneous regular sequence of positive even degrees in $S$. Suppose that homogeneous elements $P_i\in R\otimes S$ satisfy
\begin{equation}\label{eq:deformation}
 P_i=q_i+r_i,\qquad r_i\in R^+\otimes S,
 \qquad |P_i|=|q_i|.
\end{equation}
Then $P_1,\ldots,P_j$ is regular in $R\otimes S$. Choose a homogeneous vector-space basis $\mathcal H_j$ of $S/(q_1,\ldots,q_j)$ and homogeneous representatives in $S$ of its elements. These representatives form a free $R$-basis of
\[
 C_R^{(j)}=(R\otimes S)/(P_1,\ldots,P_j).
\]
\end{lemma}
\begin{proof}
Let $H_j\subset S$ be the span of the chosen representatives. Give $T_i$ degree $|q_i|$. First consider the map
\[
 H_j\otimes\Q[T_1,\ldots,T_j]\longrightarrow S,\qquad
        hT^\lambda\longmapsto hq^\lambda .
\]
Division modulo $(q_1,\ldots,q_j)$ and induction on degree give surjectivity. Regularity gives equality of Hilbert series by the successive exact sequences for multiplication by $q_i$. Since $S$ is of finite type, the map is an isomorphism of graded vector spaces.

Extend scalars to $R$ and substitute $P_i$ for $q_i$ in this map. Filter both sides by increasing fibre degree, giving $R$ weight zero and each $T_i$ weight $|q_i|$. The associated graded map is the original isomorphism tensored with $R$, since every term of $r_i$ has lower fibre degree than $q_i$. The new map is therefore an isomorphism as well. One solves for a preimage by descending fibre degree, and the leading term detects injectivity. This works for arbitrary $R$ as in the statement.

Multiplication by $P_i$ now corresponds to multiplication by the polynomial variable $T_i$. Hence the $P_i$ are regular, and quotienting by them leaves the free $R$-module $R\otimes H_j$. The filtered isomorphism identifies the leading terms of the relation ideal with the ideal generated by the $q_i$. Thus, as graded algebras,
\begin{equation}\label{eq:associated}
 \gr_U C_R^{(j)}\cong R\otimes S/(q_1,\ldots,q_j).
\end{equation}
\end{proof}

\begin{corollary}\label{cor:base-change}
Suppose in addition that $R$ is a cdga, $dU=0$, and $dP_i=0$. Give the $y_i$ odd degrees $|P_i|-1$ and set $Dy_i=P_i$. Then
\begin{equation}\label{eq:koszul-projection}
 \pi_R:\bigl(R\otimes S\otimes\Lambda(y_1,\ldots,y_j),D\bigr)
 \sq C_R^{(j)}
\end{equation}
is a surjective quasi-isomorphism. Under the free-basis identification of Lemma~\ref{lem:deformation}, the differential on $C_R^{(j)}$ acts only on the $R$-coefficients.

If $\rho:R\sq R'$ is a surjective quasi-isomorphism and $P_i'$ is the image of $P_i$, the induced map
\[
 C_R^{(j)}\sq C_{R'}^{(j)}
\]
is also a surjective quasi-isomorphism.
\end{corollary}
\begin{proof}
Eliminate the $y_i$ successively by Lemma~\ref{lem:regular-elimination}. At each step multiplication by the next $P_i$ is injective by Lemma~\ref{lem:deformation}, also after tensoring with the remaining exterior algebra. This proves~\eqref{eq:koszul-projection}.

Every $h\in\mathcal H_j$ has a closed representative in $S$. In these coordinates the quotient is $\bigoplus_{h\in\mathcal H_j} R\,h$ as a complex, and the base change map is the direct sum of the corresponding shifts of $\rho$.
\end{proof}

\begin{remark}\label{rem:regularity}
Regularity is doing essential work. In $\Lambda(x_2,z_2,y_3,v_3)$, with $dy=x^2$ and $dv=xz$, the class of $zy-xv$ is nonzero. It is a degree-five cocycle and there are no degree-four cochains with nonzero differential. The polynomial projection to $\Lambda(x,z)/(x^2,xz)$ kills it. The second relation is a zero-divisor modulo the first. Thus a list of polynomial relations alone need not compute the total cohomology.
\end{remark}

\subsection*{Eliminating the full differentials}
We record the undeformed case of the division argument for later use. Let $q=(q_1,\ldots,q_c)$ be a regular sequence of homogeneous even elements of positive degree in a connected graded algebra $S$ of finite type. Write $Q=(q_i)$ and choose a graded subspace $H$ representing $S/Q$. The graded vector space isomorphism
\begin{equation}\label{grq}
 H\otimes\Q[T_1,\ldots,T_c]\longrightarrow S,\qquad
 hT^\lambda\longmapsto hq^\lambda
\end{equation}
identifies $Q^k$ with the terms of polynomial degree at least $k$. In particular $\gr_Q S\cong(S/Q)[T_1,\ldots,T_c]$, each $T_i$ having filtration degree one.

In a general relative model the $Dy_i$ may themselves contain relation letters. Their terms free of these letters still determine the quotient algebra. The next lemma explains why they suffice for elimination even if they are not closed before passing to the quotient.

\begin{lemma}\label{fullelim}
Let $L$ have underlying graded algebra $C\otimes\Lambda Y$ with $Y$ finite, odd and in positive degrees. Put $p_i=(Dy_i)|_{Y=0}$. If the $p_i$ form a regular sequence in $C$, then
\[
              L\longrightarrow L/(Y,DY)
\]
is a quasi-isomorphism, with underlying quotient algebra $C/(p_i)$.
\end{lemma}
\begin{proof}

Write a cycle in $K=(Y,DY)=(Y,p_1,\ldots,p_c)$ as a sum of components indexed by the number of $Y$ factors, where $c=\dim Y$. The only part of $D$ decreasing this number is the Koszul differential $\partial y_i=p_i$, $\partial C=0$.

Suppose the first nonzero component has $j$ factors. If $j=0$ it belongs to $(p_i)$, hence is a Koszul boundary. If $j>0$ it is $\partial$-closed by the cycle equation in degree $j-1$ and again a Koszul boundary by regularity. In either case write it as $\partial v_{j+1}$ with $v_{j+1}$ having $j+1$ factors. Subtracting $Dv_{j+1}$ raises the least number of factors and uses a primitive in $K$. Since $Y$ is odd and finite, the procedure terminates.
\end{proof}

\begin{lemma}\label{countreg}
In \eqref{eq:formal-structure}, let $\mathfrak s=S^+$ and $Q=(q_i)$. Then
\begin{equation}\label{orderq}
                  \mathfrak s^{f+1}\subset Q\mathfrak s^{r-1}.
\end{equation}
\end{lemma}
\begin{proof}
Formality implies $a=f$ by \eqref{eq:invariant-chain} and Lemma~\ref{lem:elementary}. Each homogeneous $z\in\mathfrak s^{f+1}$ is a cycle in the minimal algebra. By \eqref{deep} there is a primitive $w$ of order at least $r$. Write its component containing exactly one relation letter as $\sum_i y_i w_i$, with $w_i\in\mathfrak s^{r-1}$. The component of $dw$ containing no such letter is $\sum_iq_iw_i=z$.
\end{proof}

\subsection*{Which linear transgressions can be removed?}
In \eqref{eq:formal-structure} write $W=U\oplus Y$ for the indecomposables, with $Y$ spanned by the $y_i$. We seek $Y$ satisfying
\begin{equation}\label{capture}
                            \tau(Y)=\im\tau .
\end{equation}

\begin{proposition}[A rank criterion]\label{rankcriterion}
There is a regular presentation satisfying \eqref{capture} if and only if in every degree $j$,
\[
 \operatorname{rank}(\tau|_{W^j})\le\dim Y^j
       =\dim W^j-\dim (QH^*(F;\Q))^j .
\]
\end{proposition}
\begin{proof}
The relations in \eqref{eq:fibre-invariant} are decomposable, so $QH^*(F;\Q)\cong U$. This gives the dimension formula. Necessity follows from \eqref{capture}.

For sufficiency set $T_j=\tau(W^j)$ and $A_j=\tau(U^j)$. Choose vectors of $Y^j$ whose images give a basis of $T_j/A_j$. Complete them by a basis of the kernel of $Y^j\to T_j/A_j$. By the rank inequality the latter basis has at least $\dim A_j$ elements. Each of their images belongs to $A_j$. Adding a suitable element of $U^j$ to each vector lets us prescribe these images arbitrarily in $A_j$, so choose them to span $A_j$. The new vectors together with the first ones span a complement of $U^j$ mapping onto $T_j$. Because $dU=0$ this shear leaves the relations unchanged, up to the initial invertible change of homogeneous basis. Such a change gives an isomorphic Koszul complex and hence a regular sequence by the permutation argument above. Applying the construction degree by degree proves the claim.
\end{proof}

For example, over $S^4$ with $dw_7=z_4^2$ take the fibre $S^2\times S^3$ with $|x|=2$, $|y|=|u|=3$ and relative differential
\[
                  Dx=0,\qquad Dy=x^2,\qquad Du=z .
\]
Here $U=\langle x,u\rangle$. The relation space $\langle y\rangle$ misses the image $\Q z$ whereas $\langle y+u\rangle$ maps onto it. Both choices give the same relation in the fibre.

\Needspace*{6\baselineskip}
\begin{theorem}\label{thm:regular}
Suppose the fibre admits a regular presentation \eqref{eq:formal-structure} for which \eqref{capture} holds. Then (I) holds. If $\tau=0$, then (II) holds. In particular (I) holds for every positively elliptic fibre and for every TNCZ fibration with formal elliptic fibre.
\end{theorem}
\begin{proof}
\emph{Elimination.} Choose $A\sq R$ with $\mathfrak b^{b+1}=0$. After base change, the terms of $Dy_i$ free of $Y$ have the form $q_i+\eta_i$, where $\eta_i\in\mathfrak b\otimes S$. They form a regular sequence by Lemma~\ref{lem:deformation}. Lemmas~\ref{lem:basechange} and~\ref{fullelim} therefore give
\begin{equation}\label{corequotient}
 \mathcal S\sq C=(R\otimes S)/(q_i+\eta_i)_i.
\end{equation}
The differential on $C$ is induced by $D$. At this stage $DU$ may be nonzero.

\emph{Passage to the minimal model.} The base letters are cycles in $Q(\mathcal S)$. By~\eqref{capture}, each homogeneous $u\in U$ has the same linear transgression as some $y\in Y$ of its degree. Thus $u-y$ represents a cycle in $Q(\mathcal S)$ mapping to the class of $u$ in $Q(C)$. These images and the base images span $Q(C)$, so Lemma~\ref{lem:capture} gives $M_E\sq C$.

\emph{Length.} Write $I=\mathfrak b C$ and $\n=C^+$. Put $\iota=1$ if $\tau=0$ and $\iota=0$ otherwise. By~\eqref{pert} the fibre-constant term of $\eta_i$ lies in $\mathfrak b^2$ when $\iota=1$. Hence in $C$ every $q_i=-\eta_i$ belongs to $I\n^\iota$. Applying~\eqref{orderq} to pure fibre words and separating words with a base factor gives
\[
 \n^{f+1}\subseteq I\n^f+Q\n^{r-1}\subseteq I\n^{r-1+\iota}.
\]
Here $Q$ denotes the image of the relation ideal, and $r\le f$. Each application gains one power of $I$ at a cost of at most $L=f+2-r-\iota$ in word length. More precisely,
\[
 \n^{f+1+bL}\subseteq I^j\n^{f+1+(b-j)L}
 \qquad (0\le j\le b+1).
\]
The last term vanishes since $I^{b+1}=0$. This gives both estimates.

\emph{Two sufficient conditions.} Under TNCZ a lift of each class $[u]$ can be corrected by a boundary to restrict to $u$ itself. Its linear differential is zero, so $\tau u=0$. For a positively elliptic fibre all the $u$ are even. Modulo $(A^+)^2$, the coefficient of a base generator $v$ in $D-d$ on the fibre is a derivation $\theta_v$ of degree $1-|v|$. The equation $D^2=0$ gives $[d,\theta_v]=0$, since $A$ is minimal. A nonzero linear term in $Du$ would give such a derivation of even degree $-|u|$ sending $[u]$ to a nonzero scalar. Applying it to the first vanishing power $[u]^k$ gives a nonzero multiple of $[u]^{k-1}$, a contradiction. In either situation $\tau(U)=0$ and \eqref{capture} holds.
\end{proof}

Each surviving indecomposable needed only a cycle in the linear complex. We now compare this condition with the stronger requirement that all fibre cohomology classes lift.

\subsection*{Normalising the relative model}
\label{sec:normalisation}

Choose a minimal model $A=(\Lambda V,d)$ for $B$ and a relative Sullivan model
\begin{equation}\label{eq:relative-start}
 A\longrightarrow T=(A\otimes S\otimes\Lambda(y_1,\ldots,y_c),D)
 \longrightarrow M_F.
\end{equation}
Reduction modulo $A^+$ gives the fixed minimal fibre model~\eqref{eq:formal-structure}.

\begin{theorem}[Regular two-stage normalisation]\label{thm:thomas}
For a fibration with formal elliptic fibre modelled by~\eqref{eq:formal-structure}, the TNCZ condition is equivalent to the existence of a relative presentation~\eqref{eq:relative-start} in which
\begin{equation}\label{eq:pure}
 DU=0,\qquad Dy_i=P_i\in A\otimes S,
 \qquad P_i\bmod A^+=q_i.
\end{equation}
\end{theorem}

For positively elliptic fibres this is Thomas's criterion~\cite[Theorem~2, p.~73; Theorem~$2'$, p.~78]{Thomas1981}. The following argument treats closed fibre coordinates of both parities and records the kernel compatibility used in the construction of the strict quotient.

Lupton \cite[Propositions~3.1 and~3.2, pp.~123--125]{Lupton1998} treats the model over the cohomology of a formal base and the formality of the total space. For comparison, the filtered model of Vigué-Poirrier discussed by Amann and Kapovitch \cite[Theorem~2.13 and the discussion of (9)]{AK} organises the twisting by a second grading. Here the coordinates on the fibre are prescribed. A section of the quotient on the level of complexes will allow us to correct all the relation letters simultaneously.

\begin{proof}
Assume TNCZ. For each homogeneous generator $u\in U$, lift its fibre cohomology class to a closed element of $T$. Its fibre restriction differs from $u$ by an exact element. Subtract the differential of a lift of a fibre primitive, so that the restriction becomes exactly $u$. The corrected element has the form $u+\eta_u$, where $\eta_u\in A^+T$. Every fibre variable in $\eta_u$ has degree strictly less than $|u|$. These changes of coordinates are triangular in fibre degree and invertible. If $u$ is odd, its corrected homogeneous image has square zero by graded commutativity over $\Q$, so the same substitution is valid for exterior generators. We may therefore assume $DU=0$.

Now put $p_i=(Dy_i)|_{Y=0}$. By Lemmas~\ref{lem:deformation} and~\ref{fullelim} the projection
\[
 \pi:T\sq C_A=(A\otimes S)/(p_i)_i
\]
has acyclic kernel $N=(Y,DY)$. Since $DU=0$, the restriction to $A\otimes S$ is a map of complexes, even though the individual $p_i$ need not be closed. Choose homogeneous representatives in $S$ of a basis of $S/(q_i)$. They form a free $A$-basis of $C_A$ and are closed in $T$ because $DU=0$. They therefore give an $A$-linear section of complexes $\sigma:C_A\to A\otimes S$ of the restricted projection. Define
\[
                   P_i=q_i-\sigma\pi(q_i).
\]
These elements are closed, belong to $N$, and reduce to $q_i$ on the fibre since $\pi(q_i)\in A^+C_A$.

The restriction of $N$ to the fibre maps onto the kernel $\bar N=(Y,q_1,\ldots,q_c)$ of the fibre Koszul projection, as is seen on the displayed ideal generators. Both kernels are acyclic. The exact sequence
\[
 0\longrightarrow N\cap A^+T\longrightarrow N
   \longrightarrow\bar N\longrightarrow 0
\]
shows that $N\cap A^+T$ is acyclic as well. Each $Dy_i-P_i$ is a cycle in this intersection. Choose $\eta_i$ there with $D\eta_i=Dy_i-P_i$. Replacing every $y_i$ by $y_i-\eta_i$ gives~\eqref{eq:pure}. The substitution is invertible, since all fibre letters in $\eta_i$ have degree strictly less than $|y_i|$.

Conversely, if $DU=0$, every representative in $S$ of a class in $S/(q_i)$ lifts as a cycle. Thus fibre restriction is surjective.
\end{proof}

The normalised presentation retains the multiplication created by twisting. For instance, $Dy=x^{f+1}-a$ lifts a fibre basis by closed powers of $x$ while changing the total cup-length.

\begin{remark}[What cup-length alone gives under TNCZ]
Under TNCZ, Leray--Hirsch gives
\[
       \ker H^*(i;\Q)=p^*H^+(B;\Q)\,H^*(E;\Q).
\]
Indeed, a system of lifts of a fibre basis gives the module isomorphism by comparison on the associated graded of the Serre filtration, finite in each degree. With $c_F,c_B$ the two cup-lengths, every product of $c_F+1$ positive classes lies in this kernel. The product of $c_B+1$ such groups vanishes. This gives the multiplicative estimate for cup-length. The improvement by $r-1$ uses the order of the coefficients in \eqref{orderq}, and the passage to homology nilpotency uses the acyclic ideal.
\end{remark}

\section{The maximum for a prescribed fibre}\label{maxima}

The two fibres in the introductory table have the same $f$ and $r$. Their maxima differ because their relations allow different fibre words to survive over a base of given length. We first let the base vary and then prescribe its multiplication.

Fix a formal elliptic fibre $F$ up to rational homotopy equivalence and an integer $b\ge0$. Among fibrations with $\HH(B)=b$, let $\mathcal M(F,b)$ be the supremum of $\HH(E)$ for those admitting a regular presentation satisfying \eqref{capture}. Let $\mathcal M_{\rm inj}(F,b)$ be the supremum for injective fibrations. The product over $\CP^b$ belongs to both classes.

We may fix $S=\Lambda U$ and $Q=(q_1,\ldots,q_c)$ in \eqref{eq:formal-structure} once and for all. Indeed, Proposition~\ref{rankcriterion} achieves \eqref{capture} by adding elements of $U$ to the relation generators after a homogeneous change of basis. Undoing this basis change on the new generators preserves their span and restores the original list of relations. Write $d_i=|q_i|$.

\smallskip
\noindent\emph{A common test for length.}
For a quotient $C$ as in~\eqref{corequotient}, put $I=\mathfrak b C$, where $\mathfrak b=R^+$. Choose the free $R$-basis supplied by Lemma~\ref{lem:deformation} and write the image of each monomial $w$ in $S$ as $\sum_h \rho_h(w)h$. Since $C/I\cong S/Q$ and $I^{b+1}=0$, we have $(C^+)^{(f+1)(b+1)}=0$ even if the base has infinite total dimension. With $\ell(w)$ denoting ordinary word length, we have
\[
 \nil C=\max\{k+\ell(w):0\le k\le b,
           \mathfrak b^k\rho_h(w)\ne0\text{ for some }h\}.
\]
Indeed, a nonzero product of $N$ positive elements has a nonzero term $\beta_1\cdots\beta_k w$ on expansion, with each $\beta_i\in\mathfrak b$ and $k+\ell(w)\ge N$. Conversely, a nonzero coefficient product detects just such a term by freeness. The empty word and $k=0$ are allowed. The test gives an upper bound for $\HH(E)$ because $C$ is a strict quotient. It gives equality whenever the induced differential on $C$ vanishes, by Lemma~\ref{lem:elementary}.

Every word detected at $k$ survives in $C/I^{b-k+1}$, since $I^{b+1}=0$. To bound all such products it will suffice to detect $w$ in an algebra depending only on $F$ and $b-k$, then recover the $k$ factors in a single example over a base of length $b$.

\subsection*{The first maximum}
\begin{theorem}\label{maxone}
For a formal elliptic fibre $F$ the supremum $\mathcal M(F,b)$ over fibrations admitting a regular presentation satisfying \eqref{capture} and with $\HH(B)=b$ is a maximum. It can be attained by a TNCZ fibration with formal base and formal total space, and
\[
 \mathcal M(F,b)=
 \begin{cases}
 \nil(S/Q^{b+1})&\text{if } Q\ne0,\\
 f+b&\text{if } Q=0 .
 \end{cases}
\]
Consequently this is also the maximum over TNCZ fibrations. For a positively elliptic fibre it is the unrestricted maximum.
\end{theorem}
\begin{proof}
Assume $Q\ne0$ and write $\lambda_j=\nil(S/Q^{j+1})$. These numbers are finite by~\eqref{grq}, since $S/Q$ is finite dimensional. In~\eqref{corequotient} the image of $Q$ is contained in $I$. Thus for $0\le k\le b$ we have a graded algebra map
\[
             S/Q^{b-k+1}\longrightarrow C/I^{b-k+1}.
\]
A fibre word $w$ detected at $k$ is nonzero in the source. Multiplication by $q_1^k$ embeds that source linearly into $S/Q^{b+1}$, since in~\eqref{grq} it just increases the exponent of $T_1$ by $k$. Apply this embedding to a longest surviving word in the source. Since $q_1$ is decomposable, we get
\[
 k+\ell(w)\le k+\lambda_{b-k}\le 2k+\lambda_{b-k}\le\lambda_b .
\]
This proves the upper bound.

Consider the formal base with cohomology
\[
 R_b=\Q[z_1,\ldots,z_c]/(z_1,\ldots,z_c)^{b+1},
 \qquad |z_i|=d_i.
\]

Take a minimal model $A\sq R_b$. For $b>0$, $z_1^b\ne0$ gives $\HH(B)=b$ by formality. For $b=0$ take a point and put all the $z_i$ equal to zero. Choose closed lifts $\widetilde z_i$ and define
\[
                  DU=0,\qquad Dy_i=q_i-\widetilde z_i .
\]

We use Sullivan realisation for this and the subsequent extensions \cite[Proposition~17.9, p.~248, and Theorem~17.10(ii), p.~250]{FHT}. The models are simply connected and of finite type.
The generators of $U$ lift to cycles, so the fibration is TNCZ. Lemma~\ref{lem:basechange} and Corollary~\ref{cor:base-change} give quasi-isomorphisms to the algebra with zero differential
\[
  (R_b\otimes S)/(q_i-z_i)_i\cong S/Q^{b+1},
\]
where the isomorphism eliminates the $z_i$. This proves formality of the total space and gives $\HH(E)=\lambda_b$ by Lemma~\ref{lem:elementary}.

If $Q=0$, finiteness forces $S$ to be exterior on $f$ odd generators. The graded algebra in \eqref{corequotient} is $R\otimes S$. The resulting upper bound $b+f$ is attained by the product over $\CP^b$. The last assertions follow from Theorem~\ref{thm:regular}.
\end{proof}

Thus the numerical answer is independent of the regular presentation. When $Q\ne0$ we can also test sharpness of (I) without constructing a base. Put $\mathfrak s=S^+$ and $L=f+2-r$. Applying \eqref{orderq} successively to $f+1$ factors gives
\[
 \mathfrak s^{f+1+bL}\subseteq Q^j\mathfrak s^{f+1+(b-j)L}\quad (0\le j\le b+1).
\]
At $j=b+1$ the remaining exponent is $r-1$. Equality in (I) for some TNCZ fibration is equivalent to $\mathfrak s^{f+bL}\not\subseteq Q^{b+1}$.

\subsection*{The injective maximum}
When $\tau=0$, a term of positive fibre degree may occur with a single base factor. A term of fibre degree zero requires at least two base factors. We encode both conditions by independent parameters.

For each $i$ let $\mathcal U_i$ be the set of basis monomials $u$ in $S$ with $0<|u|\le d_i-2$. Introduce independent generators
\[
 |a_{iu}|=d_i-|u|\quad(u\in\mathcal U_i),\qquad
 |s_i|=|t|=2,\qquad |v_i|=d_i-2 .
\]
Here $d_i\ge4$ is even. In particular $s_i,v_i$ are even, including the case when both have degree two. We use the free graded-commutative algebra on the displayed symbols. Put
\begin{equation}\label{universal}
 \begin{split}
 R_b^*&=\Lambda(t,a_{iu},s_i,v_i)/(\text{words of length greater than }b),\\
 C_b^*&=(R_b^*\otimes S)\Big/\Big(q_i+
               \sum_{u\in\mathcal U_i}a_{iu}u+s_iv_i\Big)_i .
 \end{split}
\end{equation}
For an empty set of relations only $t$ is used. An admissible monomial $u$ gives an odd parameter $a_{iu}$ precisely when $|u|$ is odd. All products respect graded signs.

\begin{theorem}\label{maxinj}
For every formal elliptic fibre one has
\[
                      \mathcal M_{\rm inj}(F,b)=\nil C_b^* .
\]
The maximum is attained by a TNCZ fibration with formal base and formal total space, under injectivity.
\end{theorem}
\begin{proof}
Finiteness follows from Lemma~\ref{lem:deformation}. Realise $R_b^*$ with zero differential by its minimal model and lift each parameter to a cycle. The class $t^b$ gives $\HH(B)=b$. Keep $DU=0$ and take for $Dy_i$ the lifted relation in \eqref{universal}. Every term is decomposable in the absolute algebra, so $\tau=0$ and the relative model is minimal as an absolute algebra. The fibre basis lifts and the quotient \eqref{corequotient} is $C_b^*$ with zero differential. This realises the asserted value.

For the upper bound let $C$ be the quotient~\eqref{corequotient} for any injective fibration. Take a fibre word $w$ detected at $k$ in the common test, and put $m=b-k$. We need to specialise a constant coefficient to an arbitrary element of $(R^+)^2$. Such an element may be a sum of products. Introduce an independent variable $c_i$ of degree $d_i$ and weight two for this coefficient, giving each $a_{iu}$ weight one. Define
\[
 A_m=\Lambda(a_{iu},c_i)/(\text{weight}>m),\qquad
 \mathcal P_m=(A_m\otimes S)\Big/
       \Big(q_i+\sum_{u\in\mathcal U_i}a_{iu}u+c_i\Big)_i .
\]
The map sending the parameters to the corresponding coefficients of $\eta_i$ and fixing $S$ induces a graded algebra map
\[
                         \mathcal P_m\longrightarrow C/I^{m+1}.
\]
Indeed $R^1=0$, and the constant coefficient has base order at least two by~\eqref{pert}. We use only the underlying graded algebras. It follows that $w\ne0$ in $\mathcal P_m$.

We recover the $k$ base factors by an injective linear map of degree $2k$,
\begin{equation}\label{balanced}
               \mathcal P_m\longrightarrow C_b^*,\qquad
       z\longmapsto t^k z\big|_{c_i=s_iv_i}.
\end{equation}
To see this, first omit both truncations. Substitution carries the relations to the relations. Multiplication by $t^k$ then kills every coefficient of weight greater than $m$ in the truncated target. On coefficients the resulting map $A_m\to R_b^*$ sends distinct basis monomials to distinct basis monomials,
\[
             a^\mu c^\nu\longmapsto
             t^k a^\mu\prod_i(s_iv_i)^{\nu_i},
             \qquad k+|\mu|+2|\nu|\le b .
\]
The $s_i,v_i$ are even, and the same exterior restrictions on the $a_{iu}$ hold on both sides. By Lemma~\ref{lem:deformation} the two quotients are free over their coefficient algebras on the \emph{same} representatives of $S/Q$. On every summand~\eqref{balanced} is precisely the coefficient injection just proved. Thus $t^k w\ne0$ in $C_b^*$, giving $k+\ell(w)\le\nil C_b^*$ as required.
\end{proof}

The two maxima use the same length argument. In Theorem~\ref{maxone} one recovers the base factors by multiplication by powers of a relation. Here the extra generator $t$ serves that purpose. In the upper bound the factorisation $s_iv_i$ enters only in~\eqref{balanced}, after the specialisation to arbitrary sums of products has been accounted for.

\subsection*{Products of projective spaces}
Both maxima have a closed form for products of complex projective spaces. The same proof allows the degrees of the even generators to vary.

\begin{theorem}\label{projproducts}
Suppose the minimal model of the fibre is generated by $c\ge1$ pairs $x_i,y_i$, with $|x_i|\ge2$ even, $dx_i=0$ and $dy_i=x_i^{n_i+1}$, $n_i\ge1$. Write $f=\sum_i n_i$ and $d=\max_i n_i$. The unrestricted and injective maxima are respectively
\[
                   f+b(d+1),\qquad f+bd .
\]
Each maximum is attained over a formal base with at most one cohomology generator of positive degree.
\end{theorem}
\begin{proof}
The regular quotient and its top product give the asserted $f$. The fibre is positively elliptic. In \eqref{corequotient} take $L=d+1$ in the unrestricted case and $L=d$ under injectivity. Give a nonzero term $\beta x^\mu$ weight $|\mu|+kL$, where $k$ is largest with $\beta\in(R^+)^k$. A nonzero product of $N$ elements of $C^+$ has, on expansion, a surviving term of weight at least $N$.

Replace $x_i^{n_i+1}$ by $-\eta_i$. In the first case every replacement term has weight at least $d+1$. Under injectivity mixed terms have weight at least $d+1$ and pure base terms have weight at least $2d\ge d+1$. Thus no replacement decreases weight. Each lowers the sum of the cohomological degrees of the fibre generators, so reduction terminates. Some reduced term survives, and its weight is at most $f+bL$. This proves both bounds.

Reorder so that $n_1=d$. For $b=0$ a point suffices. For $b\ge1$ use $R=\Q[z]/(z^{b+1})$ with $|z|=(d+1)|x_1|$ or $d|x_1|$ and change only the first relation to
\[
                 x_1^{d+1}=z\qquad\text{or}\qquad x_1^{d+1}=zx_1.
\]

The first construction extends the examples of \cite[Examples~2 and~3, p.~130]{CFJP}. Lift $z$ to a cycle in the minimal base and keep the $x_i$ closed. Both fibrations are TNCZ and the second is injective. In their respective monic quotients,
\[
             x_1^{d+bL}\prod_{i>1}x_i^{n_i}
                 =z^b\prod_i x_i^{n_i}\ne0.
\]
Indeed, the reduced monomials form a free basis over $R$. These quotients have zero differential, so the product on the left proves sharpness.
\end{proof}

\subsection*{The last nonzero differential}
The exponent $d$ has an intrinsic interpretation for projective products.
Following \cite[p.~132]{CFJP}, use the decreasing word filtration on the
minimal model and write the Ginsburg invariant \cite{gins} as
$l_0(F)=\min\{k\ge0:E_{k+1}=E_\infty\}$. In the factor with
$dy_i=x_i^{n_i+1}$, the differential pairs
\[
                y_i x_i^h\longmapsto x_i^{n_i+1+h}
                         \qquad (h\ge0).
\]
Each pair has length jump $n_i$, while $1,x_i,\ldots,x_i^{n_i}$ are permanent. Total length makes the associated graded a tensor product. Künneth over $\Q$ identifies each successive page with the tensor product of the corresponding pages. Tensoring with the other units detects each factor differential, and all differentials after page $d$ vanish. Thus $l_0(F)=d$, giving the maxima $f+b(l_0(F)+1)$ and $f+b\,l_0(F)$.

Theorem~\ref{ellindex} gives $r=c$ by counting the odd generators $y_i$. In particular both $\CP^3\times S^2$ and $\CP^2\times\CP^2$ have index two. For the latter see also \cite[Example~6, pp.~131--132]{CFJP}. Subtracting the actual maximum from its conjectured bound gives the same difference in each column,
\[
                       b\left(\sum_i(n_i-1)-(d-1)\right).
\]
For $b>0$ this vanishes precisely when at most one $n_i$ exceeds one.

At $b=1$, moving one unit from the second exponent to the first in $(4,2,1)$ raises both maxima by one while $f=7$ and $r=3$ stay fixed.
\begin{intexttable}
\begin{tabular}{@{}lcc@{}}
\toprule
Fibre & All fibrations & With injectivity\\
\midrule
$\CP^4\times\CP^2\times S^2$ & $12$ & $11$\\
$\CP^5\times S^2\times S^2$ & $13$ & $12$\\
\bottomrule
\end{tabular}
\end{intexttable}
\noindent Here $d$ rises from four to five. The transfer $(3,3,1)\to(3,2,2)$ leaves $d$ and both maxima unchanged.

\begin{proof}[Proof of Theorem~\ref{mainA}]
Theorem~\ref{thm:regular} gives (I) when some regular presentation satisfies \eqref{capture}. This includes every positively elliptic fibre and every TNCZ fibration with formal elliptic fibre. Injectivity is equivalent to $\tau=0$, so the same theorem gives (II) for all formal elliptic fibres under injectivity. Taking $|x_i|=2$ in Theorem~\ref{projproducts} proves both assertions about maxima.
\end{proof}

\subsection*{Fixing both endpoints}
Now fix a simply connected formal base $B$ of finite rational type and a fibre of rational type $\CP^q$, $q\ge1$. Write $R=H^*(B;\Q)$, $I=R^+$ and $\nil R=b<\infty$. The coefficient algebra need not have Poincaré duality or even be finite dimensional.

\begin{lemma}\label{centering}
Every such fibration has a strict quotient with zero differential
\[
 C=R[x]/(x^{q+1}+c_2x^{q-1}+\cdots+c_{q+1}),\qquad
               |x|=2,\quad c_i\in R^{2i}.
\]
All lists of coefficients occur. Injectivity is equivalent to $c_{q+1}\in I^2$ in this presentation.
\end{lemma}
\begin{proof}
Let $A$ be the minimal base model. For the fibre generators $x,y$ with $dy=x^{q+1}$, degree forces $Dx\in A^3$ and $Dy=x^{q+1}+\alpha_1x^q+\cdots+\alpha_{q+1}$, since $A^1=0$. The coefficient of $x^q$ in $D^2y$ gives $(q+1)Dx+d\alpha_1=0$. Thus $x+\alpha_1/(q+1)$ is closed, and in this variable the term of degree $q$ disappears. The remaining coefficients are closed by independence of the powers. Project onto $R$ and eliminate the monic relation by Theorem~\ref{thm:regular}.

Only the constant coefficient can have a linear part. A class in $I^2$ admits a decomposable representative, hence all its representatives are decomposable by minimality of $A$. Conversely $A\to R$ preserves products. This proves the criterion. Lifting arbitrary coefficients by cycles defines $Dy$ with $Dx=0$.
\end{proof}

For instance, over $\HP^2$ with generator $t$ of degree four, the $\CP^3$ extension $Dy=x^4-t^2$ is minimal. Although $x^4$ comes from the base, the fibre inclusion is injective.

\begin{theorem}\label{segre}
Define the Segre coefficients $s_j\in R^{2j}$ by the formal identity
\[
           \sum_{j\ge0}s_jT^j=\left(1+\sum_{i=2}^{q+1}c_iT^i\right)^{-1}.
\]
Then
\begin{equation}\label{segreval}
       \HH(E)=q+\max\{k+j:I^ks_j\ne0,\ k,j\ge0\}.
\end{equation}
The maximum over fibrations with these two endpoints is
\begin{equation}\label{bothends}
 q+\max\left\{ k+\sum_{i=2}^{q+1}i n_i:
             I^k\prod_{i=2}^{q+1} V_i^{n_i}\ne0\right\},
\end{equation}
where $k,n_i\ge0$ and $V_i=R^{2i}$. For the injective maximum replace $V_{q+1}$ by $R^{2q+2}\cap I^2$.
\end{theorem}
\begin{proof}
By Lemmas~\ref{centering} and~\ref{lem:elementary}, $\HH(E)=\nil C$. For this monic quotient the common test needs just one coordinate. Let $\rho:C\to R$ select the coefficient of $x^q$ in the basis $1,x,\ldots,x^q$. If $zx^n\ne0$ with $z\in I^k$, take the highest exponent $\nu$ occurring in its reduced expression. Each reduction lowers the exponent of $x$, so $\nu\le n$. Multiplying by $x^{q-\nu}$ moves that coefficient unchanged to the top, with no further reduction. Thus $\rho(zx^{n+q-\nu})\ne0$ and $k+n\le k+n+q-\nu$.

The numbers $\rho(x^{q+j})$ start with $1$ at $j=0$ and are zero for $-q\le j<0$. Multiplying the relation by $x^{j-1}$ for $j\ge1$ and applying $\rho$ gives the recurrence of the reciprocal series,
\[
                s_j=-\sum_{i=2}^{q+1}c_i s_{j-i},
                \qquad s_\nu=0\quad(\nu<0).
\]
Hence $\rho(x^{q+j})=s_j$ for $j\ge0$. The top-coordinate test gives~\eqref{segreval}, since $I^ks_j\ne0$ is exactly the condition that some product of $k$ positive base factors times $x^{q+j}$ has nonzero top coefficient. Every nonzero term of the reciprocal involves at most $b$ factors of index at most $q+1$, so $s_j=0$ for $j>b(q+1)$.

Expanding the reciprocal gives the upper bound in \eqref{bothends}, where powers of subspaces denote spans of products. Conversely suppose $z\prod_{i,\ell}v_{i\ell}\ne0$, with $z\in I^k$, $1\le\ell\le n_i$ and $v_{i\ell}\in V_i$. Put $c_i=\sum_\ell t_{i\ell}v_{i\ell}$ with independent rational parameters. In $zs_{\sum i n_i}$ the coefficient of $\prod_{i,\ell}t_{i\ell}$ is
\[
                 (-1)^{\sum n_i}(\textstyle\sum n_i)!\,
                              z\prod_{i,\ell}v_{i\ell}.
\]
All factors being polarised have even degree. A linear functional detecting this vector gives a nonzero scalar polynomial, which has a nonzero value over $\Q$. Lemma~\ref{centering} realises that specialisation. The same proof works in the smaller space of constant coefficients.
\end{proof}

\begin{example}\label{789}
Take $B=\HP^2$ with $R=\Q[a]/a^3$, $|a|=4$, and $q=5$. The relation is
\[
                   x^6+\alpha ax^4+\beta a^2x^2=0.
\]

The only coefficients of positive index that can be nonzero are $s_2=-\alpha a$ and $s_4=(\alpha^2-\beta)a^2$. In \eqref{segreval} the term $s_0$ allows $k=2$, $s_2$ allows at most $k=1$, and $s_4$ requires $k=0$. Thus the value is $7$ at the origin, $8$ if $\beta=\alpha^2\ne0$, and $9$ if $\beta\ne\alpha^2$. All these fibrations are injective and TNCZ. In the middle case two contributions to $s_4$ cancel. Merely recording which coefficients of the original polynomial vanish would miss this possibility.
\end{example}

With several relations we can still maximise over coefficients. The model over the cohomology of a formal base and the formality of the total space under TNCZ are discussed by Lupton \cite[Propositions~3.1 and~3.2, pp.~123--125]{Lupton1998}. Our upper bound also applies when the quotient carries a nonzero differential.

\begin{proposition}[Finite coefficient test]\label{fixedend}
Keep $B,R,I,b$ as above and fix any formal elliptic fibre $F$. With the notation of \eqref{universal}, form the graded algebras
\[
 \begin{aligned}
 C(\lambda)&=(R\otimes S)/
       \Big(q_i+\sum_{u\in\mathcal U_i}\lambda_{iu}u+\lambda_{i0}\Big)_i,\\
 &\hspace{8mm}\lambda_{iu}\in R^{d_i-|u|},\qquad \lambda_{i0}\in R^{d_i}.
 \end{aligned}
\]
For fibrations with a presentation satisfying \eqref{capture}, the maximum of $\HH(E)$ is $\max_\lambda\nil C(\lambda)$. Restricting each $\lambda_{i0}$ to $R^{d_i}\cap I^2$ gives the injective maximum. Both maxima are attained by TNCZ fibrations with formal total space.

These are finite polynomial tests given the coefficient spaces, their products in the degrees used in reduction, and the subspaces $\Ann_R(I^k)$ in the resulting degrees for $0\le k\le b$.
\end{proposition}
\begin{proof}
Use the formality projection of the base in \eqref{corequotient}. The underlying graded algebra is of the indicated form, with the stated restriction when $\tau=0$. Conversely lift the coefficients to cycles in the minimal base, using sums of products of cycles for constants required to lie in $I^2$. Keep $U$ closed and use the lifted relations as the differentials of the $y_i$. The fibre classes lift, and in the restricted case $\tau=0$. Corollary~\ref{cor:base-change} gives a quasi-isomorphism to $C(\lambda)$ with zero differential. This proves both assertions about maxima.

For the finite test choose scalar coordinates in homogeneous bases of the allowed coefficient spaces. There are only finitely many by finite type. Even the restriction to $I^2$ for a constant coefficient is a linear condition. By the common test at the start of this section, a length $k+\ell(w)$ is detected exactly when
\[
        \rho_h(w)\notin\Ann_R(I^k)
             \qquad\text{for some }h.
\]
We need only consider $0\le k\le b$ and $k+\ell(w)\le f+b(f+2-r)$ by Theorem~\ref{thm:regular} applied to the realisations just constructed.

Each coordinate $\rho_h(w)$ is polynomial in the scalar parameters. Indeed, decompose $w$ by~\eqref{grq} and substitute the deformed relations for the $q_i$. Every correction lowers fibre degree, so repeating this operation terminates. Modulo $\Ann_R(I^k)$ the resulting vector polynomial is either identically zero or has a nonzero value at some rational specialisation. This decides each of the finitely many tests.
\end{proof}

\begin{remark}
Low degrees alone cannot supply the annihilators in Proposition~\ref{fixedend}. For arbitrary $N>6$ consider two graded algebras with basis
\[
               1,\quad a_4,\quad z_6,\quad (z^2)_{12},
               \quad h_{2N},\quad t_{2N+4}.
\]
Subscripts indicate degrees. In the first algebra the only nonzero product of basis elements of positive degree is $z\cdot z=z^2$. In the second impose also $ah=t$. Both are realised by simply connected formal bases with $b=2$, and they agree below degree $2N$.

For $F=\CP^1$ one has $V_2=\Q a$ and $a^2=0$. In \eqref{bothends} the term with $n_2=0$ yields $3$ in both cases. With $n_2=1$ the largest allowed $k$ changes from zero to one because $Ia$ changes from zero to $\Q t$. Thus the unrestricted maximum increases from $3$ to $4$. The injective maximum stays at $3$ since $V_2\cap I^2=0$ in both algebras.
\end{remark}

\section{Filtrations and injectivity on rational homotopy}\label{filtration}

In the relation $x^{d+1}=zx$ of Section~\ref{maxima}, gaining one
factor from the base allows a loss of $d$ letters in the fibre.
For a general fibre we ask how much the order of a word can drop
when we take a primitive. An acyclic ideal containing $F^{s+1}M$
and contained in $F^{s-e}M$ bounds this loss by $e+1$ for cycles
of order $s+1$. It also keeps their primitives in a common ideal.
We shall see why the same number $e+1$ occurs as the coefficient
of $b$ in a bound for the total space.

\subsection*{Transporting ideals through a fibration}

Write $M=M_F$ and suppose the fibration $F\to E\to B$ is injective,
so $\tau=0$ in \eqref{relative}. Take a strict quotient $A\sq R$ of
length $b=\HH(B)<\infty$, put $\mathfrak b=R^+$ and let
$T=(R\otimes M,D)$ be the algebra obtained by base change.

\begin{theorem}[Transport of ideals]\label{transport}
Let $h\ge1$ and $e\ge0$ be integers. Suppose that, for
$s=h+\ell(e+1)$ with $0\le\ell\le b$, there are acyclic
differential ideals $J_s$ of $M$ satisfying
\begin{equation}\label{bands}
                  F^{s+1}M\subseteq J_s\subseteq F^{s-e}M .
\end{equation}
Then $\HH(E)\le h+b(e+1)$.
\end{theorem}
\begin{proof}
Set $L=e+1$, $s_\ell=h+\ell L$ and $I_\ell=J_{s_\ell}$.
At base order $j$ use the ideal with threshold $s_b-jL$.
The identity $s_\ell-e=s_{\ell-1}+1$ gives
$I_\ell\subseteq F^{s_{\ell-1}+1}M\subseteq I_{\ell-1}$
for $\ell\ge1$. Thus the choices are automatically nested.
Put
\begin{equation}\label{eq:staircase}
                 \mathcal J=\sum_{j=0}^b\mathfrak b^j\otimes I_{b-j}.
\end{equation}
This is a graded ideal. On the $j$th summand write $\ell=b-j$.
The fibre differential preserves $I_\ell$. A correction that raises
base order by $q\ge1$ lowers fibre length by at most $q-1$, since it
replaces just one letter and, for $q=1$, must retain a letter by
\eqref{pert}. The base differential also satisfies this estimate.
For $q\le\ell$ the new fibre order is at least
\[
                 s_\ell-e-(q-1)=s_{\ell-q}+1+(q-1)e .
\]
This puts the term in $\mathfrak b^{j+q}\otimes I_{\ell-q}$.
For $q>\ell$ it vanishes. Thus $D\mathcal J\subseteq\mathcal J$.

Filter by base order. Nesting identifies the $j$th graded piece
of $\mathcal J$ with
$(\mathfrak b^j/\mathfrak b^{j+1})\otimes I_{b-j}$, as one sees by
splitting the base powers as graded vector spaces. Only the fibre
differential acts there, with the tensor sign. These pieces are
acyclic, hence so is $\mathcal J$ by finiteness of the filtration.

Finally $L\ge1$ gives $s_b+1-j\ge s_{b-j}+1$ for $j\le b$.
Expanding $(T^+)^{s_b+1}$ according to the number $j$ of base factors
therefore puts it in $\mathcal J$. Injectivity makes the original
relative model minimal, so Lemma~\ref{lem:basechange} gives
$M_E\sq T\sq T/\mathcal J$.
\end{proof}

Taking $h=f$ and $e=f-r$ gives the criterion in Theorem~\ref{mainB}.

\smallskip\noindent
\emph{A limitation of the criterion.}
For an elliptic fibre, already the first ideal of \eqref{bands}
gives a strict quotient of length at most $h$, so $h\ge f$.
It also forces $e\ge a-r$ by Lemma~\ref{depth} and
Theorem~\ref{ellindex}. Indeed $h-e\le R_h=h-a+r$ if $h-e>0$,
and otherwise $e\ge h\ge a$. Thus even allowing a different initial
level cannot lower the right side of Theorem~\ref{transport} below
$f+b(a+1-r)$. For $F=\CP^2\times\CP^2$, this gives $4+3b$ as
a lower limit on the \emph{estimate}, whereas the exact injective
maximum is $4+2b$ by Theorem~\ref{projproducts}. The estimate
controls the order of an entire primitive. The projective
calculation only charges for changing one relation.
Section~\ref{graphs} will exploit this distinction when the
relations overlap. We first ask when the ideals themselves attain
the order allowed by the index.

\subsection*{Choosing ideals by means of a filtration}

Let $C$ be a connected cdga of finite type with $C^1=0$ and
$dF^j C\subseteq F^{j+1}C$ for $j\ge1$. Quotients of simply connected minimal Sullivan algebras of finite type have these properties. Consider a decreasing
filtration by graded subspaces $G^j$, with $G^j=C$ for $j\le0$,
$G^1=C^+$ and, for a fixed integer $e\ge0$,
\begin{equation}\label{good}
 F^j C\subseteq G^j\subseteq F^{j-e}C,\qquad
 dG^j+C^+G^j\subseteq G^{j+1}\qquad (j\ge0).
\end{equation}
We call $j$ the weight of $G^j/G^{j+1}$ and $e$ the excess allowed
by the filtration. The differential induces a map $\partial$ from
weight $j$ to weight $j+1$. We say that $G$ is exact above $h$ if,
for every $j>h$, the kernel of this map equals the image from weight
$j-1$. In symbols, $H_{[j]}(\gr_G C,\partial)=0$ for $j>h$,
where the brackets refer to weight.

\begin{lemma}[Selection of ideals]\label{selection}
Suppose \eqref{good} holds and $G$ is exact above an integer $h\ge0$.
Then for every $s\ge h$ there is an acyclic differential ideal
\[
                    G^{s+1}\subseteq J_s\subseteq G^s .
\]
Any such choices are nested. If $C=M$ is minimal, $h=\catz M$
and $e\le h$, then $r_0(M)\ge h-e$.
\end{lemma}
\begin{proof}
The truncation of $(\gr_G C,\partial)$ to weights $j\ge s$
can have cohomology only at its first weight. Remove the kernel
there by choosing a homogeneous complement $U$ to $\ker\partial$
in $G^s/G^{s+1}$. Let $J_s$ be the inverse image of $U$ in $G^s$.
It is a differential ideal since $d$ and multiplication by $C^+$
send it into $G^{s+1}$. Its complex of symbols is
\[
       0\longrightarrow U\xrightarrow{\partial}G^{s+1}/G^{s+2}
         \xrightarrow{\partial}G^{s+2}/G^{s+3}
         \xrightarrow{\partial}\cdots .
\]
The first arrow is injective and has the same image as the map on
all of weight $s$. Exactness above $h$ therefore makes this complex
acyclic. A cycle in $J_s$ can now be killed one weight at a time by
lifting a primitive of its leading symbol and subtracting its full
differential. This terminates in each degree by $G^j\subseteq F^{j-e}C$
and connectedness of $C$ with $C^1=0$.

The inclusions give $J_{s+1}\subseteq G^{s+1}\subseteq J_s$. For a
minimal algebra at $s=h$ we have $F^{h+1}M\subseteq J_h\subseteq
F^{h-e}M$, so Lemma~\ref{depth} gives the index estimate.
\end{proof}

\subsection*{How much can one letter change?}\label{sec:letter}

Let $G$ satisfy \eqref{good} on the minimal fibre algebra $M=(\Lambda V,d)$
and be exact above an integer $h\ge0$. The following implication
holds for every injective fibration and integer $L\ge1$,
\[
 \left.\begin{array}{ll}
   \theta G^p\subseteq G^{p-L} &\text{for every $p$ and every graded}\\
                               &\text{derivation $\theta$ of $\Lambda V$}
 \end{array}\right\}
 \quad\Longrightarrow\quad \HH(E)\le h+bL .
\]
The hypothesis holds with $L=e+1$ since a derivation lowers word
length by at most one. To test a smaller $L$, it suffices to check
the partial derivatives $\partial_v$ in a homogeneous basis of $V$.
Indeed each $G^p$ is an ideal and $\theta=\sum_v\theta(v)\partial_v$,
a finite sum on each element.

To prove the implication take $G^{s+1}\subseteq J_s\subseteq G^s$
from Lemma~\ref{selection} and use \eqref{eq:staircase} with
$I_\ell=J_{h+\ell L}$. On $M$ the correction is
$\sum_v((D-d)v)\partial_v$. By \eqref{pert},
\[
 (D-d)J_s\subseteq
     \mathfrak b\otimes G^{s-L+1}+
     \mathfrak b^2\otimes G^{s-L}.
\]
At $s=h+\ell L$ the first term uses one step and the second uses two,
since $s-L\ge s-2L+1$. In each available step $q=1,2$ we have
$G^{s-qL+1}\subseteq I_{\ell-q}$. When $q>\ell$, multiplication by
$\mathfrak b^{b-\ell}$ kills that term. The base differential respects
the sum by nesting. The acyclicity and length arguments of
Theorem~\ref{transport} apply since $F^{s+1}M\subseteq J_s$ and $L\ge1$.

For $\CP^2\times\CP^2$ give $x_i$ weight one and $y_i$ weight two,
with $dy_i=x_i^3$. The differential raises weight by one. The
cohomology basis $x_1^i x_2^j$, $0\le i,j\le2$, gives $h=4$.
The word $y_1y_2$ has weight four and length two, so $e=2$ is
necessary. Yet $\partial_{y_1}(y_1y_2)=y_2$ retains weight two.
Every partial derivative loses at most two, and $L=2$ gives the
exact bound $4+2b$.

\subsection*{The quadratic differential and maximal index}
\begin{corollary}[Quadratic differential]\label{lem:thin}
Let $(\Lambda V,d)$ be minimal, with $d=\sum_{i\ge1}d_i$ and $d_i$
raising word length by $i$. Suppose $H_{[p]}(\Lambda V,d_1)=0$ for
$p>n$. For every $s\ge n$ an acyclic ideal for the full differential
is given by
\[
 \mathcal C_s\oplus\Lambda^{\ge s+1}V,\qquad
 \Lambda^s V=\ker(d_1|_{\Lambda^s V})\oplus\mathcal C_s
\]
for any homogeneous complement $\mathcal C_s$. In particular,
\begin{equation}\label{eq:quadratic-length}
 \HH(\Lambda V,d_1)=\sup\{p:H_{[p]}(\Lambda V,d_1)\ne0\}.
\end{equation}
\end{corollary}
\begin{proof}
Take $G^j=F^j$ in Lemma~\ref{selection}, so $\partial=d_1$. For
the reverse bound in \eqref{eq:quadratic-length} each nonzero class
at length $p$ has a representative in $F^p$, and
Lemma~\ref{lem:elementary} applies. This also proves equality if the
supremum is infinite.
\end{proof}

For a quadratic model the choice of a complement recovers the estimate and coformal equality of \cite[Theorem~4.1 and Corollary~4.2, pp.~30--31]{ParentHnil}. Lemaire and Sigrist computed the category in this case \cite[Proposition~3.5]{LemaireSigrist}. We now use the index of the full model to control the cohomology of its quadratic part.

\begin{theorem}[Maximal retraction index]\label{absolute}
Suppose $r_0(F)=\catz F=a<\infty$. Then $\HH(F)=a$. More precisely,
for $M_F=(\Lambda V,d)$ the quadratic cohomology vanishes in all
word lengths greater than $a$. For any homogeneous complement
$\Lambda^aV=\ker(d_1|_{\Lambda^aV})\oplus\mathcal C_a$, the projection
\[
 (\Lambda V,d)\sq
 \big(\Lambda V/(\mathcal C_a\oplus\Lambda^{>a}V),\bar d\big)
\]
is a strict quotient of length $a$.
\end{theorem}

\begin{proof}
The case $a=0$ gives $M_F=\Q$. For $a>0$ a retraction
$\rho:L_a\to M_F$ realising $r=a$ preserves the weight filtrations on the resolution $L_a$ of
Lemma~\ref{quadres} and on $M_F$. Indeed, the generators of $W_a$
have weight $a$ and map to $F^aM_F$, and the retraction is
$M_F$-linear. Both differentials increase weight by at least one.
Passing to their weight-one parts gives a retraction of complexes
\[
  (\Lambda V,d_1)\hookrightarrow
  (L_a,\delta)\xrightarrow{\gr\rho}(\Lambda V,d_1)
\]
preserving weight. Hence the quadratic cohomology of the fibre is a
direct summand, weight by weight, of $H(L_a,\delta)$. By
Lemma~\ref{quadres} the latter is the cohomology of the quadratic
truncation at $a$, so it vanishes above weight $a$. Applying
Corollary~\ref{lem:thin} to the full differential gives the displayed
quotient. Thus $a\le f\le a$ by \eqref{eq:invariant-chain}.
\end{proof}

This argument concerns the support of quadratic cohomology in word length. It does not force the later differentials of the word filtration to vanish. The formal examples in \emph{Derived Tensor Powers and the Rational Retraction Index}, Theorem~C, illustrate the distinction for Question~4 of \cite[p.~132]{CFJP}.

\begin{corollary}\label{thm:coformal-fibre}
If $F\to E\to B$ is injective and $r=a<\infty$, then
$\HH(E)\le f+b$. This holds in particular for a coformal fibre of
finite rational category.
\end{corollary}
\begin{proof}
Theorem~\ref{absolute} and Corollary~\ref{lem:thin} give ideals
satisfying \eqref{bands} for every $s\ge a$ with $e=0$. If $a\ge1$
and $b<\infty$, Theorem~\ref{transport} gives the bound. For $a=0$
the projection is a rational equivalence, and for $b=\infty$ the
bound is automatic. A coformal space admits a quadratic minimal
model and satisfies $r=a$ by \cite[Proposition~3, p.~118]{CFJP}.
\end{proof}

\subsection*{An explicit quotient in category two}

The proof of Félix and Thomas already yields a short quotient in
rational category two \cite[\S2.3, p.~579]{FT}. See also
\cite[Corollary~8.53 and Remark~8.54, pp.~133--134]{Geo}.
We specify the complement directly in terms of the differential on
quadratic words and verify acyclicity of the resulting ideal.

\begin{proposition}\label{cat2}
If $\catz X=2$, then $\HH(X)=2$. In the decomposition
$M_X=(\Lambda(W\oplus V),d)$ of Félix and Thomas, put
\[
 J=(V)+\Lambda^{\ge3}W,\qquad
 \Lambda^2 W=(\ker d\cap\Lambda^2 W)\oplus\mathcal C .
\]
For every homogeneous complement $\mathcal C$ the projection
$M_X\sq M_X/(J+\mathcal C)$ is a strict quotient of length two.
\end{proposition}
\begin{proof}
Choose $W\subset M_X^+$ maximal by inclusion among graded subspaces
which map injectively to $Q(M_X)$ and satisfy $dW\subseteq\Lambda^2W$.
The representatives in $M_X^+$ are part of this choice. In particular
we allow changes of generators by decomposable terms. A union along
a chain retains both properties, so a maximal choice exists. Any
homogeneous basis of $W$ extends to algebra generators by completing
its image to a basis of $Q(M_X)$ and lifting the new basis elements.
The resulting change of generators is invertible by induction on
degree, since decomposable terms involve only smaller degrees.
By \cite[Lemma~2, \S2.2, p.~579]{FT} we may choose complementary
generators $V$ with
\[
                         dV\subseteq J,\qquad Z(J)\subseteq dM_X .
\]
Since $d\mathcal C\subseteq\Lambda^3 W$ and positive products with
$\mathcal C$ lie in $J$, the sum $J+\mathcal C$ is a differential
ideal containing all words of length at least three.

Let $c+z$ be a homogeneous cycle with $c\in\mathcal C$, $z\in J$.
If $z$ had a nonzero linear part in $V$, we could enlarge $W$ by the
closed element $c+z$, contradicting maximality. Thus $z$ is
decomposable. The component of $dz$ in $\Lambda^3 W$ vanishes. Words of length at least three differentiate into words of length
at least four. It remains to consider the quadratic terms of $z$.
Each contains a $V$-generator.
Losing the last such generator
requires a pure $W$-term of $dV$, of length at least three.
The resulting word again has length at least four. As $dc$ lies
entirely in $\Lambda^3 W$, we obtain $dc=0$ and hence $c=0$.

Now $z=dw$ for some $w\in M_X$ by the second property of $J$.
Ignoring a scalar, decompose $w=w_1+w_2+w_{\mathcal C}+w_J$
according to $W$, $\ker d\cap\Lambda^2W$, $\mathcal C$ and $J$.
Projection of $dw$ to $\Lambda^2W$ gives $dw_1=0$. Therefore
$z=d(w_{\mathcal C}+w_J)$ in the ideal itself. This proves acyclicity.
The lower bound follows from \eqref{eq:invariant-chain}.
\end{proof}

For $a=2$ and $r=1$ the quotient supplies $J_2$ in \eqref{bands}
with $h=2$ and $e=1$. The higher ideals $J_4,J_6,\ldots$ required
when $b>0$ are a separate problem. When $r=2$,
Theorem~\ref{absolute} supplies all the necessary ideals.

\subsection*{Wedges of spheres}

\begin{proposition}\label{prop:one-type}
A simply connected space $X$ of finite rational type with
$\widetilde H^*(X;\Q)\ne0$ satisfies $\HH(X)=1$ if and only if it
is formal and $(H^+(X;\Q))^2=0$. Equivalently, $X$ has the rational
type of a nonempty wedge of simply connected spheres.
\end{proposition}
\begin{proof}
In a strict quotient $M_X\sq C$ of length one the differential of
$C$ vanishes by minimality of $M_X$ and $(C^+)^2=0$. Thus
$C\cong H^*(X;\Q)$, proving formality and the multiplication
condition. The converse follows from Lemma~\ref{lem:elementary}.
The wedge with one sphere for each homogeneous basis vector of the
reduced cohomology has the same cohomology algebra and is formal,
so the minimal models agree. For the wedge models see
\cite[Theorem~24.5 and Proposition~24.6, pp.~326--327]{FHT}.
\end{proof}

\begin{remark}[The Gottlieb obstruction]
The rational connecting homomorphism takes values in the evaluation
subgroup of the rational fibre \cite[Theorem~2 and Corollary~1,
p.~50]{Gottlieb1968}, central in its homotopy Lie algebra
\cite[Proposition~28.7, p.~378]{FHT}. For the evaluation subgroup
and the correction to the classification lemma see
\cite[pp.~730--731]{Gottlieb1969} and
\cite[Lemma~1, p.~640]{GottliebCorrection}.
One can see the centrality directly in \eqref{relative}. Modulo
$(A^+)^2$, the coefficient of a base generator $v$ in the relative
correction is a derivation $\theta_v$ of degree $1-|v|$ on the fibre.
The equation $D^2=0$ gives $[d,\theta_v]=0$ in the graded sense.
On generators the length-one part is $\iota_{c_v}d_1=0$, where
$\iota_{c_v}$ extends the scalar part $c_v$ of $\theta_v$ as a
derivation. By duality of the bracket with $d_1$ this means that
$c_v$ is central. A centreless fibre Lie algebra therefore forces
$\tau=0$.
\end{remark}

\begin{corollary}[Wedge fibre]\label{cor:wedge}
For any fibration $F\to E\to B$ whose fibre is rationally a wedge
of at least two simply connected spheres,
\[
                         \HH(E)\le \HH(B)+1 .
\]
\end{corollary}
\begin{proof}
The fibre is coformal, with free graded homotopy Lie algebra on the
desuspended sphere classes \cite[Theorem~24.5 and Proposition~24.6,
pp.~326--327]{FHT}. This Lie algebra has zero centre. Indeed embed
it in the tensor algebra and take a homogeneous tensor-length component
$z$ of a central element of fixed degree. For a generator $u$ the
identity $zu=(-1)^{|z||u|}uz$ forces every word of $z$ to begin with
$u$. A second generator forces every word to begin with that generator
as well, which is impossible in positive length. Consequently the
fibration is injective. Proposition~\ref{prop:one-type} gives $f=1$,
so $r=a=1$ and Corollary~\ref{thm:coformal-fibre} applies.
\end{proof}

\begin{remark}[Simultaneous choices when $b=1$]\label{twocol}
Even over a base of homology nilpotency one, lifting cohomology classes
and lifting an ideal impose different conditions. By
Proposition~\ref{prop:one-type} we can work over $\Q\oplus U$ with
$U^2=0$, $U\ne0$ and zero differential. Allowing transgressions again,
write
\[
 T=M\oplus(U\otimes M),\qquad D=d+\delta,\qquad
 \delta(M)\subset U\otimes M,\qquad \delta(U\otimes M)=0 ,
\]
where $d$ includes the tensor sign. The connecting map is $H(\delta)$,
so TNCZ says $H(\delta)=0$. Fix acyclic differential ideals
$I_0\subseteq I_1$ of $M$ and put $q_1:M\to M/I_1$. A differential ideal with
projection $I_0$ and intersection $U\otimes I_1$ with the second
summand has the form
\[
 \{x+v:x\in I_0,\ v\in U\otimes M,\ (1\otimes q_1)v=\phi(x)\},
 \qquad (1\otimes q_1)\delta|_{I_0}=\phi d-d\phi .
\]
Indeed the intersection makes $\phi$ well defined, multiplication
by $M$ requires degree-zero $M$\nobreakdash-linearity, and applying $D$ gives
the equation. Conversely these conditions suffice since
$UI_0\subseteq U\otimes I_1$. The ideal is acyclic by projection to
$I_0$ with kernel $U\otimes I_1$. It contains $(T^+)^{N+1}$ precisely
when $F^{N+1}M\subseteq I_0$, $F^NM\subseteq I_1$ and
$\phi(F^{N+1}M)=0$, by expanding the power using $U^2=0$.

For example take $U=\Q t$, $|t|=4$, $M=\Lambda(x_2,y_3)$ with
$dy=x^2$ and $Dy=x^2-t$, $Dx=0$. For $I_0=I_1=(y,x^2)$, the equation
on $y$ forces $\phi(x^2)=-t$ since $d$ vanishes on $M/I_1$.
With $\phi(y)=0$ this defines an $M$\nobreakdash-linear map. Indeed
$I_0/I_0^2$ is free over $M/I_0$ on $y,x^2$, as seen from its vector
space basis $y,xy,x^2,x^3$. The equation
holds on $x^2$ too and extends to multiples since $\delta(M)I_0$
maps to zero. The resulting ideal $(y,x^2-t)$ gives the quotient
$\Q[x]/(x^4)$ with zero differential. To apply Lemma~\ref{lem:capture}, start with the Sullivan model
\[
 (\Lambda(t_4,w_7,x_2,y_3),D)
 \sq (\Q[t]/(t^2)\otimes\Lambda(x,y),D)
 \sq (\Q[x]/(x^4),0),
\]
where $Dt=Dx=0$, $Dw=t^2$ and $Dy=x^2-t$. The first map kills
$w,t^2$ and is a quasi-isomorphism by Lemma~\ref{lem:basechange}.
The second sets $y=0$ and $t=x^2$. The composite sends the cycle
represented by $x$ in the indecomposable complex onto a basis of
the target indecomposables. The lemma now gives the strict quotient
on the minimal factor. The class $[x]^3$ gives $\HH(E)=3$. With several relations, their mutual dependencies
can force additional conditions on the choices of corrections.
\end{remark}

\section{Monomial relations and nonformal fibres}\label{graphs}

Suppose $x,y,z$ are closed even generators and $du=xy$, $dv=xz$.
The common factor $x$ gives a cycle $zu-yv$. In a TNCZ fibration its
class must lift along with $[x]$, $[y]$ and $[z]$. We shall see how
this requirement restricts the linear transgressions of $u$ and $v$.
When the quadratic relations are indexed by the edges of a graph,
the same common factors also tell us how to assign weights to words.

\subsection*{Independently transgressing relations}
In the minimal fibre algebra $M$ choose closed even generators $x_1,\ldots,x_n$ and put $S=\Q[x_1,\ldots,x_n]$. Under TNCZ we can take $Dx_i=0$ in the relative model. Indeed, lift each cohomology class to a cycle and subtract a boundary to obtain exactly $x_i$ upon restriction. The resulting change of generators over the base is triangular by fibre degree. The following result requires neither purity nor ellipticity.

\begin{theorem}\label{active}
Let $y_1,\ldots,y_l$ be homogeneous odd elements of $M$ with $dy_i=q_i\in S$. If the fibration is TNCZ and the linear transgressions of the indecomposable parts of the $y_i$ are linearly independent, then $q_1,\ldots,q_l$ form a regular sequence in $S$.
\end{theorem}

The key point is that independent transgressions detect a product in
Koszul homology. Its non\-vanishing will force the ideal of the relations
to have the largest possible height. We separate these~two~steps.

\Needspace*{6\baselineskip}
\begin{lemma}[Detection by transgressions]\label{lem:detectproduct}
Under the hypotheses of Theorem~\ref{active}, put $I=(q_1,\ldots,q_l)$.
In the Koszul complex $K(x)$ with $\partial z_h=x_h$ write
$q_i=\sum_h a_{ih}x_h$ homogeneously and put $v_i=\sum_h a_{ih}z_h$.
Then $\prod_i[v_i]\ne0$ in $H_l((S/I)\otimes_S K(x))$.
\end{lemma}
\begin{proof}
Work over the square-zero base of Remark~\ref{twocol}, retaining
all $l$ transgressions at once. Let $U$ have basis $e_j$ of even
degrees $|y_j|+1$. Choose a graded map $Q(A)\to U$ sending
$\tau(y_i)$ to $e_i$, possible by independence. Minimality of the
base makes the induced map $A\to\Q\oplus U$ a cdga map for zero
differential on the target. In the resulting extension $M'$ we have
\[
       Dy_i=q_i+\sum_j e_j h_{ji},\qquad
       dh_{ji}=0,\qquad \varepsilon(h_{ji})=\delta_{ji}.
\]
Here $\varepsilon$ is augmentation. Closedness follows from
$D^2y_i=Dq_i=0$ and $U^2=0$.

Put $H=H^*(M)$ and $H'=H^*(M')$. Every fibre class still lifts by
base change. The cohomology sequence of the extension therefore gives
an exact sequence of graded $S$-modules
\[
        0\longrightarrow U\otimes H\longrightarrow H'
                         \longrightarrow H\longrightarrow0 ,
\]
where the $x_i$ act by the chosen cycles. The first map sends
$e_j\otimes [z]$ to $[e_jz]$. Its image is square-zero, with
$H'$-action through $H$.

Tensor with the degreewise free complex $K(x)$. Give $z_h$
homological degree one and internal degree $|x_h|$. The Leibniz
sign for $\partial$ uses homological degree, so the $z_h$ commute
with coefficients. The connecting map has components
\[
 \beta_j:H_p(H\otimes_S K(x))\longrightarrow H_{p-1}(H\otimes_S K(x))
\]
lowering internal degree by $|e_j|$. Each is a derivation.
Indeed, if lifts of cycles $v,w$ satisfy
$\partial\widetilde v=\sum e_j v_j'$ and
$\partial\widetilde w=\sum e_j w_j'$, then $\beta_j[v]=[v_j']$
and, for $v$ of homological degree $p$,
\[
 \partial(\widetilde v\widetilde w)
         =\sum_j e_j\bigl(v_j'w+(-1)^p v w_j'\bigr).
\]
This uses precisely the action through $H$ and the even degrees of
the $e_j$.

The $v_i$ become cycles over $H$. Their polynomial lifts have
boundary $[q_i]=-\sum_j e_j[h_{ji}]$ over $H'$, whence
\[
        \beta_j[v_i]=-[h_{ji}]\quad\text{in }H/(x_1,\ldots,x_n)H.
\]
Successive application of $\beta_1,\ldots,\beta_l$ to $\prod_i[v_i]$
gives $\pm\det([h_{ji}])$. Each derivation removes a remaining
factor with alternating sign, kills homological degree zero, and
all the entries have even internal degree. The determinant has
augmentation one. Thus the product is nonzero over $H$, and hence
also over $S/I$ by the map $S/I\to H$.
\end{proof}

\begin{proof}[Proof of Theorem~\ref{active}]
Localise $S$ at $\mathfrak n=(x_1,\ldots,x_n)$, and put
$S'=S_{\mathfrak n}$, $I'=IS'$ and $R=S'/I'$. By minimality
$I'\subseteq(\mathfrak n S')^2$. Thus the $x_i$ minimally generate
the maximal ideal of $R$. The product in Lemma~\ref{lem:detectproduct}
survives localisation since the Koszul homology is killed by
$\mathfrak n$. It gives a nonzero product of $l$ degree-one classes
in the Koszul algebra of $R$.

Bruns's vanishing theorem \cite[Theorem~2(a)]{Bruns} bounds the length
of such a product over a Noetherian local ring containing a field.
Here $R$ contains $\Q$. Since $S'$ is a localisation of a polynomial
ring at its origin, the dimension formula and Krull's height theorem give
\[
 l\le\operatorname{embdim}R-\dim R=n-\dim R
   =\operatorname{ht}I'\le l.
\]
Consequently a system of parameters of $R$ has $n-l$ elements.
Their lifts, appended to $q_1,\ldots,q_l$, form a system of parameters
of the regular local ring $S'$. This ring is Cohen--Macaulay, so the
system of parameters is regular \cite[\S2.1]{BH}. In particular its
first $l$ elements are regular in the given order. A nonzero homogeneous
element of the kernel of multiplication by $q_i$ modulo the preceding
relations would survive localisation, since a multiplier with nonzero
constant term cannot kill its lowest homogeneous component. This proves
regularity in $S$.
\end{proof}

\begin{remark}[The column interpretation]
The stiffness theorem of Simon and Strooker \cite[Definition~1 and
Theorem~1]{SS} gives another interpretation of the height bound.
Over a Noetherian local ring of equal characteristic, in \emph{any}
bases of a finite minimal free resolution, every column ideal of the
$i$th differential has grade at least $i$. The hypothesis holds for
$S'$ since both $S'$ and its residue field have characteristic zero.

Indeed, let $L_\bullet$ be a minimal free resolution of $R$ over
$S'$, finite by regularity. Lift the identity in degree zero to
$\phi:K(q)\to L_\bullet$ by exactness in positive degrees, now
taking both Koszul complexes over $S'$. For
$\partial e_i=q_i$ the cycle
$\prod_i(e_i\otimes1-1\otimes v_i)$ in $K(q)\otimes_{S'}K(x)$
maps under $\phi\otimes1$ to a cycle in $L_\bullet\otimes_{S'}K(x)$.
Augmenting the first factor gives the nonzero product above up to sign.
Augmenting the second gives $\phi(e_1\cdots e_l)$ modulo $\mathfrak n$.
Both augmentations are quasi-isomorphisms by bounded freeness. The latter
image is therefore nonzero, so $\phi(e_1\cdots e_l)$ may be made a basis
vector. Its differential has entries in $I'$ by the Koszul formula.
The grade bound for this column gives $\operatorname{ht}I'\ge l$.
\end{remark}

\subsection*{A common factor and the role of the full ideal}
For two monomials with a nonconstant common factor, Theorem~\ref{active}
rules out independent transgressions. Suppose the two monomials
belong to a minimal generating set for an ideal containing the
polynomial parts of all boundaries. The cycle exhibited at the
start of this section then gives a stronger conclusion. Both
transgressions must vanish.

\begin{lemma}\label{gcd}
Suppose $dy_j=g_j(x)$ for odd generators $y_j$, where the $g_j$ minimally generate a monomial ideal $I\subset S$. Assume that the polynomial projection $M\to S$ that kills every generator except the $x_i$ sends $dM$ into $I$. If the fibration is TNCZ and $\gcd(g_i,g_j)\ne1$ for $i\ne j$, then $\tau(y_i)=\tau(y_j)=0$.
\end{lemma}
\begin{proof}
Take $Dx_i=0$. For a base generator $v$, denote the coefficient of $v$ in $D-d$ modulo $(A^+)^2$ by $\theta$, with base factors written first. It is a derivation of the fibre algebra of degree $1-|v|$. If $z$ is a fibre cycle, TNCZ gives a closed lift restricting to $z$. The coefficient of $v$ in the differential of the lift is $\theta z+(-1)^{|v|}dz_v$, where $z_v$ is the coefficient of $v$ in the lift. This uses minimality on the base. Thus $\theta z$ is a boundary.

For $g=\gcd(g_i,g_j)$ take $z=(g_j/g)y_i-(g_i/g)y_j$. Projecting the boundary to $S$ gives
\[
       (g_j/g)\overline{\theta y_i}-(g_i/g)\overline{\theta y_j}\in I ,
\]
because $\theta x_h=0$. The proper divisor $g_j/g$ is outside $I$ by minimality. It cannot occur in the second term since $g_i/g$ is nonconstant and coprime to it. Its coefficient in the first term must therefore vanish. This coefficient is the augmentation of $\theta y_i$, which is the $v$-coordinate of $\tau(y_i)$. Varying $v$ and interchanging $i,j$ proves the claim.
\end{proof}

\begin{example}
The projection hypothesis holds if these generators form the whole pure model. It can fail for a sublist. Over the model $(\Lambda(A_4,B_7),dB=A^2)$ of $S^4$, take fibre generators $x,t$ of degree two, $y_1,z$ of degree three and $y_2$ of degree five, with
\[
 Dx=Dt=0,\qquad Dy_1=x^2-A,\qquad Dz=t^2,\qquad Dy_2=xt^2 .
\]
The change $y_2'=y_2-xz$ gives $Dy_2'=0$. In the fibre the regular relations $x^2,t^2$ leave cohomology generated by $[x],[t],[y_2']$, all of which lift. Yet $x^2,xt^2$ minimally generate their own ideal and share $x$, while $\tau(y_1)=-A$. The omitted boundary $t^2$ does not belong to that ideal.
\end{example}

\subsection*{A filtration determined by a graph}
Let $\Gamma$ be a finite simple graph on $n\ge1$ vertices with edge set $\mathcal E$. From now on the \emph{entire} minimal fibre algebra is
\[
\begin{gathered}
 M=S\otimes\Lambda(u_1,\ldots,u_n)
         \otimes\Lambda(c_{ij}\mid ij\in\mathcal E),\\
 dx_i=0,\qquad du_i=x_i^{p_i},\qquad dc_{ij}=x_ix_j .
\end{gathered}
\]
The $x_i$ have arbitrary positive even degrees, $p_i\ge2$, and the equations determine the odd degrees. The powers form a regular sequence, so eliminating all $u_i$ and $x_i^{p_i}$ by Lemma~\ref{fullelim} gives a finite-dimensional quotient and proves ellipticity. Put
\[
 m=n+|\mathcal E|,\quad P=\max_i p_i,\quad
 \alpha=\max_{A\text{ independent}}\sum_{i\in A}(p_i-2),
 \quad h_\Gamma=m+\alpha .
\]
A vertex set is independent if it contains no edge.
The number $p_i-2$ measures how much the length increase in
$du_i=x_i^{p_i}$ exceeds one. We shall add some of these excesses
to the length of a word. Requiring the chosen vertices to be
independent ensures that deleting an edge generator can cost at
most one of the added terms.

Choose orders on the vertices and edges. Denote by $d_i$ the valence of vertex $i$ and by $\mathbf e_i$ the $i$th coordinate vector. For a basis monomial $y=x^\lambda c_Ju_T$ with exterior factors in the chosen orders put
\[
 \beta=\lambda+\sum_{ij\in J}(\mathbf e_i+\mathbf e_j),\qquad
 A_0=\{i:\beta_i\ge d_i\},\qquad
 \gamma=\beta+\sum_{i\in T}p_i\mathbf e_i .
\]
Thus $\beta$ counts the polynomial factors and both endpoints
of each edge in $J$. The set $A_0$ records the vertices at which
$\beta_i$ is large enough to accommodate every incident edge.
The full multidegree $\gamma$ also counts the powers represented by
$u_T$ and is preserved by $d$. Writing $\ell(y)$ for ordinary word
length, define
\begin{equation}\label{wordweight}
 w(y)=\ell(y)+
   \max_{\substack{A\subseteq T\cap A_0\\ A\text{ independent}}}
                         \sum_{i\in A}(p_i-2).
\end{equation}
Let $G^j$ be the span of the monomials of weight at least $j$. In a nonzero product, multiplying by one generator cannot shrink either $T$ or $A_0$, so it increases weight by at least one. The extra summand lies between zero and $\alpha$. Replacing $c_{ij}$ by $x_ix_j$ preserves $\beta,T$ and raises weight by one. Replacing $u_i$ by $x_i^{p_i}$ increases length by $p_i-1$ and can decrease the extra summand by at most $p_i-2$, since deleting $i$ from any maximising set leaves an admissible set. Hence \eqref{good} holds with $e=\alpha$.

We also need the cost of deleting a generator. Removing $u_i$ or one copy of $x_i$ can exclude only vertex $i$ from a chosen independent set in \eqref{wordweight}. Removing $c_{ij}$ can exclude only its endpoints, at most one of which belonged to that set. Thus any single deletion costs at most $1+(P-2)=P-1$ in weight.

\begin{lemma}\label{graphexact}
The filtration \eqref{wordweight} is exact above $h_\Gamma$.
\end{lemma}
\begin{proof}
Let $\partial$ be the weight-one part of $d$. In a fixed
multidegree $\gamma$ the complex is finite, since the exterior
monomial determines the polynomial coefficient up to a scalar.
We first show that homology is confined to the box
$\gamma_i<d_i+p_i$. Within this box the weight is ordinary length.
To bound that length we localise the edge complex. The vertices
where we can invert variables will account for the independent
set in $h_\Gamma$.

\smallskip\noindent\emph{The edge complex.}
With $T$ fixed, the part of $\partial$ preserving $u_T$ is the full
edge differential $d_K$ of the Koszul complex
\[
                   K=K(x_ix_j\mid ij\in\mathcal E)
                   \quad\text{over }S.
\]
The corresponding summand is $K_\beta u_T$, where $\beta$ is
determined by $\gamma$ and $T$. In Koszul degree $j$ every word
in this summand has the same weight, since its length is
$|\beta|_1-j+|T|$, with $|\beta|_1=\sum_i\beta_i$.

Write $K[A]$ for the localisation of $K$ obtained by inverting the
$x_i$ for $i\in A$. If $\delta_i(J)$ counts the edges of $J$ incident
to $i$, the basis vector with edge set $J$ in multidegree $\beta$ is
\[
                 x^{\beta-\delta(J)}c_J .
\]
It occurs in $(K[A])_\beta$ precisely when $\delta_i(J)\le\beta_i$ for every $i\notin A$.
As $\delta_i(J)\le d_i$, the natural map
$K_\beta\to (K[A_0])_\beta$ is an isomorphism. If $A$ contains
an edge $ih$, multiplication by $c_{ih}/(x_ix_h)$ contracts $K[A]$
in each multidegree. Thus $H_j(K[A])_\beta\ne0$ forces $A$ to be
independent.

\smallskip\noindent\emph{Pairing at a vertex.}
Suppose $\gamma_i\ge d_i+p_i$. Filter the complex increasingly by
the number of vertex generators other than $u_i$. In each successive
quotient only the edge differential and the term replacing $u_i$
can act. The summands occur in pairs
\[
          K_\beta u_T,\qquad
          K_{\beta+p_i\mathbf e_i}u_{T\setminus\{i\}},
          \qquad i\in T .
\]
Indeed, subtracting $p_i$ from $\gamma_i$ still leaves at least $d_i$.
Both members have the same set $A_0$, containing $i$, and the
description of the bases shows that multiplication by $x_i^{p_i}$
identifies the two edge complexes.

The pair is a mapping cone. If $A_0$ contains an edge, both
complexes are contractible for $d_K$. Otherwise $T\cap A_0$ itself
maximises \eqref{wordweight}, so removing $i$ lowers the extra
summand by $p_i-2$ while length increases by $p_i-1$. The full
isomorphism just described therefore occurs in $\partial$, with
the exterior sign. In either case the cone is acyclic.
The filtration is finite, so a multidegree can contribute only if
\begin{equation}\label{smallgamma}
                  \gamma_i\le d_i+p_i-1\qquad(1\le i\le n).
\end{equation}
Now $\beta_i\le d_i-1$ for $i\in T$, so $T\cap A_0=\varnothing$
and $w=\ell$. Filter increasingly by $|T|$. Each successive quotient
is a direct sum of edge complexes, so it remains to show that
\[
             H_j(K)_\beta\ne0
             \quad\Longrightarrow\quad
             |\beta|_1-j+|T|\le h_\Gamma .
\]

\smallskip\noindent\emph{Choosing the vertices to invert.}
Assume $H_j(K)_\beta\ne0$. Choose $A$ of largest cardinality for which
\[
 A_0\subseteq A,\qquad
 H_{j'}(K[A])_\beta\ne0\quad\text{for some }
 j'\le j+|A\setminus A_0| .
\]
The initial choice $A=A_0$, $j'=j$ is possible, and any such $A$
is independent. Fix a corresponding $j'$ and put
$B=\{1,\ldots,n\}\setminus A$, $q=|B|$.
We claim that there is a set of edges $J$ with
\[
              |J|=j'+q,\qquad
              \delta_i(J)>\beta_i\quad(i\in B).
\]
This will provide the incidences needed to bound the sum of the
$\beta_i$ outside $A$.

Consider the augmented Čech complex on the variables indexed by
$B$, with column $p$ equal to
\[
               \bigoplus_{\substack{U\subseteq B\\|U|=p}}
                         (K[A\cup U])_\beta .
\]
The horizontal differential is the alternating sum of localisation
maps. Put Koszul degree $v$ in row $-v$ and take $(-1)^p d_K$ as
the vertical differential. The columns run from $0$ to $q$ and the
rows from $-|\mathcal E|$ to $0$, so both spectral sequences converge
to the same total cohomology. When $B$ is empty, only column zero
occurs. A nonzero class then requires a basis vector with $j'$ edges
and the incidence conditions are empty. Assume henceforth that $q>0$.
Taking vertical cohomology first, column zero has a nonzero group
in row $-j'$. No differential can enter this position. For $p\ge1$
the possible target in bidegree $(p,-j'-p+1)$ is zero already on
the first page. Indeed, a nonzero summand would give
$H_{j'+p-1}(K[A\cup U])_\beta\ne0$ with $|U|=p$, contradicting
maximality since $j'+p-1\le j+|(A\cup U)\setminus A_0|$.
Thus the total cohomology in degree $-j'$ is nonzero.

Now compute the same cohomology in the opposite order. For each edge set $J$,
its basis vector occurs precisely in the summands with
\[
             U\supseteq D(J)=\{i\in B:\delta_i(J)>\beta_i\}.
\]
If $i\in B\setminus D(J)$, the summands with and without $i$ pair
by the identity. Deleting $i$ when present and taking zero otherwise
gives a contraction, with sign $(-1)^{|\{u\in U:u<i\}|}$ for the deletion. Thus only
$D(J)=B$ contributes, in column $q$ alone. For total degree $-j'$
we must have $q-|J|=-j'$, proving the claim.

\smallskip\noindent\emph{Counting the edges.}
Let $e_B$ be the number of edges with both endpoints in $B$.
Each edge of $J$ contributes at most one incidence in $B$ except
for at most $e_B$ edges contributing two. Hence
\[
      \sum_{i\in B}\beta_i\le
      \sum_{i\in B}\bigl(\delta_i(J)-1\bigr)
      \le |J|+e_B-q=j'+e_B .
\]
For $i\in A_0$ we have $i\notin T$ and
$\beta_i\le d_i+p_i-1$ by \eqref{smallgamma}.
For $i\in A\setminus A_0$ we have
$\beta_i+\mathbf{1}_{i\in T}\le d_i$, saving at least one
from $d_i+p_i-1$. Since $A$ is independent,
$\sum_{i\in A} d_i=|\mathcal E|-e_B$. Combining the two counts gives
\begin{align*}
 w
 &=\sum_{i\in B}\beta_i+|T\cap B|
      +\sum_{i\in A}(\beta_i+\mathbf{1}_{i\in T})-j\\
 &\le j'+e_B+q+|\mathcal E|-e_B
      +\sum_{i\in A}(p_i-1)-|A\setminus A_0|-j\\
 &\le n+|\mathcal E|+\sum_{i\in A}(p_i-2)\le h_\Gamma .
\end{align*}
The penultimate inequality uses $q=n-|A|$ and the choice
$j'-j\le |A\setminus A_0|$. This proves the required bound on all the successive quotients
and hence on the homology of $\partial$.
\end{proof}

The upper bound from this filtration is attained by a single
cohomology class. An independent set attaining $\alpha$
also prescribes how to construct its representative.

\begin{proposition}\label{graphvalues}
For the graph algebra, $e_0(M)=a=f=m+\alpha$.
\end{proposition}
\begin{proof}
Lemmas~\ref{graphexact} and~\ref{selection} give $f\le h_\Gamma$. For the lower bound fix an independent set $A$ attaining $\alpha$. Assign each edge to one endpoint outside $A$ and each vertex power to its own vertex. Denote the odd generators by $y_1,\ldots,y_m$. If $y_j$ is assigned to $i$, write $dy_j=x_i h_j$. Let $\iota_i$ be the derivation of degree $1-|x_i|$ taking the generators assigned to $i$ to their respective $h_j$ and all other generators to zero. The $\iota_i$ square to zero and anticommute, since their graded commutators vanish on generators. As $d=\sum_i x_i\iota_i$, the element
\[
                   \Omega=\iota_n\cdots\iota_1(y_1\cdots y_m)
\]
is closed. Each surviving term has length at least $m+\alpha$. Indeed, for $i\in A$ only $u_i$ is assigned to $i$, so its replacement by $x_i^{p_i-1}$ is forced, and no other replacement decreases length.

Project modulo $(u_i,x_i^{p_i})_{1\le i\le n}$. Only the term obtained by contracting all the $u_i$ survives. It is
$\pm\prod_i x_i^{p_i-1}\prod_{ij\in\mathcal E}c_{ij}$.
This nonzero monomial cannot be a boundary, since it contains all edge generators and the differential decreases their number. Thus $h_\Gamma\le e_0(M)\le a\le f\le h_\Gamma$.
\end{proof}

\subsection*{Transport of the word weights}
Applied to the fibre, Lemma~\ref{selection} and
Theorem~\ref{transport} give the coefficient $1+\alpha$ under
injectivity. We can do better by assigning weights directly in the
total algebra. The difference is that $\alpha$ bounds the excess
for an entire word, whereas a term of the differential acts on
just one letter. For a monomial filtration the calculation of $\partial_v$ in
Section~\ref{sec:letter} amounts to deleting one occurrence of $v$.
The deletion bound $P-1$ therefore gives the injective estimate
immediately. We give the argument on the total model as well,
to include those TNCZ fibrations in which some powers transgress.

\begin{theorem}\label{graphrel}
For the graph fibre, injectivity gives $\HH(E)\le f+b(P-1)$.
Under TNCZ put
\[
 Z=\{i:\tau(u_i)\ne0\},\qquad
 L=\max\bigl(\{P-1\}\cup\{p_i:i\in Z\}\bigr).
\]
Then $\HH(E)\le f+bL$. In particular, the improved coefficient $P-1$
holds whenever no vertex of maximal exponent transgresses, hence
whenever no vertex of maximal exponent is isolated.
\end{theorem}
\begin{proof}
Assume $b<\infty$. Choose a strict quotient $A\sq R$ of the
minimal base model of length $b$, and put $\mathfrak b=R^+$.
In both cases use the displayed definitions of $Z$ and $L$.
Injectivity gives $\tau=0$, hence $Z=\varnothing$ and $L=P-1$.
Under TNCZ take $Dx_i=0$. The full monomial list is minimal, and
the polynomial projection of every boundary lies in its ideal by
the Leibniz rule. Each edge shares a variable with both endpoint
powers. By Lemma~\ref{gcd} only the $u_i$ at isolated vertices can
transgress. Thus in either case $Z$ consists of isolated vertices
and every fibre generator other than the $u_i$ for $i\in Z$ has
zero linear transgression.

Write $\Gamma'$ for the graph obtained by deleting $Z$.
After the base change of Lemma~\ref{lem:basechange} divide out by
the $u_i$ for $i\in Z$ and their full differentials. Setting these
$u_i$ equal to zero leaves perturbations of $x_i^{p_i}$ by terms
of positive base order. Lemmas~\ref{lem:deformation} and~\ref{fullelim}
give a strict quotient $C$ with graded module decomposition
\[
 C=\bigoplus_{0\le k_i<p_i,\ i\in Z}
             (R\otimes M_{\Gamma'})\prod_{i\in Z}x_i^{k_i}.
\]
For $Z=\varnothing$ this is simply $R\otimes M$. The surviving
fibre generators and the base generators are cycles on the
indecomposables of the original relative model. Their images span
the indecomposables of $C$. Lemma~\ref{lem:capture} therefore gives
a strict quotient $M_E\sq C$.

Split the powers of $\mathfrak b$ as graded vector spaces.
A reduced monomial with base coefficient in the $j$th complement,
graph word $y'$ and exponents $k_i$ as above receives weight
\[
                    jL+w_{\Gamma'}(y')+\sum_{i\in Z}k_i .
\]
The subspaces of weight at least a given integer are independent
of the splitting, since increasing base order increases weight.
Reducing $x_i^{p_i}$ for $i\in Z$ costs $p_i$ and raises base order
by at least one, restoring at least $L\ge p_i$. Inserting graph
factors cannot decrease the extra summand of \eqref{wordweight}.
Thus reduction never lowers weight and terminates by
$\mathfrak b^{b+1}=0$. Multiplication by a positive element raises
weight by at least one.

The base differential raises base order, the graph differential
raises graph weight, and $Dx_i=0$ for $i\in Z$. A correction on
a surviving graph letter costs at most $P-1$ for the deletion.
At base order one it vanishes or retains a fibre letter before
reduction by \eqref{pert}, applied to that generator. Thus the
net increase is at least $L+1-(P-1)\ge1$ at order one and at
least $2L-(P-1)\ge1$ at higher orders. Finally the augmentation
order of the displayed term is at least
$j+\ell(y')+\sum_{i\in Z}k_i$. This proves \eqref{good} with
$e=b(L-1)+\alpha$.

Filter the complex of symbols further by base order. All corrections
and reductions of powers increase that order, so at order $j$ we get
\[
 (\mathfrak b^j/\mathfrak b^{j+1})\otimes
 (\gr_G M_{\Gamma'},\partial)\otimes
 \bigotimes_{i\in Z}\Q[x_i]/(x_i^{p_i}),
\]
with the tensor sign and a weight shift of $jL$. By
Lemma~\ref{graphexact} it is exact above
\[
               jL+h_{\Gamma'}+\sum_{i\in Z}(p_i-1)=jL+h_\Gamma .
\]
Indeed, all isolated vertices may be included in an optimal
independent set. The empty graph contributes $\Q$ in weight zero.
The filtration has only $b+1$ stages, so the full complex of
symbols is exact above $bL+h_\Gamma$. Lemma~\ref{selection} and
Proposition~\ref{graphvalues} now give $\HH(E)\le bL+h_\Gamma=bL+f$.
\end{proof}

\begin{proof}[Proof of Theorem~\ref{mainC}]
The graph model is elliptic, so $r=m$ by Theorem~\ref{ellindex}. By Proposition~\ref{graphvalues}, $f-r=\alpha\ge P-2$, using a singleton of maximal exponent. Consequently $P\le f+2-r$ and $P-1\le f+1-r$. Theorem~\ref{graphrel} gives the asserted bounds and their refinements.
\end{proof}

\begin{remark}
The full list of generators is essential. For $S^2\times\CP^D$ with $D\ge2$, retaining just the pair modelling $S^2$ would give $P=2$. Theorem~\ref{projproducts} gives TNCZ examples attaining $f+b(D+1)$ and, under injectivity, $f+bD$. For $b>0$ these exceed $f+2b$ and $f+b$, respectively.
\end{remark}

\subsection*{One edge and three kinds of factorisation}
Take $|x|=|y|=2$ and
\[
                du=xy,\qquad dv=x^j,\qquad dw=y^j,\qquad j\ge2.
\]
For $j=2$ and $3$ these are respectively the second example and
the nonquadratic example of Paradis \cite[\S4.6, p.~83]{Paradis}.
The entire family is elliptic with three odd generators, so $r_0=3$.

Eliminating the regular pairs for $v,w$ gives $B\otimes\Lambda u$,
where $B=\Q[x,y]/(x^j,y^j)$. The cohomology is the direct sum
\[
       H=B/(xy)\ \oplus\ \Ann_B(xy)\,u,\qquad
       \Ann_B(xy)=(x^{j-1},y^{j-1}).
\]
Write $x,y$ also for their classes. The odd summand has square zero.
Its two minimal module generators $\alpha=[x^{j-1}u]$ and
$\beta=[y^{j-1}u]$ are independent modulo positive multiples by
the monomial basis.
Together with $x,y$ they give a basis of $QH$.
In particular $\dim QH=4\ne r_0$, so none of these spaces is
formal by Corollary~\ref{cfjpanswers}. The orientation is
$y^{j-1}\alpha=x^{j-1}\beta$. Any product of $j+1$ positive classes
vanishes, since $x^j=y^j=xy=x\alpha=y\beta=0$ and at most one odd
factor can contribute. Thus the cup-length is $j$.

\begin{intexttable}
\begin{tabular}{@{}lcccc@{}}
\toprule
Exponent & $k_{\rm hom}(H)$ & $k_{\rm par}(H)$ & $k_{\rm tot}(H)$ & $r_0$\\
\midrule
$j=2$ & 2 & 2 & 2 & 3\\
$j=3$ & 3 & 3 & 3 & 3\\
$j\ge4$ & 3 & 3 & 4 & 3\\
\bottomrule
\end{tabular}
\end{intexttable}
\noindent For $j=2$, cup-length gives the upper bound and $y\alpha$
attains it. For $j\ge3$, a nonzero product with factors of definite
parity uses at most one odd factor, and $QH$ has only two even
directions. The homogeneous factorisation
\[
                    y^{j-2}(x+y)\alpha=y^{j-1}\alpha
\]
attains three. In the cubic case a change of homogeneous basis thus
raises the count from the two factors displayed in
\cite[\S4.6, p.~83]{Paradis} to three independent factors.

For $j\ge4$ the total-cohomology formula of Section~\ref{sec:index}
gives four. We can see all four directions in the ordered product
\[
       y^{j-3}(x+\alpha)(y+\alpha)(y+\beta)=y^{j-1}\alpha .
\]
Indeed $y^{j-3}x=0$ and the product of two odd classes is zero.
Subtracting $y$ from the last two factors recovers $\alpha,\beta$,
and then the second factor gives $x$. Thus $k_{\rm tot}$ can be
smaller than, equal to or larger than $r_0$ in this family. Exceeding
$r_0$ here requires mixing the two parities.

\subsection*{Sharpness without injectivity}
The refinement in Theorem~\ref{graphrel} can be sharp even in a
noninjective fibration. Add an isolated vertex of exponent two to
the cubic example. The edge component alone has
$m=3$, $\alpha=1$ and $f=4$ by Proposition~\ref{graphvalues}. For
the full graph $f=5$. Leave the edge component unchanged and on the
isolated vertex take the relation $x_3^2=z$ over a formal base with
cohomology $\Q[z]/(z^{b+1})$, $|z|=4$ and $b\ge1$, as in
Theorem~\ref{projproducts}. This is TNCZ with $Z=\{3\}$ and $L=2$.
In the original minimal model the element $x^3w-x^2y^2u$ is closed,
since $dw=y^3$ and $du=xy$. Its order is four, although it projects
to $-y^2\alpha$, a product of length three in cohomology.
Multiplying this cocycle by $x_3^{2b+1}$ gives a nonzero class by
Künneth. Thus the maximum
allowed by the refined estimate, $5+2b$, occurs despite $P=3$.

We have eliminated powers only at isolated vertices with nonzero
linear transgression. A different choice of regular relations can
change the length seen in the quotient.

\begin{remark}[Elimination on a triangle]\label{triangle}
For the triangle with all exponents $P\ge3$, at most one vertex contributes to \eqref{wordweight}, and $f=6+(P-2)=P+4$. Eliminating the regular pair $xy,z^P$ and their primitives gives the quotient
\[
 C=\Q[x,y,z]/(xy,z^P)\otimes\Lambda(v_x,v_y,c_{xz},c_{yz}),
 \qquad dv_x=x^P,\quad dv_y=y^P .
\]
Here $dc_{xz}=xz$ and $dc_{yz}=yz$. The word
$x^P z^{P-1}v_yc_{xz}c_{yz}$ is closed, since every term of its
differential contains $xy$ or $z^P$. A primitive could contribute
to this exterior degree only through a term
$H v_xv_yc_{xz}c_{yz}$. Comparing the coefficients obtained by
differentiating $v_x$ and $v_y$ gives
\[
                  Hx^P=\pm x^Pz^{P-1},\qquad Hy^P=0 .
\]
Modulo $y$ we may cancel $x^P$ in the first equation, so
$H\equiv\pm z^{P-1}\pmod y$. Modulo $x$ the second equation
gives $H\equiv0\pmod x$. These conclusions disagree modulo $(x,y)$.
Thus the quotient has an essential word of length $2P+2$, exceeding
$f$ by $P-2$. To recover a length estimate in the original model
we must control the corrections needed to lift a cycle.
\end{remark}

\section{Lifting acyclic ideals from a curve}\label{curves}

The triangle illustrates a difficulty with eliminating regular
relations. Cohomology is preserved, yet the maximal order of a
representative of an essential class can increase. To control
primitives and their lifts we keep one polynomial direction free,
reducing to an algebra $C$ of polynomial dimension one.

Let $h$ be the largest order of an essential class in $C$.
The task is to contract all words of order greater than $h$ with
a uniform bound on the loss of order. We use two parameters on
the curve. Inverting a homogeneous boundary gives a primitive
$\theta$ of the unit chosen by duality so that multiplication by
$\theta$ sends the entire ideal $F^{h+1}C$ back into $C$. A second
parameter, linear in the even generators, lets us measure the order
of $\theta$ itself. We then lift the resulting filtration through
the eliminated pairs. Under the order hypothesis of
Theorem~\ref{curve} this proves (II).

\subsection*{The reduction and its hypotheses}
Write the elliptic minimal model of the fibre as
$M=(P\otimes\Lambda Y,d)$, where $P=\Q[x_1,\ldots,x_p]$ on even generators
and $Y$ has dimension $m$ and is concentrated in odd degrees. We assume
$p\ge1$. This describes the underlying graded algebra. Some $x_i$ may have nonzero differential. The \emph{pure part} of an element is its image after all
odd generators are set to zero. We use $\mathcal D$ for the formal
dimension in \eqref{dimformula}. Recall that $r=m$ by
Theorem~\ref{ellindex}.

Choose distinct $u_1,\ldots,u_{p-1}$ in a homogeneous basis of $Y$ and
let $\mathcal Z$ be the set of remaining basis elements, spanning $Z$.
Put
\[
 A_0=M,\qquad A_i=A_{i-1}/(u_i,du_i),\qquad C=A_{p-1}.
\]
Use the augmentation filtration $F$ on each algebra. The order $\ord(v)$
of a nonzero element is the greatest $j$ such that $v\in F^j$, and
$\ord(0)=\infty$. At step $i$ form the underlying graded algebra
$A_{i-1}/(u_i)$ and assume that the image of $du_i$ in it has finite
order $k_i$. Minimality gives $k_i\ge2$.

Represent that image by a cohomologically homogeneous polynomial in
the remaining generators, including the odd ones, with all terms of
length at least $k_i$. Such a lift exists since powers of the augmentation
ideal map onto the corresponding powers under a surjection. Let $q_i\in P$
be the pure part of the length-$k_i$ component of this lift. We require
that the representatives can be chosen so that $q_1,\ldots,q_{p-1}$ form
a regular sequence in $P$. For $p=1$ there are no equations to impose.
The polynomial ring modulo these initial equations has dimension one,
which explains the term \emph{curve}.

Put
\[
 c=\sum_{i=1}^{p-1}(k_i-2),\qquad
 h=\max\{j:\im(H(F^j C)\to H(C))\ne0\}.
\]
We verify below that $h$ is finite. An additional condition will allow us to
identify this threshold with the category of the original fibre. It is
\begin{equation}\label{minorder}
 dF^j A_{i-1}\subseteq F^{j+k_i-1}A_{i-1}
 \qquad (j\ge1,\ 1\le i\le p-1).
\end{equation}
By the Leibniz rule it suffices to check this on the surviving generators
at each step.

\ifreadingcopy\Needspace*{9\baselineskip}\fi
\begin{theorem}\label{curve}
For every reduction as above, $h\ge m+c$. The algebra $M$ has a filtration
satisfying \eqref{good} with $e=h-m$, exact above $h$. Consequently
$f\le h$ and, under injectivity on rational homotopy,
\[
                         \HH(E)\le h+b(h+1-m).
\]
If \eqref{minorder} holds, then $h=a=f$. Under this same hypothesis,
for every $s\ge a$ there are nested acyclic differential ideals satisfying
\postdisplaypenalty=10000
\begin{equation}\label{curveideal}
                 F^{s+1}M\subseteq J_s\subseteq F^{s-a+m}M .
\end{equation}
In particular, (II) holds in this case.
\end{theorem}

We first analyse the quotient maps. We shall then construct the
filtration on $C$ and lift it through these maps in reverse order.

\subsection*{The two associated graded algebras}
In a separated decreasing multiplicative filtration, suppose the initial form of $g$ of order $k$ is regular. Multiplying it by the initial form of any $v\ne0$ gives a nonzero symbol. Thus $\ord(gv)=k+\ord(v)$, $g$ is regular and the initial ideal of $(g)$ is generated by that form. Passing to the associated graded therefore commutes with taking this quotient, replacing $g$ by its initial form. We use this twice, for augmentation powers and for powers of the ideal of odd generators. The latter gives $\gr_{\rm odd}$ on graded algebras and need not respect $d$.

Let $g_i^*$ denote the chosen polynomial representative, regarded as
an element in the free algebra after deleting $u_1,\ldots,u_i$.
Deleting further generators $u_j$ from it means setting them equal
to zero. The presentation of $A_i$ after deleting $u_1,\ldots,u_i$
has precisely the equations $g_1^*,\ldots,g_i^*$ with these deletions.
Indeed, changing $du_i$ to $g_i^*$ changes it only by an element of the
ideal of the preceding pairs and a multiple of $u_i$.

This presentation also computes the associated graded rings. In the free
algebra with any such deletions, the length-$k_j$ forms of the preceding
equations have odd-filtration symbols $q_j$. Successive applications of
the preceding calculation to the odd filtration show that these length
forms are regular in order. Applying the calculation to the augmentation
filtration now shows that they give all the relations in the word-length
graded ring. This applies to $A_{i-1}/(u_i)$ as well, proving there
that the symbol of $du_i$ is regular. At the last step it gives
\begin{equation}\label{doublegr}
 \gr_{\rm odd}\gr_F C
       \cong P/(q_1,\ldots,q_{p-1})\otimes\Lambda Z,
                 \qquad \dim Z=m-p+1 .
\end{equation}
If $Q_i$ is the entire pure part of $g_i^*$, its initial form in $P$
is $q_i$. Thus $Q_1,\ldots,Q_{p-1}$ are regular by the augmentation
calculation in $P$. Applying the odd filtration directly to $C$ gives
\[
 \gr_{\rm odd}C\cong R_0\otimes\Lambda Z,\qquad
 R_0=P/(Q_1,\ldots,Q_{p-1}).
\]
All the augmentation filtrations used so far are separated degree by
degree because the relations are homogeneous in cohomological degree
and the generators have positive degrees.

\subsection*{Lifting one pair}
At one step write $A=A_{i-1}$, $u=u_i$, $g=du$, $k=k_i$, $K=(u,g)$,
$A'=A/K$ and $\pi:A\to A'$. On $K$ put $H(gv+uw)=uv$.
If $gv+uw=0$, reduction modulo $u$ and regularity there give $v\in(u)$.
Thus $uv=0$ and the rule is well defined. It has degree $-1$ and square
zero. The contraction identity follows from
\begin{align*}
 dH(gv+uw)&=gv-u\,dv,\\
 Hd(gv+uw)&=H\big(g(dv+w)-u\,dw\big)=u(dv+w).
\end{align*}
\par\nobreak\noindent
Adding gives $dH+Hd=1$ on $K$, so $\pi$ is a quasi-isomorphism.
If $gv+uw\in F^j A$, its reduction modulo $u$ shows that the image
of $v$ has order at least $j-k$. We can replace $v$ by a lift of that
order without changing $uv$. Hence
\begin{equation}\label{Horder}
                 H(K\cap F^j A)\subseteq u F^{j-k}A .
\end{equation}

In particular $H(C)\cong H(M)$, and $h$ is finite since
$F^j C$ has no component below degree $2j$ and $H(M)$ is finite
dimensional. Under \eqref{minorder}, a cycle of $F^j A'$ with $j\ge1$
lifts to $v\in F^j A$ with $dv\in K\cap F^{j+k-1}A$.
Then $v-Hdv$ is a cycle lifting the given cycle and still belongs to
$F^j A$ by \eqref{Horder}. The projection preserves order in the sense
that $\pi(F^j A)\subset F^j A'$. Thus the two cohomology filtrations
agree under the isomorphism. Iterating proves $h=e_0(M)=a$ under
\eqref{minorder}, using Poincaré duality and
\cite[Theorem~3, p.~750]{FHL} for the last equality.

\begin{lemma}\label{liftcurve}
Suppose $A'$ has a filtration $G'$ satisfying \eqref{good} with $e'$
and exact above $h$. Then $A$ has such a filtration with the same
threshold and with $e=e'+k-2$.
\end{lemma}
\begin{proof}
Give $u$ weight $k-1$. Put $T^j=F^j A+uF^{j-k+1}A$ and $G^j=T^{j-e'}\cap\pi^{-1}(G'^j)$.

We have $F^j A\subseteq T^j\subseteq F^{j-k+2}A$ and
$A^+T^j\subseteq T^{j+1}$. Since $g$ is decomposable and has order
$k$ modulo $u$, it belongs to $F^k A+uF^1A$. Indeed, after subtracting
a lift of order $k$, the remaining multiple of $u$ is decomposable. Its coefficient has zero
constant term since $u$ is indecomposable in $A$. Thus
$d(u F^{j-k+1}A)\subseteq F^{j+1}A+u F^{j-k+2}A$ by Leibniz.
This proves $dT^j\subseteq T^{j+1}$.  Intersecting with the inverse
images of $G'$ gives \eqref{good} and $G^1=A^+$, since $\pi$ is
augmented. Moreover $\pi(T^{j-e'})=F^{j-e'}A'$ contains $G'^j$,
so $\pi(G^j)=G'^j$.

On $K$ we have $G^j\cap K=T^{j-e'}\cap K$. For $gv+uw\in K\cap T^i$
the order argument modulo $u$ still gives $uv\in u F^{i-k}A$.
Consequently $H(G^j\cap K)\subseteq G^{j-1}\cap K$. On the associated
graded kernel $H$ induces a map lowering weight by one. Its
anticommutator with the weight-one differential is the identity,
by the contraction just proved. The associated graded sequence of
$K,A,A'$ is exact, since the filtration on $K$ is induced and the
filtration on $A'$ is the quotient filtration. Its long exact cohomology
sequence in weights gives exactness above $h$ for $G$.
\end{proof}

\subsection*{Two elementary facts about the pairings}
We give the algebra behind the two choices of parameter. Let
$S=P/(f_1,\ldots,f_{p-1})$ for a regular homogeneous sequence of
positive degrees, with either cohomological degree or word length as
the grading. A homogeneous family of a common degree whose ideal has
finite colength in $S$ has a regular rational linear combination.
In fact, no associated prime of $S$ contains the whole family.
Such a prime would contain a power of the positive ideal, so would
be that ideal itself. But $S$ has zero socle. To see this, compute
$\Tor_p^P(\Q,S)$ from the Koszul resolution on the $x_i$. The top
homology is the joint annihilator of the $x_i$ up to a shift. It vanishes
since the Koszul resolution of $S$ has length $p-1$. To finish, use
the description of the zero-divisors of a Noetherian ring as the union
of its finitely many associated primes. Each prime excludes only a
proper linear subspace of coefficients, and $\Q$ is infinite.

On adjoining a regular homogeneous parameter $f_p$ the quotient $S/(f_p)$
is finite dimensional. Its Hilbert series is
$\prod_i(1-t^{\deg f_i})/\prod_i(1-t^{\deg x_i})$ by successive regularity,
so it has finite limit at $t=1$. Computing the same top Tor with this new
quotient gives a one-dimensional socle in degree
$\sum_i\deg f_i-\sum_i\deg x_i$. Indeed the Koszul resolution on all
the $f_i$ gives one generator in degree $\sum_i\deg f_i$, whereas
the resolution on the $x_i$ shifts the socle by $\sum_i\deg x_i$.
Every nonzero homogeneous element has a nonzero multiple in the
socle, by multiplying by the highest possible power of the positive
ideal. This yields perfect multiplication into the top degree. Tensoring
with an exterior algebra preserves the pairing by the complementary
exterior monomial basis.

We shall also use this conclusion when such a tensor product occurs
only after taking the associated graded for a finite filtration.
Suppose the grading used for duality is preserved by the filtration.
The dimension in each degree agrees with that of the associated graded.
For a nonzero homogeneous element take its first nonzero symbol.
There is a complementary symbol whose product with it is nonzero
in top degree. We may choose that symbol homogeneous for the filtration
as well, by taking a single contributing component. Their lifts have
nonzero product since its symbol is the nonzero product just obtained.
This proves perfection in the original algebra.

\subsection*{A homogeneous exact parameter and a closed trace}
The pairing just obtained detects a class by multiplying it into the top degree of a finite quotient. To recover information on $C$ itself we need such a pairing over a polynomial ring. Choosing the parameter to be a boundary will allow the trace to vanish on all boundaries.
\begin{lemma}[Closed trace]\label{lem:closedtrace}
There exists a regular even element $\ell=d\beta$ of positive degree
$d_0$ such that $C$ is finite free over $\Q[\ell]$. It admits a
$\Q[\ell]$-linear trace of degree $-(\mathcal D+d_0-1)$ vanishing on
$dC$ and inducing a perfect multiplication pairing over $\Q[\ell]$.
\end{lemma}
\begin{proof}
The pure parts of $dz$, $z\in\mathcal Z$, generate an ideal of finite
colength in $R_0$. Indeed, the quotient by these pure parts is
$P$ modulo the pure parts of the differentials of \emph{all} original
odd generators. The replacements $Q_i$ preserve this ideal, by
successive reduction modulo preceding equations. This polynomial quotient embeds in the cohomology of the associated
pure model.
Indeed its defining ideal consists precisely of the
polynomial boundaries there. The pure model is elliptic by
\cite[Proposition~1, p.~182]{Halperin}.

Choose $n_z\ge1$ with $n_z(|z|+1)=d_0$ independent of $z$.
Powers preserve the radical of the ideal. By the preceding argument
there are rational $c_z$ such that
\[
 \ell=\sum_{z\in\mathcal Z}c_z(dz)^{n_z}=d\beta,\qquad
 \beta=\sum_{z\in\mathcal Z}c_z z(dz)^{n_z-1}
\]
has regular pure part $\bar\ell$ in $R_0$. The odd filtration shows
that $\ell$ is regular on $C$ and that
$\gr_{\rm odd}(C/\ell C)=(R_0/\bar\ell R_0)\otimes\Lambda Z$.
Thus $C/\ell C$ has a perfect multiplication pairing. Its top degree is
\[
 \sigma=\sum_{i=1}^{p-1}(|u_i|+1)+d_0
       -\sum_{i=1}^p|x_i|+\sum_{z\in\mathcal Z}|z|
       =\mathcal D+d_0-1 .
\]

Lift a homogeneous basis of $C/\ell C$ to $C$. These lifts form a
basis over $\Q[\ell]$. Reduction modulo $\ell$ and induction on degree
give generation. It remains to prove linear independence over the polynomial ring.

Suppose there is a nontrivial relation among the lifts. Since $\ell$ is
regular, we may cancel the largest common power of $\ell$ in its
coefficients. Reduction modulo $\ell$ then gives a nontrivial relation
among the original basis elements, a contradiction. Define $\operatorname{tr}:C\to\Q[\ell]$ by taking
the coefficient of the lifted top basis vector. The trace has degree
$-\sigma$. The pairing $(v,w)\mapsto\operatorname{tr}(vw)$ is perfect
over $\Q[\ell]$. In fact its map from $C$ to the module dual, shifted
to preserve degrees, reduces to an isomorphism modulo $\ell$. The
cokernel is bounded below and equals its multiple by $\ell$, so it
vanishes. The source and target are free of the same finite rank,
giving injectivity as well.

We need $\operatorname{tr}(dv)=0$ for every $v$. Since $\ell$ is an
even cycle, it suffices to check the chosen basis. Each basis vector
has degree at most $\sigma$, so the trace of its differential has
degree at most one. There is no degree-one polynomial in $\ell$.
A constant term would require a vector of degree $\sigma-1$, and
this degree vanishes in $C/\ell C$ by the perfect pairing and
$(C/\ell C)^1=0$. This proves closedness.
\end{proof}

\subsection*{One primitive for all products}
\begin{lemma}[Simultaneous primitive]\label{lem:curveprimitive}
For the parameter of Lemma~\ref{lem:closedtrace} there is
$\theta\in C[\ell^{-1}]$ of degree $-1$ such that
\[
             d\theta=1,\qquad \theta^2=0,\qquad
             \theta F^{h+1}C\subseteq C.
\]
\end{lemma}
\begin{proof}
Write $\sigma=\mathcal D+d_0-1$.
Set $U=C[\ell^{-1}]$ and extend the trace by linearity over the
Laurent polynomials. Define $\Res(v)$ to be the coefficient of
$\ell^{-1}$ in $\operatorname{tr}(v)$. Then $\Res$ vanishes on $C$
and on $dU$. Since $\sigma-d_0=\mathcal D-1$, it induces pairings
\begin{equation}\label{residual}
         (U/C)^j\otimes C^{\mathcal D-1-j}\longrightarrow\Q,\qquad
              (\bar v,w)\longmapsto\Res(vw).
\end{equation}
They are perfect. Take homogeneous bases $e_i,e_i^\vee$ dual under
the trace in this order. A basis of $U/C$ is formed by the classes
of $\ell^{-n-1}e_i$ for $n\ge0$, and their partners in $C$ are
$\ell^n e_i^\vee$. Indeed, the pairing takes value one for matching
indices and zero otherwise. The sign convention is given by
$\Res((dv)w)=-(-1)^{|v|}\Res(v\,dw)$.

Choose a representative $\Omega$ of the orientation class of $H(C)$.
No sum of a boundary and an element of $F^{h+1}C$ can equal $\Omega$,
since the second summand would be a cycle representing the orientation.
There is therefore a functional on $C^{\mathcal D}$ taking value one on
$\Omega$ and vanishing on boundaries and on $F^{h+1}C^{\mathcal D}$.
Extend it by zero in other degrees and denote it by $\lambda$.
By \eqref{residual} with $j=-1$ there is a unique
$\theta\in U^{-1}$ with $\lambda(w)=\Res(\theta w)$, since $C^{-1}=0$.

We have $\Res((d\theta)w)=\lambda(dw)=0$ for all $w\in C$.
Perfection at $j=0$ implies $d\theta\in C^0=\Q$. This scalar is
nonzero. Otherwise $\theta$ would be a boundary in $U$, since
$d(\beta/\ell)=1$ contracts $U$ by multiplication, and we would have
$\lambda(\Omega)=0$. After rescaling $\theta$ and $\lambda$ by the
same factor we have $d\theta=1$. Odd degree gives $\theta^2=0$. It remains to show $\theta F^{h+1}C\subseteq C$.
Take $v\in F^{h+1}C$ and test $\theta v$ against all $w\in C$.
Each product $vw$ still lies in $F^{h+1}C$. Thus
$\Res(\theta vw)=\lambda(vw)=0$ and \eqref{residual} gives
$\theta v\in C$. This is where the ideal property allows one choice
of primitive to work for all products.
\end{proof}

\subsection*{A second parameter and word length}
Choose a rational linear form $L$ in the $x_i$ regular on $P/(q_i)$.
The parameter argument applies in the length grading since the $x_i$
generate the positive ideal there. The form $L$ is even and can mix
cohomological degrees. Its differential need not vanish. In particular, $C/L^NC$ below
denotes a quotient of the underlying algebra. We use neither a
differential nor a cohomological grading on that quotient.
By \eqref{doublegr} its length-one symbol is regular on $\gr_F C$.
For $N\ge1$ we obtain
\[
 \ord(L^N v)=N+\ord(v),\qquad
           \gr_F(C/L^NC)\cong(\gr_F C)/(L^N),
\]
where the right-hand $L$ denotes the symbol. Filtering the latter
algebra by powers of the odd ideal gives
$P/(q_1,\ldots,q_{p-1},L^N)\otimes\Lambda Z$.

The odd filtration is finite and preserves word length. Thus the
filtered pairing argument above applies a second time, now with
word length as the grading. Complementary symbols in the tensor
product lift to elements with nonzero product on the top line of
$\gr_F(C/L^NC)$. Its top length is
\[
 \nu_N=\sum_{i=1}^{p-1}(k_i-1)+(N-1)+(m-p+1)=m+c+N-1.
\]

\begin{lemma}[Order modulo a parameter power]\label{lem:curveorder}
For $v\in C$ and $N\ge1$ one has
\begin{equation}\label{orderres}
 vF^{h+1}C\subseteq L^NC
       \quad\Longrightarrow\quad v\in F^{\nu_N-h}C+L^NC .
\end{equation}
\end{lemma}
\begin{proof}
If the conclusion fails, the image of $v$ in $C/L^NC$ has a nonzero
symbol of some length $j<\nu_N-h$. A complementary symbol of length
$\nu_N-j\ge h+1$ lifts to an element of $F^{h+1}C$ whose product
with $v$ survives in the quotient. This contradicts the hypothesis.
Only a finite test up to length $\nu_N-h$ was used. Separation of the
filtration on this possibly inhomogeneous quotient is unnecessary.
\end{proof}

We can now measure the order of the single primitive $\theta$.
Since both $\ell$ and $L$ are regular, we may compare their
localisations in $C[\ell^{-1},L^{-1}]$. For $N\ge h+1$,
Lemma~\ref{lem:curveprimitive} gives $v=L^N\theta\in C$, so
$\theta$ belongs to $C[L^{-1}]$. On this algebra put
\[
                 \nu(z/L^s)=\ord(z)-s,\qquad \nu(0)=+\infty .
\]
Regularity of the symbol of $L$ makes this independent of the
fraction chosen. The order of a product is at least the sum of
the orders, and that of a sum is at least their minimum.
Moreover $\nu(du)\ge\nu(u)+1$, since $dL\in F^2 C$ and
\[
          d(z/L^s)=dz/L^s-s(dL)z/L^{s+1}.
\]
The derivative formula uses only the parity of $L$.

The identity $d\theta=1$ gives $\nu(\theta)\le-1$.
In the other direction, $vF^{h+1}C\subseteq L^NC$ by the same
primitive lemma. Applying \eqref{orderres} and dividing by $L^N$
gives
\[
       \min\{m+c-1-h,0\}\le\nu(\theta)\le-1 .
\]
In particular $h\ge m+c$. With $e_C=h-m-c$ the lower bound becomes
$-1-e_C$. For $j\ge h+1$ every product $\theta x$ with $x\in F^jC$
already belongs to $C$, where $\nu=\ord$. Hence
\[
                   \theta F^jC\subseteq F^{j-1-e_C}C .
\]

\par\vskip-\lastskip\Needspace*{6\baselineskip}
\subsection*{Reconstructing the filtration}
\begin{proof}[Completion of the proof of Theorem~\ref{curve}]
On the curve the required ideals are already explicit. For $s\ge h$
put
\[
       I_s=F^{s+1}C+\theta F^{s+1}C,\qquad
       F^{s+1}C\subseteq I_s\subseteq F^{s-e_C}C .
\]
Graded commutativity makes $I_s$ an ideal. The identity
$d(\theta x)=x-\theta\,dx$ makes it a differential ideal and
$\theta^2=0$ makes multiplication by $\theta$ a contraction on
$I_s$ itself. For the lifting lemma we encode the order bound and
the contraction in a single filtration
\[
             G_C^j=F^j C+I_{\max\{j,h\}} .
\]
This is decreasing and $F^j C\subseteq G_C^j\subseteq F^{j-e_C}C$
by the order estimate and nesting. Also $G_C^1=C^+$ since
$h-e_C=m+c\ge1$. For $j\ge h$ multiplication by $C^+$ raises
weight by at least one, by graded commutativity. The same holds for
$d$, since $d(\theta x)=x-\theta\,dx$ and $dF^{j+1}C\subseteq F^{j+2}C$.
For $j<h$ both operations send $G_C^h$ into $G_C^{h+1}\subseteq G_C^{j+1}$,
so \eqref{good} holds throughout. For $j>h$ multiplication by $\theta$
maps $G_C^j$ into $G_C^{j-1}$ because $\theta^2=0$. The identity
$d(\theta v)+\theta\,dv=v$ passes to symbols, proving exactness above $h$.

Apply Lemma~\ref{liftcurve} in reverse order. The resulting filtration
on $M$ has excess $e_C+\sum_i(k_i-2)=h-m$. Lemma~\ref{selection}
gives a nested family of acyclic differential ideals between
$F^{s+1}M$ and $F^{s-h+m}M$ for $s\ge h$. The first ideal gives
$f\le h$, and Theorem~\ref{transport} gives the assertion for $E$.
Under \eqref{minorder} we proved $h=a$, hence $a\le f\le h=a$ and
the same family satisfies \eqref{curveideal}. Since $r=m$, the bound
is now precisely (II).
\end{proof}

\begin{corollary}\label{fewletters}
The ideals \eqref{curveideal} exist for every elliptic minimal model
with one even generator and for every pure elliptic minimal model
with two even generators. In both cases $f=a$ and injectivity implies
\textup{(II)}.
\end{corollary}
\begin{proof}
For one even generator the reduction is empty. For two even
generators in a pure model choose a nonzero odd differential of
least order. Such a differential exists by ellipticity. Its initial
polynomial is regular in $P$, and all generator differentials have
at least this order. The Leibniz rule gives \eqref{minorder}.
\end{proof}

\begin{example}
For $n\ge3$ take closed generators $\alpha,\beta,\gamma$ in degree
three, an even generator $x$ of degree eight and odd $y,v$ of degrees
$13,8n-1$. Put
\[
 dx=\alpha\beta\gamma,\qquad dy=x\alpha\beta,\qquad
 dv=x^n-nx^{n-2}y\gamma .
\]
The repeated factors give $d^2y=0$, and we have
$d(x^{n-2}y\gamma)=x^{n-1}\alpha\beta\gamma$, giving $d^2v=0$.
The pure relation $x^n$ gives ellipticity by
\cite[Proposition~1, p.~182]{Halperin}. Thus $r=5$ and $a=f$,
even though the only even generator is not closed.
\end{example}

\begin{remark}[The exact threshold of a curve quotient]\label{rem:curvethreshold}
The hypothesis \eqref{minorder} cannot simply be dropped. Consider
the models of \cite[Theorem~1.1, p.~2]{Gaps} with $q\ge5$ and
$K\ge3(3q^2+3q-3)+1$. They have two even generators $x,z$ and odd
generators $\eta,y_0,\ldots,y_q$, with
\[
 dx=d\eta=0,\qquad dz=\eta x,\qquad
 dy_i=x^{q-i}z^i+i\eta y_{i-1}\qquad(y_{-1}=0).
\]
Here $a=3q-2$ and $f\ge4q-6>a$. At $s=a$, \eqref{curveideal} would
already imply $f\le a$. The pure initial relation $dy_0=x^q$ is
regular, but $dz$ has order two, violating \eqref{minorder}.

In fact the quotient $C=M/(y_0,x^q)$ has $h=4q-4$. The word
\[
               w=x^{q-1}z^{2q-1}y_1\cdots y_{q-2}
\]
has this length and is closed. Differentiation of $z$ or use of a
polynomial part of $dy_i$ introduces a factor $x^q$. Every other
term contains $y_0$ or repeats an odd factor. In $C$ eliminate
$y_q$ and its differential, monic in $z$, to obtain a
quasi-isomorphism by Lemma~\ref{lem:regular-elimination}. The image of
$w$ is $\pm q$ times the top basis element
$\eta x^{q-1}z^{q-1}y_1\cdots y_{q-1}$. Nothing in the quotient has
degree one below the top, since every other basis monomial omits a
factor of degree at least two. Thus $w$ represents a nonzero class.
Conversely, the normal monomials have length at most $3q-2$ and the
substitution $z^q=-q\eta y_{q-1}$ can shorten a nonzero monomial only
once, by $q-2$. Hence the projection kills $F^{4q-3}C$. Its injectivity
in cohomology proves the upper bound on $h$. The difference $h-a=q-2$
measures the change in the cohomology filtration for this quotient.
It does not determine the exact value of $f$.
\end{remark}

\begin{proof}[Proof of Theorem~\ref{mainB}]
Use Theorem~\ref{transport} with $h=f$ and $e=f-r$ for the conditional estimate. Theorem~\ref{absolute} and Corollary~\ref{thm:coformal-fibre} construct the ideals at maximal index, and Corollary~\ref{fewletters} supplies them in the remaining cases.
\end{proof}

\section{Sharpness with and without TNCZ}\label{sharp}

The table in Section~\ref{intro} gives two different maxima for the
same triple $(b,f,r)$. To attain the larger estimate, concentrate
all the excess $f-r$ in a single projective factor. To test whether
equality forces TNCZ, keep the product detecting equality and change
the lifting behaviour of other classes.

\subsection*{Two TNCZ fibrations with the same fibre}
Fix $b\ge1$ and $1\le r\le f$. Put $n=f-r+1$ and take
\[
                    F=\CP^n\times(S^2)^{r-1}.
\]
Paradis used this space to prescribe the category and index
\cite[\S4.1, Basic examples~(3), p.~72]{Paradis}. Formality and
the top product give $a=f=n+r-1$, and the $r$ odd generators give
the index by Theorem~\ref{ellindex}. Apply the construction of
Section~\ref{intro} to the first factor. Over the formal base with
cohomology $\Q[z]/(z^{b+1})$, Theorem~\ref{projproducts} gives
\[
  x^{n+1}=zx^\epsilon,\qquad |z|=2(n+1-\epsilon),\qquad
  \HH(E)=f+b(f+2-r-\epsilon),\quad\epsilon=0,1 .
\]
Thus the two bases differ in the degree of $z$.

The first construction already occurs for rational category in
\cite[\S30(b), Example~1, p.~409]{FHT} for the projective factor.
The change of grading and the product with spheres are treated in
\cite[Examples~2 and~3, p.~130]{CFJP}.

In each case all the generators of the fibre cohomology lift as
cycles, proving TNCZ. In the first case the linear term $-z$ in the
differential of the odd projective generator gives a nonzero connecting
homomorphism. In the second, sending all positive fibre generators to
zero defines a retraction onto the base model, hence a rational
section. The homotopy exact sequence then gives injectivity for the
fibre inclusion.

For $n=1$ the first equality has a smooth realisation. The twistor
fibration $S^2\to\CP^{2b+1}\to\HP^b$ sends a complex line to its
quaternionic span. The fibre is the complex projective line in this
span, and the degree-two class restricts to its generator. The three
cohomology rings are truncated polynomial algebras on one even
generator, with nilpotence lengths $1,2b+1,b$. Each space is
formal. Indeed, choose a cycle representing the generator and a
primitive of its first vanishing power. They define a map from the
two-generator model $(\Lambda(z,w),dw=z^l)$, with $l$ that exponent, inducing an
isomorphism in cohomology. Taking the product of the fibre and total
space with $(S^2)^{r-1}$ gives the triples with $f=r$.
The case $b=1$ opens \emph{Geometric Homology Nilpotency of Sphere Fibrations}. There a triple cup product detects sharpness of the integral bound.

\subsection*{A section with a class that cannot lift}
Keep the same integers and put $R=\Q[t]/(t^{b+1})$, $|t|=2n$, with
zero differential. Consider two differential algebras augmented over $R$,
\begin{align*}
 C&=R[x]/(x^{n+1}-tx),\qquad |x|=2,\quad dx=0,\\
 U&=R\oplus R\beta\oplus R\alpha,\qquad
 |\beta|=3,\quad|\alpha|=2n+2,\quad d\alpha=t\beta,\quad d\beta=0 .
\end{align*}
In $U$ the ideal $(\alpha,\beta)$ has square zero. Put
\[
 H=\Span_{\Q}\{h_1,\ldots,h_{r-1}\},\qquad |h_i|=3,\quad dh_i=0,
 \qquad T=(C\times_R U)\otimes\Lambda H.
\]
The two augmentation kernels in the fibre product multiply to zero.
The common augmentation followed by augmentation on the exterior
factor splits $R\to T$.

To identify the homotopy fibre, take a minimal base model $A\sq R$
and factor $A\to T$ as a relative Sullivan extension $A\to S$ followed
by a quasi-isomorphism $S\to T$. Realisation gives a rational fibration
\cite[Proposition~17.9, p.~248, and Theorem~17.10(ii), p.~250]{FHT}. The splitting gives
a section up to homotopy, which can be made strict by homotopy lifting.
By Lemma~\ref{lem:basechange} the induced map
\[
                         R\otimes_A S\longrightarrow T
\]
is a quasi-isomorphism. Both sides are semifree over $R$. For $T$ use
the basis $1,x,\ldots,x^n,\beta,\alpha$ times the exterior monomials,
placing the terms in $\beta$ before those in $\alpha$. Thus tensoring
this map over $R$ with $\Q$ preserves the quasi-isomorphism
\cite[Proposition~6.7(ii), p.~72]{FHT}. The fibre is modelled by $T/(t)$
and cohomology restriction is induced by reduction modulo $t$.

The reduced algebra has zero differential and models
\[
              F=(\CP^n\vee S^3\vee S^{2n+2})\times(S^3)^{r-1}.
\]
Indeed, the pullback over the augmentations models the wedge, since
the augmentations are surjective. The formality maps of the summands
induce a quasi-isomorphism of these pullbacks by the direct sum
decomposition of their augmentation ideals.
Consequently $a=f=n+r-1$. The wedge has index at least one and each
odd sphere has index one. The product inequality
\cite[Proposition~1]{CFJP} gives $r_0(F)\ge r$. Conversely, $\CP^n$
is an elliptic retract with one odd generator, so
Corollary~\ref{retract} gives $a-r_0(F)\ge n-1$. Thus $r_0(F)=r$.

The two projections serve different purposes. Projecting to $U$
and augmenting $\Lambda H$, we see that the coefficient of $\alpha$
in the image of any cycle annihilates $t$. It lies in $(t^b)$, so its
reduction is zero. This excludes a lift of the fibre class of $\alpha$.

For the long product we retain the entire exterior factor. We use the projection
\[
 (C\times_R U)\otimes\Lambda H
 \xrightarrow{\ \operatorname{pr}_1\otimes\mathrm{id}_{\Lambda H}\ }
 C\otimes\Lambda H.
\]
The target has zero differential. Under the projection our product becomes
\[
       x^{n(b+1)}h_1\cdots h_{r-1}=t^b x^n h_1\cdots h_{r-1}\ne0.
\]
Indeed $1,x,\ldots,x^n$ are a free $R$-basis of $C$ by monic division.
Under the Künneth isomorphism the right side is the tensor of
$t^bx^n$ with the exterior orientation, taken to be $1$ when $r=1$.
The product in $H^*(T)$ is therefore nonzero. It gives the lower
bound $n(b+1)+r-1$.

For the reverse inequality take a minimal model map $M_E\to T$.
Cycles lifting the classes of $t,x,\beta,h_i$ map to those elements
exactly, since the first possible nonzero boundary in $T$ has degree
$2n+3$. The product of the lifts of $t,\beta$ is exact. The image of a
primitive differs from $\alpha$ by a cycle of degree $2n+2$. Lift the
class of this difference and subtract the lift from the primitive.
Again there are no boundaries in that degree, proving surjectivity
onto $\alpha$ and hence onto $T$.

In $C$ a nonzero monomial $t^jx^\ell$ with $\ell>0$ satisfies
$\ell\le n(b-j+1)$ by repeated use of $x^{n+1}=tx$. Thus
$j+\ell\le n(b+1)$. Pure powers of $t$ have order at most $b$ in
$R$, and products in $U$ have length at most $b+1$. The exterior
factor adds at most $r-1$. This strict quotient proves
\[
                    \HH(E)=n(b+1)+r-1=f+b(f+1-r).
\]

\subsection*{An elliptic family and the distance from equality}
In the previous example the class that failed to lift lay in a
square-zero summand. We next arrange that a triple Massey product
detects the failure. Fix integers $k\ge1$ and $P\ge Q\ge k+2$.
Take closed generators $x,y$ of degree two and odd generators $u,v,w$
with
\[
                  du=xy^k,\qquad dv=x^P,\qquad dw=y^Q .
\]
The polynomial relations contain powers of both variables, so the
model is pure elliptic. The next calculation explains why changing
just the exponent of $y$ in the first relation affects sharpness.

\begin{proposition}\label{prop:massey-gap}
For this fibre $a=f=P+k$ and $r=3$. The triple Massey product $\langle[x^{P-1}],[x],[y^k]\rangle$ has exactly one value. It is nonzero. For each $b\ge1$ there is an injective fibration with a section and $\HH(B)=b$ in which this value does not lift and
\[
               \HH(E)=P+k+b(P-1)= f+b(f+1-r)-b(k-1).
\]
\end{proposition}
\begin{proof}
\emph{The fibre.} Eliminate the regular pair $u,xy^k$ to obtain
\[
                  C=\Q[x,y]/(xy^k)\otimes\Lambda(v,w).
\]
The initial form $xy^k$ is regular in $\Q[x,y]$, and $k+1$ is the
smallest order of a nonzero generator differential. Hence
\eqref{minorder} holds.

We compute the threshold $h$ of Theorem~\ref{curve}. The element
$x^P y^{k-1}w$ is a cycle of length $P+k$ in $C$. A primitive would
have a term $Hvw$ with $Hy^Q=0$ and $Hx^P=x^P y^{k-1}$. The first
equation forces $H\in(x)$, contradicting the coefficient of $x^P$
in the second.

For the upper bound localise at $x^N+y^N$ with $N\ge P$. This element
is regular modulo $xy^k$, since it is divisible by neither $x$ nor $y$.
The ideals $(y^k)$ and $(x)$ become comaximal, giving two components
with $y^k=0$ and $x=0$, respectively. Set
\[
                    \theta=(v/x^P,w/y^Q)
\]
in this product. Then $d\theta=1$ and $\theta^2=0$. We claim that
\[
           \theta F^j C\subseteq F^{j-P+1}C \qquad(j\ge P+k+1).
\]
On the first component a monomial of length at least $j$ whose
product with $v/x^P$ is nonzero contains at most $k-1$ copies of $y$
and no $v$. It may contain $w$ once. Its $x$-exponent is therefore
at least $j-k\ge P+1$. After division, the remaining factor $x$ lets
us extend the result by zero on the other component. On the second
component a monomial contributing to the product with $w/y^Q$
contains neither $x$ nor $w$. Only $v$ can occur as an odd letter.
Division leaves at least $j-1-Q\ge k$ copies of $y$, again permitting
extension by zero.
The two losses of length are $P-1$ and $Q-1$,
which proves the claim. Every cycle of order above $P+k$ now has a
primitive in $C$ obtained by multiplication by $\theta$. Consequently
$h=P+k$ and Theorems~\ref{curve} and~\ref{ellindex} give
\[
                         a=f=P+k,\qquad r=3.
\]

For later use we record the acyclic ideals given by this calculation
on the curve. For $s\ge P+k$ put
\[
 J_s=F^{s+1}C+\theta F^{s+1}C,\qquad
           F^{s+1}C\subseteq J_s\subseteq F^{s-P+2}C .
\]
These are ideals by graded commutativity, stable under the differential
since $d(\theta z)=z-\theta\,dz$. Multiplication by $\theta$ preserves
each $J_s$ by $\theta^2=0$ and contracts it.

\smallskip\noindent
\emph{The fibration.} Over the minimal base $(\Lambda(t,\xi),d)$ with $|t|=2(P-1)$,
$dt=0$ and $d\xi=t^{b+1}$, change only one differential, setting
\[
                            Dv=x^P-t(x+y).
\]
The total model is minimal and sending the fibre generators to zero
gives a section. The projection therefore splits on homotopy groups,
so the fibre inclusion is injective. The base has the rational
cohomology algebra $\Q[t]/(t^{b+1})$, and the projection of its model
onto that algebra is a quasi-isomorphism. Thus $\HH(B)=b$.
For even cocycles $\alpha,\beta,\gamma$ with $dv=\alpha\beta$ and $du=\beta\gamma$, use $\alpha u-v\gamma$. Here the representative is $\omega=x^{P-1}u-y^kv$. The indeterminacy is
\[
            [x^{P-1}]H^{2k+1}(F)+H^{2P-1}(F)[y^k].
\]
The first summand vanishes since $u$ spans degree $2k+1$ and $du\ne0$.
For the second, eliminate the regular sequence $x^P,y^Q$ with $v,w$ by Lemma~\ref{lem:regular-elimination}. In $B_0\otimes\Lambda u$, where $B_0=\Q[x,y]/(x^P,y^Q)$, every odd cycle is $hu$ with
$h\in\Ann_{B_0}(xy^k)=(x^{P-1},y^{Q-k})$ by the monomial basis.
In degree $2P-1$, the polynomial degree of $h$ is $P-k-1<P-1$. Thus $h\in(y^{Q-k})$, so $hy^k=0$. This kills the second summand. The image $x^{P-1}u$ of $\omega$ is nonzero and boundaries here are polynomial. This proves uniqueness and nonformality. Noncoformality follows from $r<a$ and \cite[Proposition~3]{CFJP}.

The failure of TNCZ requires a separate argument. To see why the
class $[\omega]$ cannot lift, pass to $R=\Q[t]/(t^{b+1})$ by
Lemma~\ref{lem:basechange}. A putative lift can be made equal to
$\omega$ modulo $t$ by subtracting a boundary. But
\[
                         D\omega=t(xy^k+y^{k+1}).
\]
The coefficient of $t$ represents a nonzero fibre class, since the
polynomial boundaries form $(xy^k,x^P,y^Q)$ and $Q\ge k+2$.
A correction divisible by $t$ changes this coefficient only by a
fibre boundary. The obstruction is already present modulo $t^2$,
which proves failure of TNCZ for every $b\ge1$.

\smallskip\noindent
\emph{The upper bound.} Eliminate $u,xy^k$ after this base change.
The monomial $xy^k$ remains regular over $R$, so we have a strict
projection onto $(R\otimes C,D)$. The only perturbation replaces $v$
by $-t(x+y)$ and preserves fibre order. Set $s_i=P+k+i(P-1)$. In
the proof of Theorem~\ref{transport} we can therefore use
\[
                    \mathcal J=\sum_{j=0}^b (t^j)\otimes J_{s_{b-j}}.
\]
Indeed $J_{s_i}\subseteq F^{s_{i-1}+1}C$ for $i\ge1$, so the
perturbation lands in the next summand. The successive quotients for
the $t$-adic filtration are copies of the acyclic ideals $J_{s_i}$
up to degree shift, and a word of length $s_b+1$ with $j$ letters $t$
has fibre length at least $s_{b-j}+1$. Since the original model is
minimal, this gives $\HH(E)\le s_b$.

\smallskip\noindent
\emph{A class detecting the bound.} Put $N_i=P+i(P-1)$ and
$X_i=x^{N_i}y^{k-1}w$. In the curve quotient these are cycles, and
for $1\le i\le b$ we have
\[
            D(x^{i(P-1)}y^{k-1}vw)=X_i-tX_{i-1}.
\]
The two surviving terms arise from $x^P$ and $-tx$ in $Dv$.
The term from $-ty$ and the one from $Dw$ are divisible by $xy^k$.
Thus in cohomology the $b$ successive relations identify $[X_b]$
with $t^b[X_0]$. This identity alone does not imply nonvanishing,
since $t$ is nilpotent.

If $t^bX_0$ were a boundary,
the coefficient $H$ of $vw$ in a primitive would satisfy
\[
             Hy^Q=0,\qquad H(x^P-t(x+y))=t^bx^Py^{k-1}.
\]
The first equation gives $H\in(x)$ because reduction modulo $x$
takes place in $R[y]$, where $y^Q$ is regular. The second equation
has nonzero right hand side by the monomial basis, so $H\ne0$.
It has a highest power $x^d$, $d>0$,
with nonzero coefficient in $R[y]/(y^k)$. This coefficient survives
at $x^{P+d}$ in the second equation, a contradiction. Hence
$[X_b]=t^b[X_0]\ne0$.

To detect the same class in the initial minimal algebra we must
correct $X_b$. Since $DX_b=x^{N_b}y^{Q+k-1}$ and $Du=xy^k$, the cycle
\[
                         X_b-x^{N_b-1}y^{Q-1}u
\]
maps to $X_b$. The first monomial has length $N_b+k$ and the
correction has length $N_b+Q-1>N_b+k$, since $Q\ge k+2$. Thus
lifting the class preserves its order. Lemma~\ref{lem:elementary}
and the upper bound just proved give
\[
             \HH(E)=P+k+b(P-1),\qquad
             f+b(f+1-r)-\HH(E)=b(k-1).\qedhere
\]
\end{proof}

In particular $k=1$ gives equality. For $P=Q=3$ the fibre
has differentials $xy,x^3,y^3$. This is the nonquadratic example of
Paradis \cite[\S4.6, p.~83]{Paradis} studied in Section~\ref{graphs}. Here we obtain $\HH(F)=4$ and
$\HH(E)=4+2b$ for the indicated twisting.
\Needspace*{9\baselineskip}
\begin{proof}[Proof of Theorem~\ref{mainD}]
For $b\ge1$ and $1\le r\le f$, put $n=f-r+1$. The two extensions of $\CP^n\times(S^2)^{r-1}$ above attain (I) and (II) under TNCZ, with respective coefficients $n+1$ and $n$ of $b$. Only the second is injective. The fibre product of algebras instead gives equality in (II) with a section, even at $r=1$ and $r=f$. The class of $\alpha$ does not lift.

For $f>r\ge3$, take $k=1$ and $P=Q=f-r+2$ in Proposition~\ref{prop:massey-gap}. Multiply the fibre and total space by $(S^3)^m$, $m=r-3$, extending the section at the basepoint. The fibre remains elliptic with $r$ odd generators, so its index is $r$ by Theorem~\ref{ellindex}. The pulled-back Massey product contains $[\omega]$. Restricting at the basepoint sends every value to the original singleton by naturality. A lift would restrict to a lift of the old value, which is impossible.

We can determine the entire indeterminacy. Write $s_J$ for the increasing product of the degree-three sphere classes $s_i$ indexed by $J\subseteq\{1,\ldots,m\}$. A basis is
\[
 [x^{P-1}]s_i\quad(1\le i\le m),\qquad
 [y^{P-1-3\ell}]s_J\quad(|J|=2\ell+1,\ \ell\ge0,\ 3\ell\le P-2).
\]
Indeed, in $B_0\otimes\Lambda u$ the annihilator of $xy$ is $(x^{P-1},y^{P-1})$. Thus the old fibre has no odd cohomology below $2P+1$ and its even part is $\Q[x,y]/(x^P,y^P,xy)$. For the enlarged fibre, $[x^{P-1}]H^3$ gives the first family. In $H^{2P-1}$ the coefficient of $s_J$ has polynomial degree $P-2-3\ell$ for $|J|=2\ell+1$. Multiplying by $[y]$ kills all terms containing $x$ and gives exactly the second family. Künneth proves independence. Taking $|J|=1$ gives $[x^{P-1}]s_i$ and $[y^{P-1}]s_i$, hence $2m$ independent directions. For $P=5$ and $m=3$ the further class $[y]s_1s_2s_3$ occurs.

All these directions lift since $x,y,s_i$ remain closed. Each value therefore has the same obstruction $[y^2]$ modulo $t^2$. In fact $[\omega]$ spans the cokernel of restriction in degree $2P+1$. Terms involving spheres lift by the preceding low-degree calculation. The two old classes have representatives $x^{P-1}u,y^{P-1}u$ in the quotient, and the latter lifts by the cycle $y^{P-1}u-xw$.

On both fibre and total space the long cycles above multiply by the
exterior orientation and remain essential by Künneth. For the fibre
one uses the displayed minimal cycle with $N_b$ replaced by $P$.
Tensoring the strict quotients adds at most $r-3$ to their lengths
by Lemma~\ref{lem:elementary}. Thus the values for the new fibre and
total space are respectively
\[
 \HH(F)=P+1+(r-3)=f,\qquad
 \HH(E)=P+1+b(P-1)+(r-3)=f+b(f+1-r).
\]
As $\catz F\ge e_0(F)\ge f>r$, the fibre cannot be coformal.
\end{proof}

At $b=1$, $f=4$, $r=3$, the maxima for $\CP^2\times S^2\times S^2$ are seven and six. The cubic fibre of Proposition~\ref{prop:massey-gap} has three odd generators and four cohomology indecomposables. The twisting $Dv=x^3-t(x+y)$ gives six with a section and without TNCZ. Iwase's examples in \emph{Geometric Homology Nilpotency of Sphere Fibrations} show that rational injectivity alone does not suffice for the geometric version of (II).

Return to the elliptic examples in the proof of Theorem~\ref{mainD}.
For $X=F$ and $X=E$, multiplying the long cycle by the exterior
orientation gives an essential cocycle of order at least $\HH(X)$.
The inequalities $e_0(X)\le\catz(X)\le\HH(X)$ therefore give
\[
                 e_0(X)=\catz(X)=\HH(X).
\]
In these examples the same class detects both the category and the
length of an optimal quotient. How much of this coincidence is forced
by equality in (II)? For an odd-sphere fibre, equality means simply
$\HH(E)=\HH(B)+1$. In terms of the gap $g$ of Theorem~\ref{mainF},
this can be written as
\[
                 g(E)-g(B)=1-\bigl(\catz(E)-\catz(B)\bigr).
\]
Thus a rise of one in category preserves the gap, whatever its
size. The next part constructs such fibrations with arbitrarily
large gaps. In these examples no cohomology class detects the
length of an optimal quotient of either the base or the total space.

\Needspace*{9\baselineskip}
\articlepart{II}{Sphere fibrations, category gaps and Euler cancellation}
\section{An elliptic family and its acyclic ideals}\label{sec:gapfamily}

A product which is exact in a minimal algebra can still prevent a
short strict quotient. Indeed, killing the product requires killing
a primitive, and the kernel must then contain every multiple of that
primitive. The following observation will be used here and in
Section~\ref{increase}.

Let $(D,d)$ be a connected cdga and $\Omega$ a cocycle representing
a nonzero class. If an acyclic differential ideal $J$ contains
$(D^+)^s$, there is a functional $\ell$ in degree $|\Omega|$ with
$\ell(\Omega)=1$ and $\ell(J+dD)=0$. To obtain it, extend a
functional on the cohomology of $D/J$ to its cochains. Extend it by
zero in other degrees and write
\[
 R_\ell=\{v\in D:\ell(vD)=0\}.
\]
The Leibniz rule makes $R_\ell$ a differential ideal. We have
\[
 (D^+)^s\subseteq J\subseteq R_\ell,\qquad
 Z(D)\cap(D^+)^s\subseteq dJ\subseteq dR_\ell .
\]
In particular a closed word of length at least $s$ must admit a
primitive pairing to zero with \emph{every cochain}. When a primitive
is forced, it can in turn be used to construct another cycle in $J$.
This happens twice in succession in Appendix~\ref{app:recurrence}.
The ideal $R_\ell$ itself may fail to be acyclic, as we shall see in
Section~\ref{increase}.

We use the family of \cite[Theorem~1.1, p.~2]{Gaps} first as a fibre
and then as part of the base. The relative estimate is
Proposition~\ref{gapbound}. For an odd sphere fibre,
Section~\ref{sec:odd} gives a bound for small bases
(Theorem~\ref{thm:small-base}), a dichotomy under quadratic duality
(Theorem~\ref{thm:exact-dichotomy}) and equality in (II) with
arbitrarily large gap (Theorem~\ref{largegap}). Together with the
example of Section~\ref{increase}, this proves Theorem~\ref{mainF}.
Only rational types will be needed.

\subsection*{The model and the choice of degrees}
For integers $q\ge5$ and $K\ge3(3q^2+3q-3)+1$, put
\[
 W=3q^2+3q-3,\qquad R_*=W+1,\qquad L=2WR_*+1,
 \qquad (\lambda_1,\lambda_2)=(L+1,L+R_*).
\]
Let $V_{q,K}$ have minimal model $M=\Lambda(x,z,\eta,y_0,\ldots,y_q)$, with $x,z$ even, all other generators odd, and
\begin{equation}\label{gapdiff}
 \begin{aligned}
 dx&=d\eta=0,\qquad dz=\eta x,\\
 dy_i&=x^{q-i}z^i+i\eta y_{i-1}\qquad(0\le i\le q,\ y_{-1}=0).
 \end{aligned}
\end{equation}
In $d^2y_i$ the contributions from the two summands cancel. The order $x,\eta,z,y_0,\ldots,y_q$ is a Sullivan order.

We specify the degrees in two steps. Use auxiliary degrees $2,4,3,2q-1+2i$ for $x,z,\eta,y_i$, respectively. Give the same generators weights
\[
 (1,0),\quad (1,1),\quad (0,1),\quad(q,i).
\]
For a word of auxiliary degree $\delta$ and weight $(w,g)$ use the actual cohomological degree
\[
             \delta+2K(\lambda_1 w+\lambda_2g).
\]
This additive even shift preserves the signs. The differential increases $\delta$ by one and preserves weight, so has degree one. In particular $|y_q|=q(|x|+|\eta|-1)-1$ is the largest generator degree.

\begin{theorem}[{\cite[Theorem~1.1, p.~2]{Gaps}}]\label{gapabsolute}
For the rational type $V_{q,K}$ defined above,
\[
 e_0(V_{q,K})=\catz(V_{q,K})=3q-2,\qquad
 4q-6\le\HH(V_{q,K})\le4q-4 .
\]
\end{theorem}

Determining $\HH(V_{q,K})$ within this interval remains an open question here. The equality $h=4q-4$ in Remark~\ref{rem:curvethreshold} concerns one chosen quotient and does not imply $f=4q-4$. Appendix~\ref{app:recurrence} gives an independent proof of the theorem by a triangular recurrence. It replaces the explicit formula for the orientation functional in \cite{Gaps} and explains why two primitives must be chosen in the same ideal.

\subsection*{The family as a fibre}
The term $\eta y_{q-1}$ in \eqref{gapdiff} costs $q-2$ factors just once, independently of the base.

\begin{proposition}\label{gapbound}
Let $F\to E\to B$ be a rational fibration with $F$ of type $V_{q,K}$, where $q\ge5$ and $K\ge3(3q^2+3q-3)+1$. With the notation of \S1, $f-a\ge q-4$ and $r=q+2$. If the fibration is injective, then
\[
                 \HH(E)\le4q-4+b(q-1).
\]
In particular \textup{(II)} holds.
\end{proposition}

\begin{proof}
Theorem~\ref{gapabsolute} gives the gap estimate. Theorem~\ref{ellindex} counts the $q+2$ odd generators. Take a minimal relative model over the minimal base. Its total algebra is minimal by injectivity. Change the base to a strict quotient $R$ of length $b$ and put $\mathfrak b=R^+$. This gives a surjective quasi-isomorphism by Sullivan base change. Denote the new differential by $D$.

The differential ideal generated by $y_0,y_q$ and their differentials is acyclic. To see this set $y_0=y_q=0$ in $Dy_0,Dy_q$ and denote the results by $p_0,p_q$ in
\[
               C=R[x,z]\otimes\Lambda(\eta,y_1,\ldots,y_{q-1}).
\]
Filter $C$ by the powers of the nilpotent ideal generated by $\mathfrak b$ and the exterior generators. The associated graded algebra is free over $\Q[x,z]$ and the initial forms are $x^q,z^q$. Regularity lifts successively. Indeed multiplication by $p_0$ preserves the filtration order of each nonzero element because multiplication by $x^q$ is injective on the associated graded. Thus the associated graded of $C/(p_0)$ is the quotient by $x^q$, on which $z^q$ acts injectively. Applying the same argument there proves regularity of $p_q$ modulo $p_0$.

Thus Lemma~\ref{fullelim} applies with $Y=\langle y_0,y_q\rangle$. It is regularity of the two equations \emph{after} setting the removed letters to zero that gives acyclicity.

In the resulting strict quotient, reduce powers of $x,z$ by the two relations $p_0=p_q=0$. Each substitution either increases base order or replaces $z^q$ by $-q\eta y_{q-1}$. The latter operation occurs at most once in any nonzero branch, because the reductions never remove $\eta$. Thus all reductions terminate. The final fibre length is at most $2(q-1)+q=3q-2$. A correction of base order one contains at least one fibre generator by absolute minimality, so decreases fibre length by at most $q-1$. A correction of order $j\ge2$ decreases it by at most $q\le j(q-1)$. If a product starts with $\ell$ positive base factors, its original length in a nonzero branch is bounded by
\[
 \ell+3q-2+(q-2)+(b-\ell)(q-1)\le4q-4+b(q-1).
\]
Products of generators and positive base elements suffice since they span all augmentation powers. For $b\ge1$ the quantity $f+b(f+1-r)$ exceeds the last bound by at least $b(2q-6)-2>0$. When $b=0$ the base is rationally contractible and $\HH(E)=f$.
\end{proof}

\section{Sphere fibres and the Euler class}\label{sec:odd}

In Section~\ref{sec:gapfamily} we used a space with a large gap as the fibre. We now move it to the base and ask what even the simplest fibre can change.

For a fibration $S^t\to X\to B$ with $t\ge2$ we write $b=\HH(B)<\infty$.
The two proposed bounds for $\HH(X)$ are $2b+1$ in general and $b+1$
when the fibre inclusion induces an injection on rational homotopy.
The even sphere has the regular presentation $dy=x^2$, so
Theorem~\ref{thm:regular} gives both bounds. For an odd sphere the
relative algebra has a single new generator. Passing from this algebra to the minimal model is the principal difficulty in proving the general estimate.

Let $\mathcal P=(\Lambda W,D)$ be the minimal model of the base.
For $t\ge3$ odd the relative Sullivan model is
\begin{equation}\label{eq:odd-extension}
 \mathcal P\longrightarrow\mathcal S=\mathcal P\otimes\Lambda(u),
 \qquad |u|=t,\quad Du=\varepsilon\in Z^{t+1}(\mathcal P)
\end{equation}
by \cite[\S15(b), Example~4, p.~202]{FHT}. We call $\varepsilon$ the
Euler cocycle. A change $u'=cu+a$ with $c\in\Q^\times$ and $a\in\mathcal
P^t$ replaces it by $c\varepsilon+Da$. Minimality makes $Da$
decomposable. Thus the vanishing of the image of $\varepsilon$ in
$\mathcal P^+/(\mathcal P^+)^2$ is independent of this choice.
The linear part of the relative differential is dual, up to sign, to
the connecting homomorphism in rational homotopy
\cite[Proposition~15.13, p.~214]{FHT}. Hence rational homotopy injectivity of the fibre inclusion is equivalent to decomposability of $\varepsilon$.

\begin{proposition}[Decomposable Euler cocycle]\label{prop:decomp}
If $\varepsilon\in(\mathcal P^+)^2$, including $\varepsilon=0$,
then $\HH(X)\le b+1$.
\end{proposition}
\begin{proof}
This statement appears in \cite[Proposition~16.21, p.~294]{Geo}.
Choose a strict quotient $\pi:\mathcal P\sq A$ of length $b$.
The kernel of the extended surjection
$\mathcal S\to A\otimes\Lambda u$ with $du=\pi(\varepsilon)$ has
subcomplex $\ker\pi$ and quotient a shift of $\ker\pi$. Both are
acyclic. A product of $b+2$ elements of positive degree in the target
vanishes, since each nonzero summand would require at least $b+1$
factors from $A^+$. The source is minimal by decomposability, so the
extended surjection is the required strict quotient.
\end{proof}

\subsection*{Cancellation and the comparison map}

If the Euler cocycle has a nonzero linear part, use this part as a
basis vector in $W^{t+1}$ and then replace the vector by the entire
cocycle. The second change is triangular and invertible because every
decomposable term involves generators of smaller degrees. Denote the
resulting even generator by $e=\varepsilon$. We have
\[
 \mathcal P=(\Lambda(e,V),D),\qquad De=0,\qquad
 M_X=\mathcal P/(e)=(\Lambda V,\bar d).
\]
Indeed multiplication by $e$ is injective on $\mathcal P$.
Eliminating the regular pair $(u,e)$ by
Lemma~\ref{lem:regular-elimination} gives a quasi-isomorphism
$\mathcal S\sq M_X$, and the differential $\bar d$ is decomposable.
In particular the map $X\to B$ has model $\mathcal P\to\mathcal P/(e)$.

Regard $\Lambda V$ as a graded subalgebra of $\mathcal P$, extend
$\bar d$ by $\bar d e=0$, and set $\Theta=(D-\bar d)/e$.
The numerator has image in $e\mathcal P$. Since $e$ is even and
regular, the division defines a derivation of degree $-t$ with
$\Theta(e)=0$. Expanding $D^2$ gives
\[
 0=e(\bar d\Theta+\Theta\bar d+e\Theta^2)
   =e(D\Theta+\Theta\bar d).
\]
Since multiplication by $e$ is injective, $D\Theta+\Theta\bar d=0$. On a generator, each term of
$(D-\bar d)v$ contains $e$ and at least one further factor by
minimality. The derivation rule therefore gives
\begin{equation}\label{eq:A-length}
 \Theta((\mathcal P^+)^j)\subseteq(\mathcal P^+)^j
 \qquad(j\ge1).
\end{equation}

\begin{proposition}[Explicit comparison]\label{prop:comparison}
The map $j(\alpha)=\alpha-u\Theta(\alpha)$ for $\alpha\in M_X$
is a multiplicative section of $\mathcal S\sq M_X$ and a
quasi-isomorphism. Given a strict quotient $\pi:\mathcal P\sq A$ of
length $b$, the composite
\begin{equation}\label{eq:comparison}
 \chi:M_X\xrightarrow{j}\mathcal S
 \xrightarrow{\pi\otimes1} C=A\otimes\Lambda u,
 \qquad du=\eta=\pi(e),
\end{equation}
is a quasi-isomorphism and $\chi((M_X^+)^{b+1})=0$.
\end{proposition}
\begin{proof}
Because $u$ and $\Theta$ are odd and $u^2=0$, we have
\[
 \begin{aligned}
 j(\alpha)j(\beta)
 &=\alpha\beta-u\big((\Theta\alpha)\beta+
                   (-1)^{|\alpha|}\alpha\Theta\beta\big)
   =j(\alpha\beta),\\
 Dj(\alpha)&=\bar d\alpha+uD\Theta\alpha
            =\bar d\alpha-u\Theta\bar d\alpha=j(\bar d\alpha).
 \end{aligned}
\]
Cancellation sends $j(\alpha)$ to $\alpha$. Both cancellation and
$\pi\otimes1$ are quasi-isomorphisms, the latter by the two-step
filtration used in Proposition~\ref{prop:decomp}. This proves both
quasi-isomorphism claims. For $\alpha\in(M_X^+)^{b+1}$, equation
\eqref{eq:A-length} puts both $\alpha$ and $\Theta\alpha$ in $\ker\pi$.
\end{proof}

Put $G=\im\chi$ and $K_\chi=\ker\chi$. The map $H(G)\to H(C)$ is
split surjective because the composite $H(M_X)\to H(G)\to H(C)$ is
an isomorphism. Its kernel is measured by the connecting map
\[
 \frac{G^i\cap dC^{i-1}}{dG^{i-1}}
       \xrightarrow{\ \cong\ } H^{i+1}(K_\chi),
 \qquad [\chi(y)]\longmapsto[\bar d y].
\]
Indeed, writing $i:G\to C$, we have
$H(G)=\im H(M_X\to G)\oplus\ker H(i)$.
Exactness makes the connecting map onto, with kernel the first
summand. Restriction to the second gives the stated isomorphism.

Thus $G$ gives the required strict quotient precisely when every
cycle in $G$ bounding in $C$ has a primitive in $G$. We will exhibit
a nonzero connecting class at the end of Section~\ref{increase}.

Projecting an optimal acyclic ideal of the base directly to
$M_X$ can also fail. In
the Hopf model
\[
 \mathcal P=(\Lambda(a_4,v_7),Dv=a^2),\qquad Du=a,
\]
the acyclic ideal $(v,a^2)$ projects to $(v)$ in $(\Lambda(v_7),0)$.
The resulting ideal contains an essential class.

\subsection*{A socle condition on the image of the Euler class}

If the image of the Euler class annihilates the augmentation ideal at
the cochain level, a square-zero extension enables us to keep precisely
the required length. The issue is to realise the extension as a
quotient of its own minimal model.

For a differential graded module $L$, let $s^i L$ denote suspension up
by $i$, with
\[
 d(s^i z)=(-1)^i s^i dz,\qquad
 a(s^i z)=(-1)^{i|a|}s^i(az).
\]
A square-zero extension $R\ltimes L$ has underlying complex $R\oplus L$,
with multiplication given by the algebra structure on $R$, its module
action on $L$ and the relation $L^2=0$.

\begin{lemma}[A strict model of a square-zero extension]\label{cover}
Let $\pi:\mathcal P\sq A$ be a strict quotient of a simply connected
minimal Sullivan algebra. Suppose $I$ is a differential ideal of $A$
concentrated in degrees at least four and $IA^+=0$. For $t\ge3$ the cdga
\[
                  T=(A/I)\ltimes s^t A^+
\]
is a strict quotient of its minimal model and $\nil T=\nil A$.
\end{lemma}
\begin{proof}
The action of $A/I$ on $s^tA^+$ is well defined by the annihilator
hypothesis. A nonzero product of homogeneous elements of positive
degree in $T$ has a nonzero term with at most one suspended factor,
and therefore gives a nonzero product of the same length in $A$.
Conversely, if $a_i\in A^+$ for every $i$ and $a_1\cdots a_l\ne0$, then
$(s^t a_1)\bar a_2\cdots\bar a_l\ne0$ in $T$, where the bars denote
reduction modulo $I$. These arguments include the case of unbounded
product length.

\smallskip\noindent\emph{A free module mapping onto the augmentation ideal.}
For $\mathcal P=(\Lambda W,D)$ take the acyclic closure
$\mathcal K=\mathcal P\otimes\Lambda\bar W$ of Lemma~\ref{lem:acyext}. We use both $D\bar w=w-h_w$ and the fact that each term of $h_w$ contains an ordinary letter and a barred letter.

Put $N=\mathcal K^+/\mathcal P^+$. This is a free graded
$\mathcal P$-module on the nonconstant monomials in $\bar W$.
Use these monomials to split the projection as graded modules and
write $\tilde z$ for the lift of $z\in N$. Then
\[
 D\tilde z=\widetilde{d_N z}+\partial z,\qquad
 \partial z\in\mathcal P^+ .
\]
The identities $D\partial+\partial d_N=0$ and
$\partial(az)=(-1)^{|a|}a\partial z$ follow from $D^2=0$ and the
module rule. Thus $sN\to\mathcal P^+$, $sz\mapsto\partial z$, is a
differential module map. It is onto because $\partial\bar w=w$.
All coefficients of $d_N$ in the monomial basis lie in $\mathcal P^+$,
since the same is true of every term of $D\bar w$.

\smallskip\noindent\emph{An algebra surjection with decomposable differential.}
Suspend the preceding map by $t$ and compose with $s^t\pi$. We obtain
a surjective differential $\mathcal P$-module map
$s^{t+1}N\to s^tA^+$. Let $Z$ be the graded span of the suspended
module basis. Adjoin $Z$ as algebra generators to $\mathcal P$, using
the module differential on each generator. The extended derivation
squares to zero since the submodule spanned over $\mathcal P$ by
$Z$ is precisely $s^{t+1}N$. Its differential has coefficients in
$\mathcal P^+$ and every $z\in Z$ has degree at least $t+2$.
Ordering by degree therefore gives a minimal Sullivan algebra
$\mathcal D=\mathcal P\otimes\Lambda Z$. The maps on $\mathcal P$
and $Z$ extend to a surjection $\rho:\mathcal D\to T$, since the
product of two elements in the suspended summand of $T$ is zero.

\smallskip\noindent\emph{Removing the kernel cohomology.}
The kernel has no elements in degrees zero, one or two. Indeed
$\mathcal D^2=\mathcal P^2$ and $T^2=A^2$. Both spaces in degree
two consist of cycles and have zero boundaries there, so $\pi$ is
an isomorphism in this degree. Starting at $n=3$, take representatives
of a basis of \mbox{degree-$n$} cohomology of the current kernel. Adjoin one
generator of degree $n-1$ for each representative, with that
representative as differential and with image zero in $T$.
No new element of degree $n$ arises because there are no degree-one
generators. Independence of the chosen classes prevents new kernel
cohomology in degree $n-1$. All lower degrees stay unchanged.
Passing to the union produces a simply connected Sullivan algebra
$\mathcal D'$ and a surjective quasi-isomorphism $\mathcal D'\sq T$.

The initial generators of $\mathcal D$ remain cycles in the
indecomposable complex of $\mathcal D'$ and their images generate
$T$. By Lemma~\ref{lem:capture} the restriction to the minimal
factor is onto and a quasi-isomorphism. This last step matters because
the generators used to kill cohomology may have linear differentials.
\end{proof}

\begin{proposition}\label{socleeuler}
Suppose the Euler cocycle has nonzero linear part. If its class in an
optimal strict quotient $\pi:\mathcal P\sq A$ has a representative
$\eta$ with $\eta A^+=0$, then $\HH(X)\le b$.
\end{proposition}
\begin{proof}
Lift a primitive of the difference $\eta-\pi(\varepsilon)$ through
$\pi$ and add it to $u$. This changes the Euler cocycle by a boundary,
so we may normalise it to $e$ with $\pi(e)=\eta$.
Inside the target $C$ of \eqref{eq:comparison}, consider the
differential subalgebra $C_0=A\oplus uA^+$. It contains the image
of $\chi$ by \eqref{eq:A-length}. Since $e$ has nonzero linear part and boundaries in
$\mathcal P$ are decomposable, $[\eta]=\pi_*[e]\ne0$. We can
therefore remove the contractible subcomplex $\Q u\oplus\Q\eta$
from $C$ at the level of complexes. The graded decomposition
$C=C_0\oplus\Q u$ shows that inclusion induces an isomorphism of complexes
\[
 C_0/\Q\eta \xrightarrow{\cong} C/(\Q u\oplus\Q\eta).
\]
The left side is a cdga because $\eta A^+=0$ makes $\Q\eta$ an
ideal of $C_0$. The composite $M_X\to C_0\to C_0/\Q\eta$ is a
quasi-isomorphism, since under the displayed identification it is
$\chi$ followed by projection along a contractible subcomplex.
Since $d(ua)=-u\,da$
for $a\in A^+$, we have
\[
     C_0/\Q\eta\cong(A/\Q\eta)\ltimes s^tA^+.
\]
Lemma~\ref{cover} supplies a strict quotient of the minimal model of
this algebra of length $b$. Its minimal model is isomorphic to $M_X$
by uniqueness, which proves the assertion.
\end{proof}

\subsection*{Formal bases}

The preceding criterion uses a particular representative in a short
quotient. Formality offers a different way to control the image of
$\chi$. One can arrange that its component without $u$ is generated
entirely by images of cocycles.

\begin{lemma}[Normalised formality map]\label{lem:formal-coordinates}
Suppose $\mathcal P$ is formal and $e$ is a closed minimal generator.
There are homogeneous coordinates
\[
 \mathcal P=\Lambda(W_{\mathrm c}\oplus W_{\mathrm n}),\qquad
 DW_{\mathrm c}=0,\qquad e\in W_{\mathrm c},
\]
and a surjective quasi-isomorphism $\pi:\mathcal P\sq H(\mathcal P)$
with $\pi(W_{\mathrm n})=0$.
\end{lemma}
\begin{proof}
Compose a formality morphism with the inverse of its induced
cohomology automorphism. The resulting map $\pi$ induces the identity.
Every cohomology class has a cocycle representative and is the image
of that representative under $\pi$, so $\pi$ is onto.
The class of $e$ is indecomposable in cohomology. Otherwise $e$ would
differ from a sum of products of positive-degree cocycles by a
boundary, which has zero linear part. Extend $[e]$ to a homogeneous
basis of the indecomposables of $H(\mathcal P)$, choosing cocycles
representing its other members. Their linear parts together with $e$
are independent, since $\pi$ would send any decomposable linear
combination to a decomposable element of cohomology.
These cocycles thus extend to a coordinate system by a change of basis
followed by triangular substitutions. Let $W_{\mathrm c}$ be their
span. For each remaining coordinate subtract a polynomial in
$W_{\mathrm c}$ with the same image under $\pi$. Such a polynomial
exists by generation in positive degrees. The change is invertible
since it fixes $W_{\mathrm c}$, and the new coordinates span the
required $W_{\mathrm n}$.
\end{proof}

\par\vskip-\lastskip\Needspace*{6\baselineskip}
\begin{theorem}[Formal base]\label{thm:formal}
If $\mathcal P$ is formal and $e$ is a closed even minimal generator
of degree at least four, then $\HH(\mathcal P/(e))\le\HH(\mathcal P)$.
\end{theorem}
\begin{proof}
Apply Lemma~\ref{lem:formal-coordinates} and use
$A=H(\mathcal P)$ with zero differential in \eqref{eq:comparison}.
This is an optimal quotient since $\HH(\mathcal P)=\nil H(\mathcal P)$
by Lemma~\ref{lem:elementary}.
Choose a complement $W'_{\mathrm c}$ to $\Q e$ in $W_{\mathrm c}$
and let $H'$ be the image of $\Lambda W'_{\mathrm c}$ in $A$.
For $z\in W'_{\mathrm c}$ we have $Dz=\bar d z=0$, so
$\Theta z=0$ and $\chi(z)=\pi(z)$. For $w\in W_{\mathrm n}$ we have
$\chi(w)\in uA$. Since $u^2=0$, the image of $\chi$ has the form
$G=H'\oplus uL$ for a graded subspace $L\subseteq A$.

Boundaries of $C=A\otimes\Lambda u$ belong to $\eta A$.
A cycle in $G$ bounding in $C$ therefore lies in $H'$. It can be
written $\chi(a)$ with $a\in\Lambda W'_{\mathrm c}$, which is closed
in $M_X$. The quasi-isomorphism $\chi$ makes $a$ exact in $M_X$.
A primitive maps into $G$, proving injectivity of $H(G)\to H(C)$.
Surjectivity follows from the factorisation of $\chi$ through $G$.
Thus $M_X\sq G$ is a strict quotient, and $\nil G\le b$ by
Proposition~\ref{prop:comparison}.
\end{proof}

\Needspace*{7\baselineskip}
\subsection*{Coformal bases and the quadratic Gysin sequence}

Write $\mathcal P_1=(\Lambda W,D_1)$ for the quadratic model of the
base and $M_{X,1}$ for that of $X$. A quadratic differential increases
word length by one. Thus cohomology splits into the subspaces
$H^j_{[p]}$ represented by sums of words of length $p$ in degree
$j$. To compute this length in the total space, give each base letter
weight one and assign $u$ the weight $\lambda$ specified by
\[
 \begin{array}{c|cc}
 &\lambda&c\\ \hline
 \varepsilon\text{ with nonzero linear part, normalised to }e&0&e\\
 \varepsilon\text{ decomposable}&1&\varepsilon_2
 \end{array}
\]
Here $\varepsilon_2$ is the quadratic part, possibly zero. We have
$D_1\varepsilon_2=0$ in the second case by taking length three in
$D\varepsilon=0$. In the first case normalisation acts on the
quadratic differential only by its linear part, since inserting a
decomposable term into a quadratic expression gives length at least
three.

In both cases the differential of
$\mathcal T=(\mathcal P_1\otimes\Lambda u,d)$, with
$d|_{\mathcal P_1}=D_1$ and $du=c$, increases weight by one.
This weight on $H(\mathcal T)$ computes word length on
$H(M_{X,1})$. For $\lambda=1$ the two models coincide. For
$\lambda=0$ the projection onto $M_{X,1}=\mathcal P_1/(e)$ is a
weight-preserving quasi-isomorphism by regular elimination.
The choice of weight zero records the disappearance of $u$.

Writing $u$ on the left gives $d(v+uw)=D_1v+cw-uD_1w$. Projection
onto $w$ lowers weight by $\lambda$, so the exact sequence of the
subcomplex $\mathcal P_1\subseteq\mathcal T$ gives
\[
 H^j_{[p]}(\mathcal P_1)\longrightarrow H^j_{[p]}(M_{X,1})
 \xrightarrow{p_!} H^{j-t}_{[p-\lambda]}(\mathcal P_1)
 \xrightarrow{\cdot[c]} H^{j+1}_{[p+1]}(\mathcal P_1).
\]
Here negative weights give zero. Exactness holds in each weight
because the cocycle and boundary equations split by weight.

\begin{theorem}[Coformal base]\label{thm:coformal-base}
If $\mathcal P$ is coformal and the Euler cocycle has nonzero linear
part, then $\HH(X)\le b$.
\end{theorem}
\begin{proof}
Coformality and \eqref{eq:quadratic-length} give
$H_{[p]}(\mathcal P_1)=0$ for $p>b$. As $\lambda=0$, both base
groups adjacent to $H^j_{[p]}(M_{X,1})$ in the preceding sequence
vanish in that range. Corollary~\ref{lem:thin} applied to the full
differential of $M_X$ gives the desired strict quotient.
\end{proof}

\subsection*{Bases of homology nilpotency at most two}

When $b$ is small, one can instead use the direction of the map on
rational homotopy groups after cancellation. In the following argument
the relevant map is the projection $X\to B$.

\begin{theorem}\label{thm:small-base}
If $e$ is a closed even minimal generator of degree at least four
and $\HH(\mathcal P)=b\le2$, then
$\HH(\mathcal P/(e))\le b$.
In particular, for every fibration $F\to X\to B$ with $\HH(F)=1$
and $\HH(B)=b\le2$ one has $\HH(X)\le2b+1$.
\end{theorem}
\begin{proof}
The map of minimal algebras $\mathcal P\to\mathcal P/(e)$ is
surjective on indecomposables. Its realisation $X\to B$ is
injective on rational homotopy groups. The mapping theorem for
rational category \cite[Theorem~28.6, p.~375]{FHT} gives
\[
       \catz(X)\le\catz(B)\le\HH(B)=b .
\]
A rationally contractible space has homology nilpotency zero.
If $\catz(X)=1$, the retraction index is one, so
Theorem~\ref{absolute} gives $\HH(X)=1$.
If $\catz(X)=2$, Proposition~\ref{cat2} gives $\HH(X)=2$.
Thus $\HH(X)=\catz(X)$ in the entire range needed here.

For the last assertion, Proposition~\ref{prop:one-type} identifies
the fibre as a rational sphere or a wedge of rational spheres.
The case of an odd sphere with a linear Euler term was just proved.
For a decomposable term use Proposition~\ref{prop:decomp}.
An even sphere is covered by Theorem~\ref{thm:regular}, and a wedge
of at least two spheres by Corollary~\ref{cor:wedge}.
\end{proof}

\subsection*{Quadratic duality and exact values}\label{sec:pd}

A lower bound on the length of an orientation class now turns some of
our upper bounds into equalities. A connected finite-dimensional graded
algebra $H$ satisfies Poincaré duality of formal dimension $N$ if
$H^N=\Q\omega$ and multiplication gives nondegenerate pairings
$H^i\otimes H^{N-i}\to H^N$. We call $\omega$ an orientation.
The duality hypothesis below concerns an initial differential of
$\mathcal P$.

Write
\[
 D=D_s+D_{s+1}+\cdots,\qquad
 D_i(W)\subseteq\Lambda^{i+1}W,\qquad s\ge1,
\]
and put $\mathcal P_s=(\Lambda W,D_s)$. The component of $D^2$ of
length increase $2s$ gives $D_s^2=0$. Every cohomology class of
$\mathcal P_s$ splits by length, since $D_s$ raises word length
by exactly $s$. When $\mathcal P_s$ is elliptic, Lechuga and Murillo
prove $e_0(\mathcal P)=e_0(\mathcal P_s)$
\cite[Theorem~5, pp.~1588--1589]{LM}. The corresponding equality of
rational categories follows from \cite[Theorem~3, p.~750]{FHL}
and is stated in \cite[Theorem~1, p.~1586]{LM}.
We use the orientation argument under a finite-dimensional duality
hypothesis on cohomology alone.

\begin{lemma}[Initial duality]\label{lem:orientation}
Suppose that $H(\mathcal P_s)$ is a finite-dimensional Poincaré duality
algebra of formal dimension $N$, and that its orientation has
word length $n$. Then $H(\mathcal P)$ is a Poincaré duality algebra of the
same formal dimension, and
\[
 e_0(\mathcal P)=n.
\]
More precisely, an initial orientation representative
$w\in(\Lambda^nW)^N$ extends to an essential cycle
\[
 \Omega=w+\text{terms of word length greater than }n.
\]
\end{lemma}
\begin{proof}
The one-dimensional top cohomology is concentrated in one word length.
If a nonzero class has length $p$, some homogeneous component of its
dual partner has length $n-p$. Hence
\begin{equation}\label{eq:pd-word-support}
 H_{[p]}(\mathcal P_s)=0\qquad(p>n).
\end{equation}

Choose $w$ representing the orientation.
The first nonzero term of $Dw$, if there is one, is $D_s$\nobreakdash-closed
and has length greater than $n+s$.
Since $H^{N+1}(\mathcal P_s)=0$, that term has a primitive of degree $N$
and length greater than $n$. Subtract the primitive from the
current representative. The first nonzero length of its
differential increases. Word length is bounded in the fixed degree
$N+1$, so finitely many corrections give a cycle $\Omega$.

The word filtration is bounded in every cohomological degree.
With $E_0$ the associated graded and $d_s$ of filtration degree $s$, the first cohomology page after $d_s$ is $E_{s+1}=H(\mathcal P_s)$, whose components
in degrees $N-1$ and $N+1$ vanish. The first vanishing follows
from duality and $H^1(\mathcal P_s)=0$. The second follows from formal
dimension. No differential can hit or leave the orientation.
It therefore survives in filtration $n$, so $\Omega$ is essential.

We verify that duality is retained on every page.
Suppose a finite-dimensional page is a Poincaré duality algebra,
write $\delta$ for its degree-one differential, and let
$\operatorname{tr}$ send the orientation to $1$ and vanish in
other degrees. The degree-$(N-1)$ component is zero, so
$\operatorname{tr}\delta=0$.
For homogeneous $a,b$, the derivation rule gives
\[
 0=\operatorname{tr}\delta(ab)
  =\operatorname{tr}((\delta a)b)
   +(-1)^{|a|}\operatorname{tr}(a\,\delta b).
\]
Nondegeneracy of the pairing implies
$(\im\delta)^\perp=\ker\delta$, and therefore
$(\ker\delta)^\perp=\im\delta$.
The radical of the pairing on $\ker\delta$ is exactly
$\im\delta$, so it induces a nondegenerate pairing on
$\ker\delta/\im\delta$.
The orientation survives, and this proves the assertion for the
next page. Induction gives Poincaré duality on the limiting page.

The associated graded algebra of $H(\mathcal P)$ is consequently a
Poincaré duality algebra. A nonzero initial component of a class
pairs with a complementary initial component to give the
orientation. Lifting the latter component to $H(\mathcal P)$ gives a
nonzero product there, proving duality in the full cohomology.
Equation~\eqref{eq:pd-word-support} excludes nonzero cohomology
filtration above $n$, while $\Omega$ has filtration exactly $n$.
Thus $e_0(\mathcal P)=n$.
\end{proof}

The convergence argument uses only the bound on word length in a
fixed cohomological degree. It requires no finite-dimensionality
assumption on the full generator space $W$.
For comparison, the standard filtered-duality and elliptic-duality
results appear in
\cite[Lemma~38.1(iii), p.~512, and Proposition~38.3, pp.~512--513]{FHT}.
Halperin's original elliptic duality theorem is
\cite[Theorems~3 and~$3'$, p.~188]{Halperin}.

\begin{theorem}[Optimal strict quotient]\label{thm:pd-exact}
If $H(\mathcal P_1)$ is a finite-dimensional Poincaré duality algebra with
orientation of word length $n$, then
\begin{equation}\label{eq:pd-exact}
 \HH(\mathcal P)=e_0(\mathcal P)=\catz(\mathcal P)=n.
\end{equation}
A strict quotient of optimal length is
\[
 \mathcal P\sq \mathcal P/J_n,\qquad
 J_n=\mathcal C_n\oplus\Lambda^{\ge n+1}W,
\]
where $\mathcal C_n$ is a graded complement to the $D_1$-cycles
in $\Lambda^nW$.
\end{theorem}
\begin{proof}
Duality gives \eqref{eq:pd-word-support} with $s=1$.
Corollary~\ref{lem:thin} proves that $J_n$ is an acyclic ideal for the
whole differential, giving $\HH(\mathcal P)\le n$.
Lemma~\ref{lem:orientation} supplies an essential cycle in $(\mathcal P^+)^n$,
giving the reverse inequality by Lemma~\ref{lem:elementary}.
The other equalities follow from \eqref{eq:invariant-chain}.
\end{proof}

The equality $e_0=\catz$ for spaces with Poincaré duality cohomology
is due to Félix, Halperin and Lemaire
\cite[Theorem~3, p.~750]{FHL}. See also
\cite[Theorem~38.4, p.~513]{FHT}.
Here the acyclic ideal $J_n$ also realises the value of $\HH$.
The quadratic assumption is essential to this ideal construction. If $s>1$, a primitive of a word of length $n+1$ can have length
$n+1-s<n$. Transport of the orientation alone then does not prove
that $\mathcal C_n\oplus\Lambda^{\ge n+1}W$ is acyclic.

\subsection*{Duality in an odd extension}

The cohomology of an odd extension has two parts. Classes pulled back
from the base fill one of them. Integration along the fibre detects
the other. Their pairing will also identify the word length of the
orientation after cancellation.

\begin{lemma}[The algebraic Gysin pairing]\label{lem:gysin-pd}
Let $\mathcal R$ be a simply connected cdga whose cohomology satisfies
Poincaré duality of formal dimension $N$. For $u$ odd of degree
$t\ge3$ and $du=\varepsilon\in Z^{t+1}(\mathcal R)$, the cohomology
of $\mathcal R\otimes\Lambda u$ satisfies Poincaré duality of formal
dimension $N+t$. At the top, integration is an isomorphism
\[
 p_!:H^{N+t}(\mathcal R\otimes\Lambda u)
                \xrightarrow{\cong}H^N(\mathcal R).
\]
\end{lemma}
\ifreadingcopy\Needspace*{7\baselineskip}\fi
\begin{proof}
Write $u$ on the left and set $p_!(v+uw)=w$.
Then $d(v+uw)=dv+\varepsilon w-u\,dw$, so $p_!d=-dp_!$.
With $p^*$ the inclusion, the short exact sequence of complexes
\[
 0\longrightarrow\mathcal R\xrightarrow{p^*}
 \mathcal R\otimes\Lambda u
 \xrightarrow{s^tp_!}s^t\mathcal R\longrightarrow0
\]
has connecting homomorphism $s^t[w]\mapsto[\varepsilon w]$.
Writing $A=H(\mathcal R)$ and $c=[\varepsilon]$ gives the short exact
sequence of graded vector spaces
\[
 0\longrightarrow A/(c)
 \longrightarrow H(\mathcal R\otimes\Lambda u)
 \xrightarrow{s^tp_!}s^t\Ann_A(c)\longrightarrow0.
\]
It proves finite-dimensionality, vanishing above degree $N+t$ and the
top isomorphism, since $c A^N=0$.

For homogeneous $a\in A$ and a cohomology class $\beta$ in the
extension, moving $a$ past $u$ gives the projection formula
\[
            p_!(p^*(a)\beta)=(-1)^{t|a|}a\,p_!(\beta).
\]
For example, if $du=0$ and $|a|$ is odd, then $p_!(au)=-a$.

Compose integration with the top trace of $A$. A class $\alpha$ with
$p_!\alpha\ne0$ pairs nontrivially with the pullback of a dual class
of $p_!\alpha$ by this formula. Otherwise, if $\alpha\ne0$, exactness
gives $\alpha=p^*(a)$ with $a\notin cA$.
Under the trace pairing one has $\Ann_A(c)=(cA)^\perp$, since
$\operatorname{tr}(wcv)=0$ for every $v$ is equivalent to $wc=0$.
Finite-dimensional duality supplies $w\in\Ann_A(c)$ pairing
nontrivially with $a$. Lift $w$ to $\beta$ with $p_!\beta=w$.
The formula again gives a nonzero top product, proving duality.
\end{proof}

Compare \cite[Lemma~38.2(ii), p.~512]{FHT}.
If $\varepsilon=e$ is a free even coordinate, multiplication by $e$
is injective in the underlying graded algebra. Thus the extension
also computes the cohomology of $\mathcal R/(e)$ by regular elimination.

\begin{theorem}[Exact odd-sphere dichotomy]\label{thm:exact-dichotomy}
Suppose that the quadratic cohomology of $\mathcal P$ is a
finite-dimensional Poincaré duality algebra and put $b=\HH(\mathcal P)$.
For the odd-sphere fibration \eqref{eq:odd-extension} one has
\[
 \HH(X)=
 \begin{cases}
 b,&\varepsilon\text{ has nonzero linear part},\\
 b+1,&\varepsilon\text{ is decomposable}.
 \end{cases}
\]
In both cases the cohomology of the quadratic model of $X$ is
finite dimensional and satisfies Poincaré duality.
\end{theorem}
\begin{proof}
Let $N$ denote the formal dimension of $H(\mathcal P_1)$.
Its orientation has length $b$ by Theorem~\ref{thm:pd-exact}.
Apply Lemma~\ref{lem:gysin-pd} to the weighted extension
$\mathcal T$ introduced before Theorem~\ref{thm:coformal-base}.
Since $\mathcal T$ models $M_{X,1}$, its cohomology gives the
asserted duality in dimension $N+t$. In the weighted Gysin sequence
the base groups in degrees $N+t$ and $N+t+1$ vanish, leaving
\[
 p_!: H^{N+t}_{[p]}(M_{X,1})\xrightarrow{\cong}
                         H^N_{[p-\lambda]}(\mathcal P_1).
\]
Thus the orientation has length $b+\lambda$. Applying
Theorem~\ref{thm:pd-exact} to $M_X$ gives $\HH(X)=b+\lambda$, with
$\lambda=0$ for a linear term and $\lambda=1$ otherwise.
\end{proof}

\subsection*{Homogeneous pure elliptic bases}\label{sec:pure}

When a pure elliptic differential increases length by $k-1>1$,
the quadratic differential vanishes. In the presence of even
generators the quadratic cohomology is then infinite dimensional.
To produce an optimal strict quotient in this case, we select a
regular sequence among linear combinations of the relations. We
include $k=2$ in the calculation.

\begin{lemma}[A regular block of common-degree forms]\label{lem:regular-block}
Let $L$ be a space of homogeneous degree-$k$ polynomials in
$U=\Q[x_1,\dots,x_p]$, with $k\ge1$. If $(L)$ has finite colength,
then $L$ contains a regular sequence of length $p$.
\end{lemma}
\begin{proof}
Suppose we have chosen $j<p$ regular forms $g_1,\ldots,g_j$.
Write $T=U/(g_1,\ldots,g_j)$ and $\mathfrak n=(x_1,\ldots,x_p)$.
No nonzero element of $T$ is annihilated by $\mathfrak n$. Indeed,
the top homology of the Koszul complex on $x_1,\ldots,x_p$ over
$T$ is exactly this annihilator, up to a shift. It computes
$\operatorname{Tor}^U_p(\Q,T)$, since the Koszul complex over $U$ resolves $\Q$.
Computing the same group with the Koszul resolution of $T$ gives
zero, since that resolution has length $j<p$. Both resolutions are
exact by induction on the regular sequence. Each new Koszul generator
forms the cone of multiplication by a non-zero-divisor on the
previous degree-zero homology.

For clarity, the zero-divisors on $T$ lie in a finite union of prime
annihilators. In a Noetherian module a maximal annihilator of a
nonzero element is prime. Indeed, if $ab$ annihilates the element
and $b$ does not, then multiplication by $b$ gives a nonzero element
whose annihilator also contains $a$, proving the claim by maximality.
Thus every zero-divisor lies in such a prime.
Successively choosing
cyclic submodules with prime annihilator in the remaining quotients
gives a finite filtration of $T$ with factors $U/\mathfrak p_i$,
by the ascending chain condition. Any submodule $U/\mathfrak p$
for a prime annihilator meets a first stage of this filtration
nontrivially. That intersection injects into the corresponding
factor. A nonzero element of the intersection has annihilator both
$\mathfrak p$ and $\mathfrak p_i$, so $\mathfrak p=\mathfrak p_i$.

Since $U/(L)$ is finite dimensional and graded, $(L)$ contains a
power of $\mathfrak n$. A prime annihilator containing $L$ would
therefore equal $\mathfrak n$, contrary to the first paragraph.
The intersections of the prime annihilators with $L$ are thus proper
linear subspaces. Their finite union cannot exhaust $L$ over $\Q$.
Choose the next form outside this union. It has positive degree,
so the new quotient remains nonzero. Induction finishes the proof.
\end{proof}

\Needspace*{12\baselineskip}
\begin{theorem}[Homogeneous pure bases]\label{thm:pure}
Let
\[
 \mathcal P=\bigl(\Lambda(x_1,\ldots,x_p,y_1,\ldots,y_m),D\bigr),
 \qquad p\ge1,
\]
where all $x_i$ have the same even degree $\delta\ge2$, all
$y_j$ have degree $k\delta-1$, $k\ge2$, and
\[
 Dx_i=0,\qquad Dy_j=g_j(x_1,\ldots,x_p).
\]
Assume that the $g_j$ are homogeneous polynomials of ordinary
degree $k$ generating an ideal of finite colength.
Then $\mathcal P$ is elliptic and
\begin{equation}\label{eq:pure-base}
 \HH(\mathcal P)=e_0(\mathcal P)=\catz(\mathcal P)=m+(k-2)p.
\end{equation}
For a simply connected odd-sphere fibration over this base, an
Euler cocycle with nonzero linear part necessarily has degree
$\delta\ge4$, and then
\begin{equation}\label{eq:pure-total}
 \HH(X)=m+(k-2)(p-1)=\HH(\mathcal P)-k+2.
\end{equation}
For a decomposable Euler cocycle, $\HH(X)\le\HH(\mathcal P)+1$.
In particular, all these fibrations satisfy Conjecture~I.
\end{theorem}
\begin{proof}
\ifreadingcopy
  \begingroup
  \advance\abovedisplayskip by -1.1pt
  \advance\belowdisplayskip by -1.1pt
\fi
By Lemma~\ref{lem:regular-block}, choose $p$ regular linear
combinations of the $g_j$.
These forms are linearly independent. A form in the span of its
predecessors would vanish in their quotient and could not be regular.
Their coefficient vectors in $\Q^m$ are therefore independent, so $m\ge p$.
Complete these vectors to a basis of $\Q^m$.
The resulting invertible linear change of the equal-degree odd
generators makes the selected forms the differentials of actual
generators $u_1,\ldots,u_p$.
Write the remaining generators as $\xi_1,\ldots,\xi_{m-p}$.
Successive applications of Lemma~\ref{lem:regular-elimination} give
a surjective quasi-isomorphism
\[
 \mathcal P\sq C=R_0\otimes\Lambda(\xi_1,\ldots,\xi_{m-p}),\qquad
 R_0=\Q[x_1,\ldots,x_p]/(Du_1,\ldots,Du_p).
\]
The quotient retains the induced differentials of the $\xi_j$.
It is finite dimensional, so $\mathcal P$ is elliptic.

Grade the polynomial ring by ordinary polynomial degree.
For multiplication by a degree-$k$ regular form, the short exact
sequence multiplies the Hilbert series by $1-t^k$. Hence
\[
 \operatorname{Hilb}(R_0;t)
 =\frac{(1-t^k)^p}{(1-t)^p}
 =(1+t+\cdots+t^{k-1})^p.
\]
The largest polynomial word length is $L=p(k-1)$, and that
component is one dimensional. Thus the underlying algebra $C$
has nilpotence
\[
 \ell=L+(m-p)=m+(k-2)p,
\]
giving $\HH(\mathcal P)\le\ell$.
\ifreadingcopy\par\endgroup\fi

Choose a nonzero $v\in(R_0)_{[L]}$.
The element $v\xi_1\cdots\xi_{m-p}$ has word length $\ell$
and the largest possible cohomological degree
\[
 N=L\delta+(m-p)(k\delta-1).
\]
It is closed because $C^{N+1}=0$.
Also $C^{N-1}=0$. Using all odd generators would require a
polynomial cohomological degree one below a multiple of $\delta$,
while omitting any odd generator lowers the maximum by at least
$k\delta-1>1$. The top element is therefore essential.

Both differentials are homogeneous of word-length increase $k-1$,
and $\mathcal P\to C$ preserves word length. It induces an isomorphism
$H(\mathcal P)\cong H(C)$ respecting cohomological degree and representative
word length. The top class of $C$, in bidegree $(N,\ell)$,
therefore has an essential representative in $(\Lambda^\ell W)^N$
in $\mathcal P$, where $W$ is the span of its displayed generators.
This proves $e_0(\mathcal P)\ge\ell$. Equation~\eqref{eq:invariant-chain} gives
all equalities in \eqref{eq:pure-base}.
The formula $e_0(\mathcal P)=m+(k-2)p$ is the pure specialisation of
\cite[Proposition~3, p.~1588, and Theorem~6, p.~1589]{LM}.
Its equality with $\catz(\mathcal P)$ follows from
\cite[Theorem~3, p.~750]{FHL}, and the resulting category formula
is stated in \cite[Theorem~1, p.~1586]{LM}.
The additional conclusion here is
$\HH(\mathcal P)=e_0(\mathcal P)$, realised by the displayed strict quotient.

An Euler cocycle with nonzero linear part has even degree, so that
part is a nonzero linear combination of the $x_i$.
Its degree is $\delta$, and there are no decomposable elements in
that degree. The entire Euler cocycle is therefore this linear
combination. In the simply connected odd-sphere case its degree is
at least four, so $\delta\ge4$.
Make the linear combination $x_1$ and cancel it with the relative
odd generator.
The minimal model of $X$ has $p-1$ even and $m$ odd generators.
Its specialised relations still have finite colength, since
\[
 \Q[x_2,\ldots,x_p]/
       \bigl(g_1(0,x_2,\ldots,x_p),\ldots,g_m(0,x_2,\ldots,x_p)\bigr)
 \cong \Q[x_1,\ldots,x_p]/(g_1,\ldots,g_m,x_1).
\]
For $p>1$, the preceding argument applies with $p-1$ even
generators. For $p=1$, every specialised relation is zero, and
the minimal model of $X$ is exterior on $m$ closed odd
generators, with homology nilpotency $m$.
Both cases give \eqref{eq:pure-total}.
The decomposable case follows from Proposition~\ref{prop:decomp}.
When $\delta=2$, every simply connected odd-sphere extension
falls into this latter case.
\end{proof}

\subsection*{Sphere fibrations attaining \textup{(II)} with an unbounded gap}
\label{sec:spheregap}

We now use $V_{q,K}$ as a factor of the base. The upper estimate for a decomposable Euler cocycle is attained even when homology nilpotency exceeds rational category by an arbitrarily large amount.

\begin{theorem}\label{largegap}
Let $V=V_{q,K}$ be as in Theorem~\ref{gapabsolute}, let $\nu=\HH(V)$ and let $g_V$ be the largest degree of a minimal generator of $V$. For every odd $s>(\nu+2)g_V$ there is a rational fibration
\[
 S^{2s-1}_{\Q}\longrightarrow X\longrightarrow
 B=V\times S^s_{\Q}\times S^s_{\Q}
\]
with nonzero Euler class and injective fibre inclusion on rational homotopy. Its invariants are given by the table below.
\begin{intexttable}
\begin{tabular}{@{}lccc@{}}
\toprule
Space & $\catz$ & $\HH$ & $\HH-\catz$\\
\midrule
$B$ & $3q$ & $\nu+2$ & $\nu-(3q-2)$\\
$X$ & $3q+1$ & $\nu+3$ & $\nu-(3q-2)$\\
\bottomrule
\end{tabular}
\end{intexttable}
\noindent In particular $\HH(X)=\HH(B)+1$ and $\HH(X)-\catz(X)\ge q-4$.
\end{theorem}
\begin{proof}
Write $M=M_V$ and consider the inclusion $M\otimes A_2\to M\otimes A_3$, where
\[
 A_2=(\Lambda(\xi_s,\zeta_s),0),\qquad
 A_3=(A_2\otimes\Lambda(u_{2s-1}),d),\qquad du=\xi\zeta .
\]
Subscripts on generators indicate degrees. The class $[\xi\zeta]$ is nonzero in the base by the Künneth formula. Its representative is decomposable, so the inclusion of the fibre is injective on rational homotopy. The fibre generator cannot lift in cohomology. A lift in degree $2s-1$ would have the form $u+v$ with $v$ in the base, forcing $dv=-\xi\zeta$.

Set $\omega_2=\xi\zeta$ and $\omega_3=\xi\zeta u$. In $A_3$ the only basis word with nonzero differential is $u$. Thus for $k=2,3$ the top word $\omega_k$ represents a nonzero class of length $k$, while all words of length greater than $k$ vanish. Hence $e_0(A_k)=\catz(A_k)=\HH(A_k)=k$. Additivity of rational category \cite{FHL} and Theorem~\ref{gapabsolute} give the first numerical column. Tensoring a strict quotient of $M$ of length $\nu$ with $A_2$ yields $\HH(B)\le\nu+2$. Proposition~\ref{prop:decomp} then gives $\HH(X)\le\HH(B)+1\le\nu+3$.

It suffices to prove $\HH(X)\ge\nu+3$, since this forces equality at both steps. Suppose an acyclic differential ideal $J$ of $M\otimes A_3$ contains every word of length at least $\nu+3$. Projection onto $M\omega_3$ along the other exterior words commutes with the differential, since no differential in $A_3$ has a component along $\omega_3$. We claim that the projection preserves $J$.

Below degree $|\omega_3|$ the projection vanishes. In a homogeneous element of $J$ of degree at least $|\omega_3|$, any other exterior word has degree at most $|\omega_3|-s$. Its coefficient in $M$ has degree at least $s>(\nu+2)g_V$. Each monomial of the coefficient must therefore have at least $\nu+3$ factors. All these terms already belong to $J$, so subtracting them leaves an element of $J\cap M\omega_3$.

This intersection is an acyclic direct summand of $J$ as a complex. Removing the factor $\omega_3$ identifies it, up to degree shift, with the differential ideal
\[
                     \{v\in M:v\omega_3\in J\}
\]
of $M$. The ideal contains $(M^+)^\nu$, contradicting $\HH(M)=\nu$. This proves the two equalities. The gap follows from $\nu\ge4q-6$. The sphere fibre has homology nilpotency and retraction index one, so the equality for the total space attains \textup{(II)}.
\end{proof}

For $q=8$ and $K\ge640$ one has $26\le\nu\le28$. Every odd $s>30g_V$ therefore gives
\[
                \catz(X)=25,\qquad 29\le\HH(X)\le31 .
\]
Degree separation makes the coefficient of the top exterior word accessible inside the ideal itself. This is why the gap can be carried from $V$ to $X$ without assuming additivity of homology nilpotency.

\section{An increase from eleven to twelve}\label{increase}

Cancelling an Euler generator can raise homology nilpotency even
when rational category stays fixed. We exhibit this phenomenon by
comparing two products of the same space with spheres. On the base,
we detect the orientation by a functional that combines different
powers of the even sphere generator. In the total
space, a single cycle of length twelve has no primitive compatible
with an ideal of the required kind.

Fix an even integer $q\ge4$. Let $Y_q$ be the simply connected rational
space with minimal Sullivan model $N_q$ on $x,z,a,b_0,b_1,b_2,b_3$,
where
\begin{align*}
 |x|&=q,\quad |z|=3q,\quad |a|=q+1,\quad |b_i|=(6+i)q-1,\\
 dx&=da=0,\quad dz=ax^2,\quad db_0=x^6,\\
 db_i&=x^{6-2i}z^i+iab_{i-1}\qquad(1\le i\le3).
\end{align*}
The differential of $x^{6-2i}z^i$ is
$i ax^{8-2i}z^{i-1}$, which cancels $-ia\,db_{i-1}$ since $a^2=0$.
Write $\varepsilon$ for the Euler generator. The base and total space have respective models
\[
 \begin{aligned}
 P_q&=N_q\otimes\Lambda(\varepsilon_q,v_{2q-1}),& d\varepsilon&=0,\quad dv=\varepsilon^2,\\
 M_q&=P_q/(\varepsilon)=N_q\otimes\Lambda(s_{2q-1}),& ds&=0 .
 \end{aligned}
\]
In the relative model $P_q\to P_q\otimes\Lambda(u_{q-1})$ with
$du=\varepsilon$, the element $v-u\varepsilon$ is closed. Cancelling $(u,\varepsilon)$ sends it
to $s$. Everything here takes place after rationalisation. We require no integral Hopf fibration in these dimensions. The resulting fibration is
\begin{equation}\label{eq:increase-fibration}
 S^{q-1}\longrightarrow Y_q\times S^{2q-1}
          \longrightarrow Y_q\times S^q .
\end{equation}

\begin{theorem}\label{increaseTh}
For every even $q\ge4$, the spaces in \eqref{eq:increase-fibration}
are rationally elliptic and
\[
 \HH(Y_q\times S^q)=\HH(Y_q)=11,\qquad
 \HH(Y_q\times S^{2q-1})=12 .
\]
In terms of the models, $\HH(P_q)=\HH(N_q)=11$ and $\HH(M_q)=12$.
\end{theorem}

The construction regrades the sphere product in \cite{Product}.
A change of degrees may change the possible homogeneous ideals and
primitives. We therefore construct the ideal in the new grading and
determine all primitives in the degree needed for the obstruction.

\subsection*{A finite model and its orientation}

In $N_q$ eliminate $(b_0,x^6)$ and then $(b_3,z^3+3ab_2)$ by
Lemma~\ref{lem:regular-elimination}. The first relation is regular,
and the second is monic in $z$ after the first elimination. The
resulting quotient $\bar N_q$ has basis
\[
 x^iz^j a^h b_1^k b_2^l,\qquad
 0\le i<6,\quad 0\le j<3,\quad h,k,l\in\{0,1\}.
\]
There are $6\cdot3\cdot 8=144$ basis words. In a nonzero product the reduction $z^3=-3ab_2$ can occur at most
once. Without this reduction the original length is at most
$5+2+3=10$. With it the original word contains neither $a$ nor $b_2$,
so its length is at most $5+5+1=11$. Hence
\begin{equation}\label{eq:increase-upper}
 \HH(N_q)\le11,\qquad \HH(M_q)\le\HH(N_q)+1\le12
\end{equation}
by Lemma~\ref{lem:elementary}. We also have a regular quotient
$P_q\sq \bar P_q=\bar N_q\otimes\Q[\varepsilon]/(\varepsilon^2)$ by eliminating $(v,\varepsilon^2)$.
This quotient has dimension $288$. The finite models prove ellipticity.

The unique basis word of highest degree in $\bar N_q$ is
$T_3=ax^5z^2b_1b_2$ of degree $27q-1$. Omitting any generator in
this word lowers the degree by at least $q$. It follows that $T_3$ represents a nonzero cohomology class. The coefficient of $T_3$ defines
a perfect multiplication pairing on $\bar N_q$. Indeed, each basis word
pairs with the word of complementary exponents up to the exterior
sign. If a product requires a reduction of $z^3$, its final
$z$-exponent is at most one, so it contributes nothing to this
pairing. The coefficient functional kills boundaries. By the
Leibniz rule, the orthogonal complement of $\im d$ is $\ker d$.
Finite dimensionality then gives $(\ker d)^\perp=\im d$, proving
Poincaré duality on $H(\bar N_q)$. Tensoring the pairing with the
coefficient pairing of $\varepsilon$ gives duality on $H(\bar P_q)$, hence on
$H(P_q)$.

For the calculations in the free algebra, write
\[
 \begin{gathered}
 T_1=axz^4b_0b_1,\qquad T_2=ax^3z^3b_0b_2,\qquad
 T_3=ax^5z^2b_1b_2,\\
 T_4=ax^5z^2b_0b_3,\qquad T_5=x^3z^6b_0,\\
 Z_1=x^5z^5b_1,\qquad Z_2=x^7z^4b_2,\qquad Z_3=x^9z^3b_3,\\
 Z_4=ax^7zb_1b_3,\qquad Z_5=ax^9b_2b_3 .
 \end{gathered}
\]
The orientation of $\bar N_q$ lifts to the cycle
\[
 \omega=T_3-T_2+T_1=axz^2(x^2b_1-zb_0)(x^2b_2-zb_1).
\]
To check that this is a lift, put $B_1=x^2b_1-zb_0$ and $B_2=x^2b_2-zb_1$. The polynomial terms cancel in both differentials. The remaining terms give $dB_1=0$ and $dB_2=aB_1$. As $dz$ also has a factor $a$, the product $axz^2 B_1 B_2$ is closed. The elimination of $b_0,b_3$ sends it to $T_3$.

The terms $T_1$ and $T_2$ have lengths eight and nine, respectively. They disappear simultaneously after a boundary correction. In fact, keeping $a$ on the left in each exterior monomial gives
\[
\begin{aligned}
 d(xz^4b_0b_2)&=4T_2+Z_2-T_5+2T_1,\\
 d(x^3z^3b_1b_2)&=3T_3+Z_2+T_2-Z_1.
\end{aligned}
\]
The sign of $2T_1$ in the first line comes from moving $a$ past $b_0$. The coefficients of $T_1$ and $T_2$ now prescribe the linear combination
\[
 \omega+d\bigl(-\tfrac12 xz^4b_0b_2+3x^3z^3b_1b_2\bigr)
    =10T_3+\tfrac52 Z_2+\tfrac12 T_5-3Z_1 .
\]
The right side has order ten. Multiplication by $\varepsilon$ thus gives a
representative of order eleven for the orientation $[\omega \varepsilon]$ of
$P_q$, proving $e_0(P_q)\ge11$.

\subsection*{A quotient that mixes sphere powers}

The word $Z_1\varepsilon$ of length twelve maps to $3T_3\varepsilon$ in $\bar P_q$. We first
change the functional that reads the orientation so that it vanishes
on long words. Its kernel need not be an ideal. We shall impose
vanishing on all multiples and add a condition on polynomial terms
and their primitives.

Write $\mathcal{B}=\Q[x,z,\varepsilon]$, $\m=(x,z,\varepsilon)$, $c_i=b_i$ for $0\le i\le3$ and
$c_4=v$. Let $\mathcal{K}=\mathcal{B}\otimes\Lambda(c_0,\ldots,c_4)$ and let $\mathcal{K}_j$
denote the part with $j$ exterior letters. The Koszul differential
$\partial$ vanishes on $\mathcal{B}$ and satisfies
\[
 (\partial c_0,\ldots,\partial c_4)
      =(x^6,x^4z,x^2z^2,z^3,\varepsilon^2)=(f_0,\ldots,f_4).
\]
Put $\mathfrak{b}=\partial \mathcal{K}_1=(f_0,\ldots,f_4)$. In $P_q=\mathcal{K}\oplus a\mathcal{K}$ one has
\begin{equation}\label{eq:inc-split}
 d(y+aw)=\partial y+a(\theta y-\partial w).
\end{equation}
Here $\theta$ is the even derivation sending $z$ to $x^2$ and
$b_i$ to $ib_{i-1}$ for $1\le i\le3$, zero on all other generators.
It commutes with $\partial$ and preserves each $\mathcal{K}_j$ and every
power of $\m$ in $\mathcal{B}$.

Use $[w]^\vee$ to extract the coefficient of the word $w$, with the
odd letters ordered as $a,c_0,\ldots,c_4$. For an increasing list
$D$ of indices write $E^D_{ijk}=[x^iz^j\varepsilon^kc_D]^\vee$ and
$X_{ijk}=[x^iz^j\varepsilon^k]^\vee$. Thus the three digits refer to the
exponents of $x,z,\varepsilon$ in that order. Put
\[
 \eta=3E^0_{551}-E^2_{740}-E^1_{253},\qquad
 \xi(y+aw)=-3X_{770}(y)-\eta(w).
\]
The pullback of the top coefficient from $\bar P_q$ and its modification
are
\[
 \rho_0=[T_3\varepsilon]^\vee+3[Z_1\varepsilon]^\vee,\qquad
 \rho=\rho_0+\xi\circ d .
\]
The sign of the coefficient $3$ comes from $z^3=-3ab_2$ and
$b_1a=-ab_1$. Since $\rho_0$ kills boundaries and takes value one
on $\omega \varepsilon$, so does $\rho$.
This is the choice $\alpha=\beta=1$ of
\cite[(5.9)--(5.11), p.~12]{Product}, with $\varepsilon$ the even sphere generator.
We prove directly that it gives the required quotient in every
grading considered here.

Write $\rho(y+aw)=\Phi(y)+\Psi(w)$. By \eqref{eq:inc-split},
\begin{equation}\label{eq:inc-psi}
 \Phi=3E^1_{551}-3X_{770}\circ\partial-\eta\circ\theta,
 \qquad \Psi=\Psi_0+\eta\circ\partial,\qquad \Psi_0=E^{12}_{521}.
\end{equation}
For example, the contribution of $\theta b_1=b_0$ cancels
$3E^1_{551}$, and that of $\theta b_3=3b_2$ cancels
$-3E^3_{740}$ from the polynomial term. Expanding gives
\begin{align*}
 \Phi={}&-3E^0_{170}-18E^0_{361}+6E^1_{063}-3E^1_{360}
                      +2E^2_{253}+2E^2_{550},\\
 \Psi={}&-3E^{01}_{141}-E^{02}_{140}-3E^{02}_{331}-3E^{03}_{521}
               +E^{12}_{033}-E^{12}_{330}\\
       &\quad+E^{12}_{521}+E^{13}_{223}+E^{14}_{251}+E^{23}_{710}.
\end{align*}
Give $x,\varepsilon$ bidegree $(1,0)$, $z$ bidegree $(3,0)$, $a$ bidegree
$(1,1)$, $b_i$ bidegree $(6+i,-1)$ and $v$ bidegree $(2,-1)$.
A word of bidegree $(\sigma,\kappa)$ has degree $\sigma q+\kappa$ and $d$ has bidegree
$(0,1)$. The functional $\rho$ is supported in bidegree $(28,-1)$
on words of length at most eleven.

\subsection*{Why the orientation alone is insufficient}

For the functional $\rho$ the ideal $R_\rho$ of
Section~\ref{sec:gapfamily} is
\[
 \mathfrak r=\{t\in P_q:\rho(tP_q)=0\}.
\]
This is a differential ideal because $\rho d=0$. It already contains all words of length twelve. There is, however, an extra cohomology class in $P_q/\mathfrak r$. Consider
\[
 \beta=\varepsilon b_0,\qquad \gamma=axz^4b_1,\qquad
 d\beta=x^6\varepsilon,\qquad d\gamma=-ax^5z^5 .
\]
Neither monomial in $d\beta$ and $d\gamma$ divides a word in the support of $\rho$, so both elements become cycles. But $\rho(\gamma\beta)=3$, by the $01$ term of $\Psi$ and the sign from interchanging $b_1,b_0$. This excludes a primitive for $\beta$ in the quotient, since $\rho$ descends and kills boundaries.

In contrast, $H^{7q-1}(P_q)=0$. By Künneth we only need degrees $6q-1$ and $7q-1$ in $N_q$. In this range an odd monomial contains just one odd letter, and terms with $a$ alone have degree $1$ modulo $q$. The only candidates are $b_0$ in the first degree and $xb_0,b_1$ in the second. Their differentials are linearly independent in each degree.

To keep $d\beta$ nonzero we impose an additional condition on the polynomials that we discard, and then on the elements whose differentials are polynomials. Define an exterior-graded subspace $\mathcal{W}\subset \mathcal{K}$ by
\[
 \mathcal{W}_0=\m^{11},\qquad \mathcal{W}_1=\{w\in \mathcal{K}_1:\partial w\in\m^{11}\},
 \qquad \mathcal{W}_j=\mathcal{K}_j\quad(j\ge2).
\]
It is an ideal since $\m^{11}\mathcal{K}_1\subset \mathcal{W}_1$. It is stable under
$\partial$ by $\partial^2=0$ and under $\theta$ by commutation.
Hence $\mathcal{W}\oplus a\mathcal{W}$ is a differential ideal of $P_q$. Set
\begin{equation}\label{eq:inc-J}
 J=\{t\in \mathcal{W}\oplus a\mathcal{W}:\rho(tp)=0\text{ for every }p\in P_q\}.
\end{equation}
Equivalently $J=\mathfrak r\cap(\mathcal{W}\oplus a\mathcal{W})$, so $J$ is a differential ideal. We now have $x^6\varepsilon\notin J$, since its polynomial length is seven.
It is homogeneous in the bidegree. It contains $(P_q^+)^{12}$.
Indeed, removing a possible $a$ from a word of length at least
twelve leaves length at least eleven. If one exterior letter $c_i$
remains, applying $\partial$ replaces it by at least two polynomial
factors. All multiples of the original word vanish under $\rho$.

\subsection*{Primitives for the polynomial annihilator}

The key to acyclicity is the freedom to adjust a primitive by a
Koszul cycle. We need two pairings defined by $\Psi$, one on
homology and one on the underlying vector spaces.

First, $\Psi$ and $\Psi_0$ induce the same pairing on Koszul homology
by \eqref{eq:inc-psi}. Eliminating the three regular pairs $(b_0,x^6)$, $(b_3,z^3)$ and $(v,\varepsilon^2)$
identifies this homology with that of
\[
 \mathcal{B}/(x^6,z^3,\varepsilon^2)\otimes\Lambda(b_1,b_2)
\]
with the induced differential. The coefficient of $x^5z^2\varepsilon b_1b_2$
pulls back to $\Psi_0$. It kills boundaries and pairs complementary
monomials perfectly. The orthogonality argument used for $\bar N_q$
therefore gives perfect pairings
\begin{equation}\label{eq:inc-duality}
 H_j(\mathcal{K},\partial)\otimes H_{2-j}(\mathcal{K},\partial)
      \longrightarrow\Q,\qquad ([t],[w])\longmapsto\Psi(tw),
\end{equation}
where the subscript counts exterior letters. In particular
$H_0(\mathcal{K},\partial)=\mathcal{B}/\mathfrak{b}$ and $H_j(\mathcal{K},\partial)=0$ for $j>2$.

For the second pairing let
\[
 \mathfrak{a}=\{h\in \mathcal{B}:\Psi(h\mathcal{K}_2)=0\}.
\]
For every $r\in \mathcal{K}_2$ the functional $p\mapsto\Psi(rp)$ on $\mathcal{B}$
vanishes on $\mathfrak{a}$. Conversely, every functional vanishing on $\mathfrak{a}$ has
this form. In fact $\m^9\subset \mathfrak{a}$ by the lengths in $\Psi$, and
the image of $\mathcal{K}_2$ in $(\mathcal{B}/\mathfrak{a})^\vee$ separates points by definition
of $\mathfrak{a}$. This proves surjectivity by finite dimensionality.

We describe $\mathfrak{a}$ explicitly. A polynomial monomial lies outside $\mathfrak{a}$
precisely when it divides one of
\begin{equation}\label{eq:inc-box}
 x^7z,\quad x^5z^2\varepsilon,\quad x^3z^3\varepsilon,\quad
 x^2z^5\varepsilon,\quad x^2z^2\varepsilon^3,\quad z^3\varepsilon^3.
\end{equation}
The distinct divisors of these monomials are independent modulo $\mathfrak{a}$. To see this,
consider the functionals $p\mapsto\Psi(pc_ic_j)$.
The pairs $23,03,14,13$ individually give nonzero multiples of
$X_{710},X_{521},X_{251},X_{223}$. Multiplying the argument by
a monomial gives the coefficient of any divisor. The pair $02$
then gives $X_{331}$ since $X_{140}$ is already available. The
pair $12$ gives $X_{033}$ since $X_{330}$ and $X_{521}$ are now
available. The expansion of $\Psi$ contains no other exponents
outside the divisors in \eqref{eq:inc-box}.

Reading off the first excluded powers of $x$ for each exponent of
$z$ gives
\begin{equation}\label{eq:inc-ann}
 \mathfrak{a}=(x^8,x^6z^2,x^4z^3,x^3z^4,z^6,
      x^6\varepsilon,x^3\varepsilon^2,xz^3\varepsilon^2,z^4\varepsilon^2,\varepsilon^4).
\end{equation}
In increasing $z$-order the largest allowed $x$-exponents are $(7,7,5,3,2,2)$ and $(5,5,5,3,2,2)$ for $\varepsilon$-exponents zero and one, and $(2,2,2,0)$ for two and three.

\begin{lemma}\label{lem:inc-lifts}
For every $h\in \mathfrak{a}$ there is $u_h\in \mathcal{K}_1$ such that
\[
 \partial u_h=h,\qquad \Psi(wu_h)=0\quad\text{for all }w\in \mathcal{W}_1 .
\]
\end{lemma}

\begin{proof}
Each generator in \eqref{eq:inc-ann} is divisible by some $f_i$,
so $\mathfrak a\subseteq\mathfrak b$. Choose $u\in\mathcal K_1$
with $\partial u=h$. Every such $u$ has coefficients in $\m$.
Indeed, the $f_i$ are pairwise incomparable under divisibility,
so the constant coefficient of $c_i$ in $u$ is the coefficient of
$f_i$ in $h$. This vanishes by the divisor description
\eqref{eq:inc-box}.

First test $u$ against cycles. For $r\in\mathcal K_2$,
\[
 0=\Psi(\partial(ru))=\Psi((\partial r)u)+\Psi(rh)
                      =\Psi((\partial r)u),
\]
where the last equality uses $h\in\mathfrak a$. Thus
$w\mapsto\Psi(wu)$ on cycles descends to $H_1(\mathcal K,\partial)$.
By the perfect pairing \eqref{eq:inc-duality} we can subtract from
$u$ a cycle representing this functional in the second variable.
Keep the notation $u$ for the corrected primitive. It now pairs to
zero with every cycle.

It remains to test one lift $w$ of each monomial
$p=x^iz^j\varepsilon^k$ in $\m^{11}$, since any two lifts differ by
a cycle. Choose $w=(p/f_l)c_l$ by taking $l=4$ if $k\ge2$, $l=3$
if $k\le1$ and $j\ge3$, and $l=0$ otherwise. In the last case
$i\ge8$. By \eqref{eq:inc-psi},
\begin{equation}\label{eq:inc-adjust}
 \Psi(wu)=\eta((\partial w)u)+\Psi_0(wu)-\eta(hw).
\end{equation}
The first term vanishes because the polynomial coefficients of $pu$
have length at least twelve, whereas $\eta$ uses lengths at most
eleven. The second vanishes because $\Psi_0$ requires the pair
$b_1b_2$ and $w$ uses neither letter.

Only $l=0$ can contribute to the last term. In that case $\eta(hw)$
is three times the coefficient in $h$ of
$x^{11-i}z^{5-j}\varepsilon^{1-k}$, interpreted as zero for a
negative exponent. If $i>11$ the coefficient is therefore zero.
Otherwise $0\le 11-i\le j+k$, so the monomial divides
$x^2z^5\varepsilon$ if $j\le1$ and $x^3z^3\varepsilon$ if $j=2$.
Both occur in \eqref{eq:inc-box}, so the coefficient is zero.
Thus $u_h=u$ satisfies all the required tests.
\end{proof}

\subsection*{Taking primitives inside the ideal}

\begin{lemma}\label{lem:mix-ideal}
The differential ideal $J$ of \eqref{eq:inc-J} is acyclic.
\end{lemma}
\begin{proof}
We first work with $\partial$ alone. Set
\[
 J_0=\{t\in \mathcal{W}:\Psi(t\mathcal{K})=0\}.
\]
Since $\Psi\partial=0$, this is a differential ideal in $\mathcal{K}$.
It splits by exterior degree, as $\Psi$ is supported on $\mathcal{K}_2$.
We prove that every $\partial$-cycle in $J_0$ has a primitive there.

In exterior degree at least two, a cycle in $J_0$ represents zero
in $H(\mathcal{K},\partial)$ by \eqref{eq:inc-duality} and the vanishing above
degree two. Every primitive of exterior degree at least three lies
in $J_0$.

In exterior degree one, duality again gives $t=\partial u$ with
$u\in \mathcal{K}_2$. For every $w\in \mathcal{K}_1$ we have
\[
 0=\Psi(\partial(uw))=\Psi(tw)+\Psi(u\,\partial w)=\Psi(u\,\partial w).
\]
Thus $p\mapsto\Psi(up)$ factors through $\mathcal{B}/\mathfrak{b}$. By the perfect
pairing of $H_2(\mathcal{K},\partial)$ with $\mathcal{B}/\mathfrak{b}$ we can choose a cycle
$z'\in \mathcal{K}_2$ giving the same functional. Now $u-z'$ is a primitive
in $J_0$.

In exterior degree zero let $t\in\m^{11}$. As $t\in \mathfrak{a}$,
Lemma~\ref{lem:inc-lifts} gives $u\in \mathcal{K}_1$ with $\partial u=t$
and $\Psi(wu)=0$ for $w\in \mathcal{W}_1$. Since $\partial u=t$ belongs to $\m^{11}$, we have $u\in \mathcal{W}_1$.
Since $\ker(\partial|_{\mathcal{K}_1})\subset \mathcal{W}_1$, the formula
$\lambda(\partial w)=\Psi(wu)$ for $w\in\mathcal{K}_1$ defines a functional on $\mathfrak{b}$.
Lemma~\ref{lem:inc-lifts} gives $\mathfrak{a}\subset \mathfrak{b}$ and shows that
$\lambda$ vanishes on $\mathfrak{a}$. Indeed, for $h\in \mathfrak{a}$ we have
$\lambda(h)=\Psi(u_hu)=-\Psi(uu_h)=0$.
Extend $\lambda$ from $\mathfrak{b}/\mathfrak{a}$ to $\mathcal{B}/\mathfrak{a}$ and choose $r\in \mathcal{K}_2$ with
$\lambda(p)=\Psi(rp)$ on $\mathcal{B}$, using the second pairing above.
For every $w\in \mathcal{K}_1$,
\[
 \Psi(w\,\partial r)=\Psi((\partial w)r)
             =\lambda(\partial w)=\Psi(wu),
\]
where the first equality follows from $\Psi(\partial(wr))=0$.
Consequently $u-\partial r$ belongs to $J_0$ and has differential
$t$. This proves acyclicity of $J_0$.

We now restore the term $a\theta$ of the differential. For homogeneous $t+ar\in \mathcal{W}\oplus a\mathcal{W}$ and $w\in \mathcal{K}$ the two families of tests in \eqref{eq:inc-J} take the form
\begin{align*}
 \rho((t+ar)aw)&=(-1)^{|t|}\Psi(tw),\\
 \rho((t+ar)w)&=\Phi(tw)+\Psi(rw).
\end{align*}
The first family forces $t\in J_0$. For $t=0$ the second says precisely $r\in J_0$. Thus reduction modulo $a$ maps $J$ into $J_0$, with kernel $aJ_0$ and $d(ar)=-a\partial r$. For surjectivity we must solve the second family for $r$. Recall that the largest polynomial lengths in $\Phi,\Psi,\eta$ are $10,8,11$, respectively.

For $t\in J_0$ in exterior degree at least two, $\Phi(t\mathcal{K})=0$
by exterior degree. For $t\in J_0$ of exterior degree zero this
holds by polynomial length. In both cases $t$ itself belongs to $J$.
For $t\in J_0\cap \mathcal{K}_1$ we seek $r\in \mathcal{K}_2$ with
$\Psi(rp)=-\Phi(tp)$ for all $p\in \mathcal{B}$. Such an $r$ exists once
$\Phi(t\mathfrak{a})=0$. For $h\in \mathfrak{a}$ use the primitive $u_h$ again. Since
$\rho d=0$, equation~\eqref{eq:inc-split} gives
\[
 0=\rho(d(tu_h))=\Phi((\partial t)u_h)-\Phi(th)
       +\Psi((\theta t)u_h)+\Psi(t\,\theta u_h).
\]
The first term vanishes by $\partial t\in\m^{11}$, the third by
$\theta t\in \mathcal{W}_1$ and Lemma~\ref{lem:inc-lifts}, and the fourth by
$t\in J_0$. Hence $\Phi(th)=0$ as required. Choose the resulting $r\in \mathcal{K}_2=\mathcal{W}_2$. If $w\in \mathcal{K}_j$ with $j>0$, the exterior degrees of $tw$ and $rw$ are $1+j$ and $2+j$, while $\Phi$ and $\Psi$ are supported in degrees one and two. The second family therefore needs only $w\in \mathcal{K}_0=\mathcal{B}$, where the choice of $r$ gives zero. The first vanishes for all $w$ since $t\in J_0$. Thus $t+ar\in J$. We may take the required bidegree component throughout. The exact sequence
\[
 0\longrightarrow aJ_0\longrightarrow J\longrightarrow J_0\longrightarrow0
\]
has acyclic ends. This proves the lemma.
\end{proof}

\Needspace*{5\baselineskip}
\begin{remark}[Dimensions of the quotient and its cohomology]\label{rem:inc-dim}
We have $\dim(P_q/J)=1464$ and $\dim H(P_q/J)=80$. Both dimensions follow from the preceding proof and a calculation in two variables.

First consider $\mathcal{K}/J_0$ with differential $\partial$. Its only exterior degrees are $0,1,2$. The dimensions in degrees zero and two are
\[
 \dim(\mathcal{B}/\m^{11})=\binom{13}{3}=286,\qquad
 \dim(\mathcal{B}/\mathfrak{a})=32+28+10+10=80 .
\]
The second dimension follows from the pairing on $\mathcal{K}_2$ and the exponent bounds following \eqref{eq:inc-ann}. The Euler characteristic of $\mathcal{K}/J_0$ in exterior degree is zero. Indeed, its homology is that of $\mathcal{K}$ by acyclicity of $J_0$, and the finite model for \eqref{eq:inc-duality} has exterior factor $\Lambda(b_1,b_2)$. Hence degree one contributes $366$. The last short exact sequence of Lemma~\ref{lem:mix-ideal} identifies the kernel of $P_q/J\to\mathcal{K}/J_0$ with $a(\mathcal{K}/J_0)$. Thus $\dim(P_q/J)=2(286+366+80)=1464$.

For the cohomology, the connecting homomorphism of $a\mathcal{K}\to P_q\to \mathcal{K}$ is induced by $\theta$ after removing $a$, by \eqref{eq:inc-split}. Thus $\dim H(P_q)=2\dim\ker H(\theta)$. To find this kernel write $X=x^2$. Removing the pair $(v,\varepsilon^2)$ and using $\Q[x]=\Q[X]\oplus x\Q[X]$ leaves four copies, indexed by $1,x,\varepsilon,x\varepsilon$, of the Koszul complex on $X^3,X^2z,Xz^2,z^3$ over $\Q[X,z]$. These operations commute with $\theta$. We use exterior degrees for homology in the next two paragraphs.

In one copy the degree-zero homology is $\Q[X,z]/(X,z)^3$, of dimension six, with kernel spanned by $1,X,X^2$ under $\theta=X\partial_z$. Degree two has the dual action up to sign by \eqref{eq:inc-duality}, pairing complementary copies. Indeed $\theta$ lowers the weight $\sigma$ by one. The finite model puts the trace in \eqref{eq:inc-duality} in top weight.
It therefore kills the image of $\theta$ on homology, which gives the claimed adjointness by the derivation rule. Hence the degree-two kernel also has dimension three in each copy. The four copies are isomorphic as complexes with exterior grading. Their total Euler characteristic is zero, so the middle homology of one copy has dimension twelve.

To describe that middle space, the cycles $B_i=Xb_i-zb_{i-1}$ for $1\le i\le3$ freely generate the first syzygies. In any relation among the four monomials the coefficient of $z^3$ is divisible by $X$. Subtract the corresponding multiple of $B_3$, cancel $X$ and repeat. The same triangular argument gives independence. Give $X,z$ coefficient degree one and each $B_i$ coefficient degree zero.

In degrees zero and one the three~$B_i$ and the six~$XB_i,zB_i$ have no boundary relations. In degree two the six boundaries of the $b_ib_j$ give the independent relations
\[
 \begin{gathered}X^2B_1,\qquad XzB_2,\qquad z^2B_3,\\
 X^2B_2+XzB_1,\quad XzB_3+z^2B_2,\quad
 X^2B_3+XzB_2+z^2B_1 .\end{gathered}
\]
Thus $XzB_1,z^2B_1,z^2B_2$ complete the basis of twelve. Since $\theta B_1=0$ and $\theta B_i=(i-1)B_{i-1}$ for $i=2,3$, the kernels in these three coefficient degrees have bases
\[
 \{B_1\},\qquad \{XB_1,zB_1-XB_2\},\qquad \{XzB_1\}.
\]
Indeed, the images in coefficient degree one span $XB_1,zB_1,XB_2,XB_3+2zB_2$. In degree two the three basis vectors map to $0,2XzB_1,z^2B_1$ in order. We obtain
$\dim H(P_q/J)=\dim H(P_q)=2\cdot4(3+4+3)=80$.
\end{remark}

\Needspace*{8\baselineskip}
\subsection*{The obstruction after cancellation}

\begin{proof}[Proof of Theorem~\ref{increaseTh}]
Lemma~\ref{lem:mix-ideal} and $(P_q^+)^{12}\subset J$ give the
strict quotient of length at most eleven. The representative of
$[\omega \varepsilon]$ of order eleven proves $\HH(P_q)=11$.

Suppose now that an acyclic differential ideal $J'$ of $M_q$ contains
$(M_q^+)^{12}$. Apply the observation of Section~\ref{sec:gapfamily}
to the orientation $[\omega s]$. It gives a functional $\ell$
supported in degree $29q-2$, killing boundaries, with
$\ell(\omega s)=1$ and $J'\subseteq R_\ell$. We will show that
the cycle $x^{11}s$ has no primitive in $R_\ell$ for any such
functional. Put $\lambda(y)=\ell(ys)$
on $N_q^{27q-1}$. It kills boundaries because $ds=0$, and it kills
words of length at least eleven, in particular every $Z_i$. The
Leibniz rule gives
\begin{align*}
 d(axzb_0b_1b_3)&=T_4-T_1-Z_4,\\
 d(ax^3b_0b_2b_3)&=T_4-T_2-Z_5,\\
 d(x^5z^2b_1b_3)&=T_4+3T_3+2Z_4+Z_3-Z_1,\\
 d(xz^4b_0b_2)&=4T_2+2T_1-T_5+Z_2 .
\end{align*}
The first two equations identify the values on $T_1,T_2,T_4$. Hence
$\lambda(\omega)=1$ forces $\lambda(T_3)=1$. The last two equations
now give
\[
 (\lambda(T_1),\ldots,\lambda(T_5))=(-3,-3,1,-3,-18).
\]

The cycle $x^{11}s$ has length twelve and therefore belongs to $J'$.
Acyclicity supplies a primitive in $J'$. It thus suffices to rule
out a primitive $y\in R_\ell$ of degree $13q-2$.
Give $s$ the bidegree $(2,-1)$ of $v$. On $M_q$ the second
coordinate satisfies $-5\le \kappa\le1$. Thus $|\kappa+2|\le3<q$, and
$\sigma q+\kappa=13q-2$ forces $(\sigma,\kappa)=(13,-2)$ even for $q=4$.
A word containing $a$ would require three further odd letters,
giving $\sigma\ge1+2+6+7=16$. Without $a$ it requires two odd
letters. Unless one is $s$, only $b_0b_1$ is possible. With $s$
and $b_i$ the remaining polynomial exponents satisfy
$j_1+3j_2=5-i$. This gives the full basis
\[
 x^5b_0s,\quad x^2zb_0s,\quad x^4b_1s,\quad xzb_1s,\quad
 x^3b_2s,\quad zb_2s,\quad x^2b_3s,\quad b_0b_1 .
\]
Since $d(b_0b_1)=x^6b_1-x^4zb_0$ is nonzero and free of $s$,
the last coefficient vanishes. Write $y=ps$. In $dp=x^{11}$ the
polynomial parts from the first seven words after removal of $s$
are $x^{11}$ followed by two copies each of $x^8z,x^5z^2,x^2z^3$.
Thus $p-x^5b_0$ is a linear combination of
\[
 p_1=x^4b_1-x^2zb_0,\qquad p_2=x^3b_2-xzb_1,\qquad
 p_3=x^2b_3-zb_2 .
\]
Here $dp_1=0$, while $dp_2=ax(x^2b_1-zb_0)$ and
$dp_3=2a(x^2b_2-zb_1)$ are independent. Consequently every
possible primitive has the form
\[
 y=(x^5b_0+c p_1)s,\qquad c\in\Q .
\]
\par\vskip-\lastskip\Needspace*{10\baselineskip}
It suffices to evaluate these primitives against two cochains.
First, moving $s$ to the right gives
$yxz^5=(x^6z^5b_0+cZ_1-cT_5)s$. The first two terms inside the
parentheses have length at least eleven. Therefore
\[
 0=\ell(yxz^5)=-c\lambda(T_5)=18c .
\]
This fixes $c=0$, so $yaz^2b_3=-T_4s$. The second test gives
$0=\ell(yaz^2b_3)=-\lambda(T_4)=3$, a contradiction.

Combining the obstruction with \eqref{eq:increase-upper} gives both remaining equalities at once,
\[
             12\le\HH(M_q)\le\HH(N_q)+1\le12.\qedhere
\]
\end{proof}

\begin{corollary}\label{equalcat}
The rational categories in \eqref{eq:increase-fibration} satisfy
\[
 \catz(Y_q)=10,\qquad
 \catz(Y_q\times S^q)=\catz(Y_q\times S^{2q-1})=11 .
\]
In particular homology nilpotency and rational category agree on the
base and differ by one on the total space.
\end{corollary}
\begin{proof}
We have $11\le e_0(P_q)\le\catz(P_q)\le\HH(P_q)=11$ by
\eqref{eq:invariant-chain}. Since each sphere has rational category
one, both conclusions follow from the product formula
\cite[Theorem~1]{FHL}.
\end{proof}

For this fibration the odd sphere fibre has $f=r=1$ and the base
has $b=11$. Thus the proposed general bound is
\[
 f+b(f+2-r)=1+11(1+2-1)=23 .
\]
The Euler cocycle $\varepsilon$ is a generator, so the connecting homomorphism
is nonzero and the bound under injectivity does not apply. The
increase from eleven to twelve rules out monotonicity under Euler
cancellation. In particular, \eqref{eq:comparison} gives a
quasi-isomorphism killing all words of length twelve on the total
space, yet no surjective quasi-isomorphism from its minimal model
can kill all those words.

\subsection*{A cycle with no primitive in the image}\label{sec:inc-witness}

For this quotient we can answer the question raised after Proposition~\ref{prop:comparison}. Let $\pi:P_q\sq P_q/J$ and consider
\[
 \begin{gathered}\chi:M_q\longrightarrow (P_q/J)\otimes\Lambda u,\\
 \chi|_{N_q}=\pi|_{N_q},\qquad \chi(s)=\pi(v)-u\pi(\varepsilon),\quad du=\pi(\varepsilon).\end{gathered}
\]
Write $G=\im\chi$. Put
\[
 T_*=x^2\varepsilon b_1v,\qquad R_*=x^5\varepsilon b_0,\qquad z_*=\chi(x^5b_0s).
\]
Then $dz_*=\chi(x^{11}s)=0$. We claim that $z_*$ bounds in the target but represents a nonzero class in $H(G)$.

First, $x^5b_0v$ and $\varepsilon T_*$ are in $J$. Both have exterior degree two, and neither contributes to $\Psi$ after multiplication by a polynomial. Moreover
\[
 dT_*=x^6z\varepsilon v+ax^2\varepsilon b_0v-x^2\varepsilon^3b_1,\qquad R_*-3dT_*\in J .
\]
Indeed, modulo $a$ the latter difference has Koszul differential $x^{11}\varepsilon$, and its coefficient of $a$ has exterior degree two. It therefore meets the $\mathcal{W}\oplus a\mathcal{W}$ condition. In the expansion of $\rho$ only pairs $03$ and $13$ can detect multiples of $R_*$ and $dT_*$, respectively. Moving $a$ to the left gives, for every $p$,
\[
 \rho(R_*p)=3[az^2b_3]^\vee(p),\qquad
 \rho((dT_*)p)=[az^2b_3]^\vee(p).
\]
This proves $R_*-3dT_*\in J$. With $u$ on the left we obtain
\[
 z_*=u\pi(R_*)=d\bigl(-3u\pi(T_*)\bigr).
\]

\ifreadingcopy\Needspace*{7\baselineskip}\fi
The connecting isomorphism following
Proposition~\ref{prop:comparison} sends $[z_*]$ to
$[x^{11}s]\in H^{13q-1}(\ker\chi)$. To see that this class is
nonzero, recall that every homogeneous primitive of $x^{11}s$ has
the form $(x^5b_0+cp_1)s$ by the degree calculation in the proof of
Theorem~\ref{increaseTh}. The coefficient of $u$ in its image is
$\pi((x^5b_0+cp_1)\varepsilon)$. This coefficient is nonzero, since
the pair $03$ gives
\[
 \rho\bigl((x^5b_0+cp_1)\varepsilon\,az^2b_3\bigr)=3
 \qquad(c\in\Q).
\]
Hence no primitive belongs to $\ker\chi$ and $[z_*]\ne0$ in $H(G)$.
This computes the obstruction for one comparison map. The two
cochain tests in Theorem~\ref{increaseTh} exclude every strict
quotient of length eleven.

\begin{proof}[Proof of Theorem~\ref{mainF}]
For (i), choose $q$ so large that $q-4$ exceeds the prescribed gap. Theorem~\ref{largegap} gives $g(E)=g(B)\ge q-4$ with nonzero Euler class and injective fibre inclusion. For (ii), apply Theorem~\ref{increaseTh} and Corollary~\ref{equalcat} to \eqref{eq:increase-fibration}.
\end{proof}

In the opening examples, the top product already determined the
length of the shortest quotient. Here every cocycle of order at
least twelve is exact. The obstruction is the requirement that the
primitive of $x^{11}s$ and all its multiples lie in the same acyclic
ideal. Thus the two parts of the paper meet in a single question.
When a relation changes in a fibration, which primitives can still
be chosen together?

\finisharticleparts
\appendix
\section{A triangular recurrence for the orientation}\label{app:recurrence}
We prove Theorem~\ref{gapabsolute} in the grading of
Section~\ref{sec:gapfamily}. The upper bound comes from eliminating
two regular pairs. For the lower bound we need only the signs and
nonvanishing of the values of an orientation functional. A triangular
recurrence gives both without the closed formula of \cite{Gaps}.
The grading ensures that the calculation applies to every
differential ideal, even one that is not homogeneous in the auxiliary
weights.

\subsection*{Separation of weights}
We will need the degree of a cochain to determine its weight in a finite range. This precaution allows us to work with arbitrary graded ideals. Write $y_S$ for an increasing product with indices in $S\subseteq\{0,\ldots,q\}$. For $x^u z^v\eta^e y_S$ with $k=\#S$ one has
\begin{equation}\label{gapcounts}
 \begin{aligned}
 w&=u+v+qk,& g&=v+e+\sum_{i\in S}i,\\
 \delta&=2w+2g+e-k,&
 \text{length}&=w-(q-1)k+e.
 \end{aligned}
\end{equation}
Put
\[
 A_*=q^2+q-2,\quad B_*=\tfrac12 q(q+1),\quad
 \delta_*=3q^2+2q-2,\quad
 n_*=\delta_*+2K(\lambda_1 A_*+\lambda_2 B_*).
\]
Every cohomological degree up to $n_*$ admits at most one weight and one auxiliary degree. Indeed $L\le\lambda_i\le2L$ and $\delta_*<2KL$, so
\[
 w+g\le 2(A_*+B_*)+\delta_*/(2KL)<W.
\]
Then $0\le\delta\le3(w+g)<2K$. Reduction modulo $2K$ recovers $\delta$ and hence also the integer
\[
 \lambda_1 w+\lambda_2g=L(w+g)+w+R_*g.
\]
Its remainder modulo $L$ is $w+R_*g$, since this is at most $WR_*<L$. Dividing that remainder by $R_*$ recovers $g$ and $w$.

\subsection*{The orientation and a closed functional}
Consider the projection
\[
 M\longrightarrow
 Q_*=\Lambda(x,z,\eta,y_1,\ldots,y_{q-1})/(x^q,z^q+q\eta y_{q-1}).
\]
It is a quasi-isomorphism. First eliminate $y_q$ and its differential, monic in $z$. The quotient is free over $\Q[x]$, so one may then eliminate $y_0$ and $x^q$. Each elimination is an application of Lemma~\ref{lem:regular-elimination}.

A basis of $Q_*$ consists of the monomials with exponents of $x,z$ below $q$, using the surviving exterior generators. In particular $M$ is elliptic. The top basis element
\[
                  T=\eta x^{q-1}z^{q-1}y_1\cdots y_{q-1}
\]
has degree $n_*$, auxiliary degree $\delta_*$ and weight $(A_*,B_*)$. Every other basis element is obtained by deleting positive factors of degree at least two. Thus $T$ represents a nonzero class.
Complementary basis monomials pair perfectly under extraction of its coefficient. Each product requires at most one reduction. Using $z^q=-q\eta y_{q-1}$ leaves $z$-exponent at most $q-2$ in a product of two basis monomials, so contributes nothing to this pairing. The functional is closed since degree $n_*-1$ is zero. The Leibniz rule makes the differential graded skew-adjoint, hence the orthogonal complement of the cycles is the space of boundaries by rank and nullity. This gives Poincaré duality in cohomology.

The word length in normal form is at most $3q-2$. The only substitution that may shorten a nonzero word replaces $z^q$ by $-q\eta y_{q-1}$. It can occur only once since $\eta^2=0$. Consequently $\nil Q_*\le4q-4$. An orientation representative in $M$ is
\[
 \Omega=\eta z^{q-1}\prod_{j=1}^{q-1}(xy_j-zy_{j-1}).
\]
The differential of each parenthesis is divisible by $\eta$. The image of $\Omega$ is $T$, since a nonzero term taking any second summand must take the second summand in the first parenthesis. In particular $\Omega$ has length $3q-2$.

Write $y_{\widehat{i,j}}$ for the product omitting $y_i,y_j$ from $y_0\cdots y_q$, and similarly for a single omission. Put
\[
 M_{ij}=\eta x^{2q-1-i-j}z^{i+j-1}y_{\widehat{i,j}}
                 \qquad(0\le i<j\le q).
\]
The nonzero terms in $\Omega$ choose an initial string of second summands, giving $\Omega=\sum_{i=0}^{q-1}(-1)^iM_{iq}$.

\begin{lemma}\label{gaptrace}
There is a unique functional $\varphi$ supported in degree $n_*$ which kills boundaries and words of length at least $4q-4$, and satisfies $\varphi(\Omega)=1$. It is supported on the $M_{ij}$ and is nonzero on every one of them.
\end{lemma}
\begin{proof}
By degree separation we work in weight $(A_*,B_*)$ and auxiliary degree $\delta_*$. In \eqref{gapcounts} one has $k-e=q-2$. With $e=0$ all such words have length $4q-4$. With $e=1$ the two weight equations give precisely the $M_{ij}$, all of length $3q-2$. Thus the functional annihilates every term of order greater than $3q-2$.

Write $F_{ij}$ for the proposed values on $M_{ij}$ and set entries outside $0\le i<j\le q$ equal to zero. In degree $n_*-1$ with this weight, $k-e=q-1$, so the possible sources are exactly
\[
 \begin{aligned}
 C_{ij}&=x^{2q-2-i-j}z^{i+j}y_{\widehat{i,j}}
                      &&(0\le i<j\le q,\ i+j\le2q-2),\\
 C'_j&=\eta x^{q-1-j}z^{j-1}y_{\widehat j}
                      &&(1\le j\le q-1).
 \end{aligned}
\]
For $C_{ij}$ the terms contributing to the functional arise by differentiating a factor $z$, or by lowering an index to fill an omitted position. In the latter case the Leibniz sign cancels the sign of moving $\eta$ to the front. Thus closedness on $C_{ij}$ requires
\begin{equation}\label{gaptri}
 (i+j)F_{ij}+(i+1)F_{i+1,j}+(j+1)F_{i,j+1}=0 .
\end{equation}
Only $(q-1,q)$ lacks such an equation. Start with $F_{q-1,q}=1$ and solve downwards in $i+j$. Every other pair has an admissible successor, obtained by increasing $j$ if $j<q$, and $i$ otherwise. Induction gives nonzero values of sign $(-1)^{2q-1-i-j}$, since all contributing successors have the same sign.

Closedness on $C'_j$ follows from $d^2=0$. For $0\le j\le q-2$ take
\[
                 H_j=x^{q-2-j}z^j y_{\widehat j}.
\]
The terms of $dH_j$ containing $\eta$ are $jC'_j+(j+1)C'_{j+1}$, omitting the first term for $j=0$. All other terms are linear combinations of $C_{i\ell}$ by the list above. Applying the functional to $d^2H_j$ first gives zero on $dC'_1$ and then successively on every $dC'_j$. Finally the terms $(-1)^iF_{iq}$ all have the same sign. We can therefore rescale to give value one on $\Omega$, and the recurrence gives uniqueness.
\end{proof}

\subsection*{Two primitives in the same ideal}
\begin{proof}[Proof of Theorem~\ref{gapabsolute}]
The orientation has a representative of length $3q-2$, and Lemma~\ref{gaptrace} precludes any representative of greater order. By duality a nonzero class represented in greater order would give such a representative of the orientation upon multiplication by a complementary class. Hence $e_0=3q-2$. The equality with rational category follows from \cite[Theorem~3, p.~750]{FHL}. The quotient $Q_*$ gives the upper bound for $\HH$.

Set $s=4q-6$, so $s\ge3q-1$ even for $q=5$. Suppose there is an acyclic differential ideal $J$ of $M$ containing $(M^+)^s$. The observation of Section~\ref{sec:gapfamily} supplies a
functional killing $J+dM$ and taking value one on $\Omega$.
It kills every word of length at least $4q-4$ since $4q-4>s$.
By Lemma~\ref{gaptrace} this functional is $\varphi$. We therefore
have $J\subseteq R_\varphi$, that is,
\[
                       \varphi(jv)=0\qquad(j\in J,\ v\in M).
\]
We force two successive primitives in $J$ and use this condition on
the second one.

The cycle $Z=\eta z^{s-1}$ lies in $J$. Choose a homogeneous primitive in $J$. Its weight must be $(s-1,s)$ and its auxiliary degree $4s-2$. Indeed the explicit primitive $-\eta z^{s-q-1}y_q$ belongs to $M$ in this degree. Degree separation applies to this calculation and the next because
\[
 A_*-s=q^2-3q+4>0,\quad B_*-s=(q-3)(q-4)/2\ge0,\quad
 4s\le\delta_* .
\]
Now \eqref{gapcounts} gives $k=e$. For $e=0$ the exponent of $x$ would be $-1$. For $e=1$ and index $i$ it is $i-q$, forcing $i=q$. Thus the primitive just displayed is unique and
\[
                   U=-\eta z^{s-q-1}y_q\in J .
\]
Consequently $C=z^s-sxU$ is a cycle in $J$. This time the primitive in $J$ has weight $(s,s)$ and auxiliary degree $4s-1$, whence $k=e+1$. For $e=0$ the exponent of $x$ is $i-q$, and for $e=1$ it is $i+j-2q+1$ with $i<j$. Only $i=q$ in the first case and $(i,j)=(q-1,q)$ in the second are possible. The two basis elements have differentials
\begin{align*}
 d(z^{s-q}y_q)&=z^s+(s-q)\eta xz^{s-q-1}y_q+q\eta z^{s-q}y_{q-1},\\
 d(\eta z^{s-2q}y_{q-1}y_q)&=-\eta xz^{s-q-1}y_q+\eta z^{s-q}y_{q-1}.
\end{align*}
They are independent. The unique primitive is therefore
\[
                 P_s=z^{s-q}y_q-q\eta z^{s-2q}y_{q-1}y_q\in J .
\]
Multiply by $x^4y_0\cdots y_{q-4}$. The first summand yields a word of length $4q-4$. The second yields $-q M_{q-3,q-2}$, since moving two final exterior generators past the other $q-3$ introduces no sign. The product lies in $J$ but its value under $\varphi$ is nonzero. This proves the lower bound for arbitrary graded ideals.
\end{proof}

\par\nopagebreak[2]

\bigskip\begin{samepage}\small
\noindent\textbf{Declaration on the use of generative artificial intelligence.}
During the preparation of this manuscript, the author used ChatGPT
(OpenAI) for research assistance, the development and checking of
mathematical arguments, bibliographic searches, drafting, language
editing and \LaTeX{} preparation. The author assumes full responsibility
for the mathematical statements, proofs, references and conclusions of
the article.
\par\end{samepage}
\end{document}